\documentclass[11pt,a4paper,reqno]{article}

\usepackage[utf8]{inputenc}
\usepackage[T1]{fontenc}
\usepackage[margin=1.1in]{geometry}
\usepackage{amsmath,amssymb,amsthm,mathtools}
\usepackage{enumitem}
\usepackage{tikz}
\usepackage{tikz-cd}
\usetikzlibrary{arrows.meta, positioning, calc}
\usepackage{hyperref}
\hypersetup{colorlinks=true,linkcolor=blue!55!black,citecolor=blue!55!black,urlcolor=blue!55!black}
\usepackage{cleveref}

\theoremstyle{plain}
\newtheorem{theorem}{Theorem}[section]
\newtheorem{proposition}[theorem]{Proposition}
\newtheorem{lemma}[theorem]{Lemma}
\newtheorem{corollary}[theorem]{Corollary}

\newtheorem{question}[theorem]{Question}

\theoremstyle{definition}
\newtheorem{definition}{Definition}[section]
\newtheorem{example}{Example}[section]

\newtheorem{remark}{Remark}[section]

\newcommand{\Zg}{\operatorname{Zg}}
\newcommand{\Hom}{\operatorname{Hom}}
\newcommand{\Ext}{\operatorname{Ext}}
\newcommand{\End}{\operatorname{End}}
\newcommand{\rad}{\operatorname{rad}}
\newcommand{\Mod}{\operatorname{Mod}}
\newcommand{\ind}{\operatorname{ind}}
\newcommand{\coker}{\operatorname{coker}}
\newcommand{\im}{\operatorname{im}}
\newcommand{\PP}{\mathbb{P}}
\newcommand{\KG}{\operatorname{KG}}
\newcommand{\CB}{\operatorname{CB}}

\begin{document}

\title{Hammock descent and the crown dichotomy\\
for $\Sigma$-pure-injectivity over tame hereditary string algebras}
\author{Shantanu Sardar}
\date{\today}
\maketitle

\begin{abstract}
Let $A = k\tilde{A}_{p,q}$ be the path algebra of an acyclic Euclidean
quiver of type $\tilde{A}_{p,q}$ with one source and one sink over an algebraically closed field $k$,
with $p \geq q \geq 1$. We compare two descending chain conditions on
indecomposable pure-injective right $A$-modules $E \in \Zg(A)$. The
Zimmermann-Huisgen condition $(\mathrm{ZH})$ asks that $E$ satisfies the
descending chain condition on all one-variable
positive-primitive-definable subgroups of $E$; by the
Zimmermann-Huisgen theorem this is equivalent to
$\Sigma$-pure-injectivity. The hammock descent condition $(\mathrm{H})$
asks that, along every infinite path $C_0 \to C_1 \to C_2 \to \cdots$ of
irreducible morphisms between indecomposable finite dimensional modules,
the descending chain of precomposition images $\Hom_A(C_0, E) \supseteq
\im(f_1^*) \supseteq \im((f_2 f_1)^*) \supseteq \cdots$ stabilizes. The
implication $(\mathrm{ZH}) \Rightarrow (\mathrm{H})$ is elementary and
holds over every finite dimensional algebra. We prove that the converse
holds over $A$ if and only if $q = 1$, i.e., if and only if the quiver
has the crown orientation $\tilde{A}_{p,1}$. In the crown case $q = 1$,
for each interior tube $T_\lambda$ with $\lambda \in k^\times$ we
construct an explicit infinite path of perturbed irreducible morphisms
in the preprojective component whose cokernels sweep out $T_\lambda$,
and the boundary tubes $T_0$ and $T_\infty$ are treated by the
analogous East/North-spine argument; together this shows that every
adic module, both boundary and interior, fails $(\mathrm{H})$, and hence
$(\mathrm{H}) \Leftrightarrow (\mathrm{ZH})$ on $\Zg(A)$. Conversely, in
the no-bypass case $p, q \geq 2$, we prove that every arrow $X \to Y$ in
the preprojective Auslander--Reiten quiver satisfies $\dim_k \Hom_A(X, Y)
= 1$, and that every cokernel of a preprojective path lies in the
boundary tubes $T_0 \cup T_\infty$; consequently every interior adic
module $A_\infty^\lambda$ ($\lambda \in k^\times$) satisfies
$(\mathrm{H})$ while failing $(\mathrm{ZH})$. The Kronecker algebra
$k(1 \rightrightarrows 2)$ is the boundary case $p = q = 1$. Thus $(\mathrm{H})$ detects $\Sigma$-pure-injectivity on $\Zg(A)$ if and
only if $q = 1$.
\end{abstract}

\tableofcontents

\section{Introduction}
\label{sec:intro}

\subsection{The two conditions and the guiding question}
\label{sec:intro-conditions}

Let $k$ be an algebraically closed field and $A$ a finite dimensional
$k$-algebra. We work with right $A$-modules, and we write $\Mod(A)$ for
the category of all right $A$-modules and $\mod(A)$ for the full
subcategory of finite dimensional ones. We write $\Zg(A)$ for the
Ziegler spectrum of $A$, whose points are the isomorphism classes of
indecomposable pure-injective right $A$-modules. A right $A$-module $E$
is \emph{$\Sigma$-pure-injective} if every direct sum $E^{(I)}$ of
copies of $E$ is pure-injective. The Zimmermann-Huisgen criterion
\cite[Theorem~4.4.5]{Pre09} says that $E$ is $\Sigma$-pure-injective if
and only if every descending chain
\[
\varphi_1(E) \;\supseteq\; \varphi_2(E) \;\supseteq\;
\varphi_3(E) \;\supseteq\; \cdots
\]
of one-variable pp-definable subgroups of $E$ stabilizes. We refer to
this condition as $(\mathrm{ZH})$.

\begin{definition}[Hammock descent]\label{def:H}
An $A$-module $E$ satisfies the \emph{hammock descent condition}
$(\mathrm{H})$ if for every indecomposable finite dimensional module $C_0
\in \ind(\mod A)$ and every infinite path
\[
C_0 \xrightarrow{\;f_1\;} C_1 \xrightarrow{\;f_2\;} C_2
\xrightarrow{\;f_3\;} \cdots
\]
of irreducible morphisms between indecomposable finite dimensional
modules, the descending chain of $k$-vector spaces
\[
\Hom_A(C_0, E) \;\supseteq\; \im(f_1^*) \;\supseteq\;
\im\bigl((f_2 f_1)^*\bigr) \;\supseteq\; \cdots
\]
stabilizes, where $f_i^* \colon \Hom_A(C_i, E) \to \Hom_A(C_{i-1}, E)$
denotes precomposition with $f_i$.
\end{definition}

Both quantifiers in \cref{def:H} are essential: the initial module $C_0$
is required to be indecomposable, and each $f_i$ is required to be
irreducible. The unrestricted reading, in which $C_0$ ranges over all
finitely presented modules and the $f_i$ over arbitrary morphisms, would
be \emph{equivalent} to $(\mathrm{ZH})$ by the standard pp-formula
dictionary; the restricted reading is the one that interacts
nontrivially with the Auslander--Reiten combinatorics.

\begin{proposition}\label{prop:ZH-implies-H-intro}
$(\mathrm{ZH}) \Rightarrow (\mathrm{H})$ over every finite dimensional
algebra $A$.
\end{proposition}

\begin{proof}[Proof outline; details in \cref{prop:ZH-implies-H}]
Let $C_0 \in \ind(\mod A)$ with $d = \dim_k C_0$, and let $C_0
\xrightarrow{f_1} C_1 \xrightarrow{f_2} \cdots$ be an infinite path of
irreducible morphisms. Under the evaluation embedding $\Hom_A(C_0, E)
\hookrightarrow E^d$, the image $\im((f_n \cdots f_1)^*)$ is a
$d$-variable pp-definable subgroup of $E^d$, and the descending chain
condition on one-variable pp-definable subgroups of $E$ extends by
induction to $d$-variable pp-definable subgroups of $E^d$
(\cref{lem:dcc-vars}). Consequently the chain stabilizes.
\end{proof}

The guiding question of this paper is the converse.

\begin{question}\label{q:converse-intro}
Let $A$ be a finite dimensional algebra and $E \in \Zg(A)$ an
indecomposable pure-injective module. Does $(\mathrm{H})$ for $E$ imply
$(\mathrm{ZH})$ for $E$?
\end{question}

\subsection{The Kronecker case as a guiding example}
\label{sec:intro-kronecker}

The simplest interesting case is the Kronecker algebra $A = k(1
\rightrightarrows 2)$, the path algebra of the quiver with two vertices
and two parallel arrows $\alpha, \beta \colon 1 \rightrightarrows 2$. The
algebra $A$ is hereditary, tame, and of Euclidean type $\tilde{A}_{1,1}$.
Its module category has a particularly transparent structure: the regular
component consists of a $\PP^1(k)$-family of homogeneous tubes of rank
$1$, and the Ziegler spectrum is classified by Ringel
\cite[Section~6]{Rin98} into four families (finite dimensional
indecomposables, Pr\"ufer modules $P_\infty^\lambda$, adic modules
$A_\infty^\lambda$ for $\lambda \in \PP^1(k)$, and the generic module
$G$). In Section 4 we prove the following.

\begin{theorem}[Kronecker case]\label{thm:kronecker-intro}
Let $A = k(1 \rightrightarrows 2)$. For every indecomposable
pure-injective right $A$-module $E \in \Zg(A)$, $(\mathrm{H})$ holds for
$E$ if and only if $(\mathrm{ZH})$ holds for $E$.
\end{theorem}

The proof is given in Section 4. It rests on a polynomial model for the
preprojective modules, in which a nonzero polynomial $q \in k[X]$, with
$s := \operatorname{ord}_0(q)$, acts on $k[[X]]$ injectively with image
$X^s k[[X]]$ of codimension $s$, on $k[X, X^{-1}]/k[X]$ surjectively
with kernel $\ker X^s$ of dimension $s$, and on $k(t)$ bijectively.
When $s = 0$ all three maps are bijective; for $s \ge 1$ (the case
relevant to the adic computation) this gives the contrast between
injective non-surjective, surjective non-injective, and bijective
actions. That contrast is what produces the failure of $(\mathrm{H})$ on
adic modules and its success on the Pr\"ufer and generic modules.

The Kronecker algebra is the boundary case $p = q = 1$ of the family
$k\tilde{A}_{p,q}$ studied below. The boundary tubes $T_0$ and
$T_\infty$ of \S\ref{sec:prelim-Apq} exist at $p = q = 1$ as well; at
$p = q = 1$ both arms of the quiver are single arrows, so all tubes
$T_\lambda$ ($\lambda \in \PP^1(k)$) are homogeneous of rank $1$, and
the distinction between boundary and interior tubes degenerates without
disappearing. The dichotomy of \cref{thm:main-intro} therefore takes the
form: $(\mathrm{H})$ and $(\mathrm{ZH})$ agree on all of $\Zg(A)$, and
every adic module (boundary or interior) fails both conditions alike.

\subsection{Main results: the crown dichotomy}
\label{sec:intro-main}

For $p \geq q \geq 1$, let $\tilde{A}_{p,q}$ be the acyclic Euclidean
quiver with unique source $1$, unique sink $N = p + q$, and two directed
paths from $1$ to $N$: an upper arm of length $p$ and a lower arm of
length $q$. When $q = 1$, the lower arm is a single arrow $\gamma \colon
1 \to N$; we call $\gamma$ the \emph{bypass arrow} and say that
$\tilde{A}_{p,1}$ is a \emph{crown quiver}. When $p, q \geq 2$, both arms
have internal vertices and no such bypass arrow exists; we call this the
\emph{no-bypass case}. In either case $A = k\tilde{A}_{p,q}$ is tame
hereditary, and Ringel's classification \cite[Section~6]{Rin98} applies.
The regular component of $\Gamma_A$ consists of a $\PP^1(k)$-family of
stable tubes $T_\lambda$. When $q = 1$ and $p \geq 2$, the boundary tube
$T_0$ has rank $p$ (hence is non-homogeneous), while the boundary tube
$T_\infty$ has rank $q = 1$ (hence is homogeneous). When $p, q \geq 2$,
both $T_0$ and $T_\infty$ are non-homogeneous boundary tubes, of ranks
$p$ and $q$ respectively. In both cases the remaining tubes $T_\lambda$
with $\lambda \in k^\times = \PP^1(k) \setminus \{0, \infty\}$ are
homogeneous of rank $1$.

\begin{theorem}[Crown dichotomy]\label{thm:main-intro}
Let $A = k\tilde{A}_{p,q}$ with $p \geq q \geq 1$. The following
statements are equivalent.
\begin{enumerate}[label=\textup{(\roman*)}]
\item $(\mathrm{H}) \Leftrightarrow (\mathrm{ZH})$ for every
  indecomposable pure-injective right $A$-module $E \in \Zg(A)$.
\item Every adic right $A$-module fails $(\mathrm{H})$.
\item $q = 1$ (the quiver $\tilde{A}_{p,q} = \tilde{A}_{p,1}$ is a crown
  quiver with a bypass arrow).
\end{enumerate}
More precisely, across the four families of $\Zg(A)$:
\begin{enumerate}[label=\textup{(\alph*)}]
\item \emph{(Crown case $q = 1$).} If $A = k\tilde{A}_{p,1}$ with $p \geq
  1$, then the finite dimensional indecomposables, all Pr\"ufer modules
  $S[\infty]$, and the generic module $G$ satisfy both $(\mathrm{H})$ and
  $(\mathrm{ZH})$, whereas every adic module (both boundary and interior)
  fails both. Consequently $(\mathrm{H}) \Leftrightarrow (\mathrm{ZH})$ on
  $\Zg(A)$.
\item \emph{(No-bypass case $p, q \geq 2$).} If $p, q \geq 2$, then the
  finite dimensional indecomposables, all Pr\"ufer modules $S[\infty]$, and
  the generic module $G$ satisfy both $(\mathrm{H})$ and $(\mathrm{ZH})$,
  and boundary adic modules in $T_0 \cup T_\infty$ fail both. However,
  every interior adic module $A_\infty^\lambda$ ($\lambda \in k^\times$)
  satisfies $(\mathrm{H})$ while failing $(\mathrm{ZH})$. Consequently
  $(\mathrm{H}) \Leftrightarrow (\mathrm{ZH})$ fails on $\Zg(A)$.
\end{enumerate}
\end{theorem}

The equivalence $(\mathrm{i}) \Leftrightarrow (\mathrm{ii})$ is
elementary. The non-adic families (finite dimensional, Pr\"ufer, generic)
satisfy $(\mathrm{ZH})$ unconditionally
(\cref{prop:sigma-PI-four-classes}), and hence $(\mathrm{H})$ by
\cref{prop:ZH-implies-H}; adic modules always fail $(\mathrm{ZH})$
(\cref{prop:sigma-PI-four-classes}\textup{(iii)}). So $(\mathrm{H})
\Leftrightarrow (\mathrm{ZH})$ on $\Zg(A)$ if and only if no adic module
satisfies $(\mathrm{H})$. The substantive content is the implication
$(\mathrm{iii}) \Rightarrow (\mathrm{ii})$, proved in Section 5 for
$p \geq 2$ (\cref{thm:main-intro}\textup{(a)}) and in Section 4 for
$p = 1$ (\cref{thm:kronecker-intro}), and its converse in Section 6
(\cref{thm:main-intro}\textup{(b)}). The proof is assembled in
Section 7 (\cref{sec:assembly}).

\subsection{The mechanism: bypass perturbations versus arm separation}
\label{sec:intro-mechanism}

The two regimes of \cref{thm:main-intro} are governed by whether paths of
irreducible morphisms in the preprojective component $\mathcal{P}$ can
produce cokernels in the interior homogeneous tubes $T_\lambda$ ($\lambda
\in k^\times$).

\paragraph{The crown case.} Suppose $q = 1$ and $p \geq 2$, so the
bypass arrow $\gamma \colon 1 \to N$ coexists with the spine $\alpha_1
\cdots \alpha_p \colon 1 \to N$ of the upper arm. In the preprojective
component, the two paths determine a $2$-dimensional Hom-space
$\Hom_A(C_n, C_{n+p})$ between preprojective modules whose dimension
vectors differ by the null root $\delta$. The space is spanned by a
one-step irreducible $G_j$ (induced by the bypass arrow) and a $p$-step
composite $F_j$ in the radical square. For each $\lambda \in k^\times$,
the linear combination $h_\lambda^{(j)} = G_j - \lambda F_j$ remains in
$\rad \setminus \rad^2$ and is therefore a single irreducible morphism.
The cokernels of the $k$-step composites of the $h_\lambda^{(j)}$ sweep
out the tube $T_\lambda$; in particular, the cokernel of the $k$-step
composite is $B(\lambda, k)$. Along the resulting infinite path in the
preprojective component, the precomposition images in the adic module
$A_\infty^\lambda$ therefore shrink with strictly increasing codimension,
refuting $(\mathrm{H})$. A similar argument along the East and North rays gives the failure of $(\mathrm{H})$ on the boundary adic modules Details are in Section 5.

\paragraph{The no-bypass case.} Suppose $p, q \geq 2$, so both arms of
the quiver have internal vertices. Then both the East (upper-arm) and
North (lower-arm) compositions between preprojective modules $C$ and
$C'$ with $\underline{\dim}\, C' = \underline{\dim}\, C + \delta$ have
length at least $2$, hence lie in $\rad^2$. No single-step irreducible
morphism in $\mathcal{P}$ can therefore reach an interior tube: every
arrow $X \to Y$ in $\Gamma(\mathcal{P})$ satisfies $\dim_k \Hom_A(X, Y)
= 1$, and every cokernel of a path of irreducible morphisms in
$\mathcal{P}$ lies in $\mathrm{add}(T_0 \cup T_\infty)$. Interior
adic modules are both $\Hom$- and $\Ext^1$-orthogonal to every such
cokernel, so the precomposition maps on $A_\infty^\lambda$ are
isomorphisms for every path in $\mathcal{P}$; the precomposition images
are the whole ambient space and $(\mathrm{H})$ holds. Paths in the regular and preinjective components are treated directly. Details are in Section 6.

\subsection{The three quivers}
\label{sec:intro-quivers}

The following three quivers illustrate the two regimes and the boundary
between them.

\begin{example}[The Kronecker quiver]\label{ex:kronecker-quiver}
The Kronecker quiver $Q = \tilde{A}_{1,1}$ has two vertices $1, 2$ and
two arrows $\alpha, \beta \colon 1 \rightrightarrows 2$:
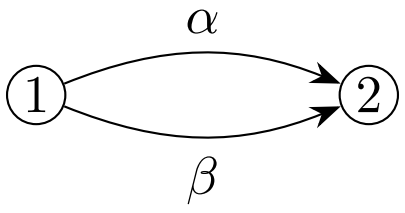
\[
\begin{tikzpicture}[baseline=-0.5ex, every node/.style={font=\small}]
\node[circle, draw, inner sep=1pt] (1) at (0,0) {$1$};
\node[circle, draw, inner sep=1pt] (2) at (2.2,0) {$2$};
\draw[-{Stealth[length=2mm]}, bend left=22] (1) to node[above] {$\alpha$} (2);
\draw[-{Stealth[length=2mm]}, bend right=22] (1) to node[below] {$\beta$} (2);
\end{tikzpicture}
\]
This is the boundary case $p = q = 1$ of the family
$\tilde{A}_{p,q}$, and is treated separately in Section 4.
\end{example}

\begin{example}[The crown quiver $\tilde{A}_{3,1}$]\label{ex:crown-quiver}
The crown quiver $\tilde{A}_{3,1}$ has vertices $1, 2, 3, 4$ with the
spine $1 \xrightarrow{\alpha_1} 2 \xrightarrow{\alpha_2} 3
\xrightarrow{\alpha_3} 4$ of length $p = 3$, together with the bypass
arrow $\gamma \colon 1 \to 4$ of length $q = 1$:
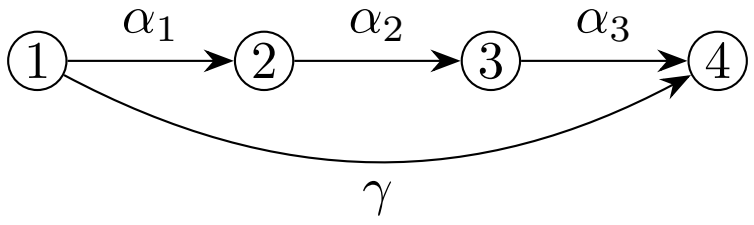
\[
\begin{tikzpicture}[baseline=-0.5ex, every node/.style={font=\small}]
\node[circle, draw, inner sep=1pt] (1) at (0,0) {$1$};
\node[circle, draw, inner sep=1pt] (2) at (1.5,0) {$2$};
\node[circle, draw, inner sep=1pt] (3) at (3.0,0) {$3$};
\node[circle, draw, inner sep=1pt] (4) at (4.5,0) {$4$};
\draw[-{Stealth[length=2mm]}] (1) -- node[above] {$\alpha_1$} (2);
\draw[-{Stealth[length=2mm]}] (2) -- node[above] {$\alpha_2$} (3);
\draw[-{Stealth[length=2mm]}] (3) -- node[above] {$\alpha_3$} (4);
\draw[-{Stealth[length=2mm]}, bend right=28] (1) to node[below] {$\gamma$} (4);
\end{tikzpicture}
\]
The arrow $\gamma$ is the bypass arrow: a single arrow from the source
$1$ to the sink $N = 4$. The regular component of $\Gamma_A$ has a
non-homogeneous boundary tube $T_0$ (of rank $3$), a homogeneous
boundary tube $T_\infty$ (of rank $1$), and a $k^\times$-family of
homogeneous rank-$1$ tubes $T_\lambda$.
\end{example}

\begin{example}[The no-bypass quiver $\tilde{A}_{3,2}$]
\label{ex:nobypass-quiver}
The no-bypass quiver $\tilde{A}_{3,2}$ has vertices $1, 2, 3, 4, 5$ with
the upper arm $1 \xrightarrow{\alpha_1} 2 \xrightarrow{\alpha_2} 3
\xrightarrow{\alpha_3} 5$ of length $p = 3$ and the lower arm $1
\xrightarrow{\beta_1} 4 \xrightarrow{\beta_2} 5$ of length $q = 2$:
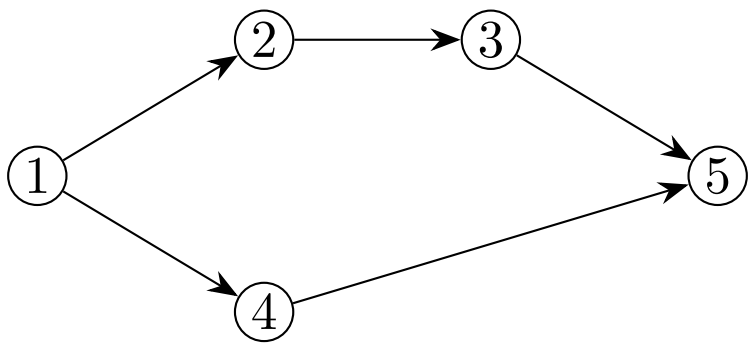
\[
\begin{tikzpicture}[baseline=-0.5ex, every node/.style={font=\small}]
\node[circle, draw, inner sep=1pt] (1) at (0,0) {$1$};
\node[circle, draw, inner sep=1pt] (2) at (1.5,0.9) {$2$};
\node[circle, draw, inner sep=1pt] (3) at (3.0,0.9) {$3$};
\node[circle, draw, inner sep=1pt] (4) at (1.5,-0.9) {$4$};
\node[circle, draw, inner sep=1pt] (5) at (4.5,0) {$5$};
\draw[-{Stealth[length=2mm]}] (1) -- (2);
\draw[-{Stealth[length=2mm]}] (2) -- (3);
\draw[-{Stealth[length=2mm]}] (3) -- (5);
\draw[-{Stealth[length=2mm]}] (1) -- (4);
\draw[-{Stealth[length=2mm]}] (4) -- (5);
\end{tikzpicture}
\]
Both arms have internal vertices, so there is no bypass arrow. The
regular component has two non-homogeneous boundary tubes $T_0$ (of rank
$3$) and $T_\infty$ (of rank $2$), together with a $k^\times$-family of
homogeneous rank-$1$ tubes $T_\lambda$.
\end{example}

\begin{figure}[ht]
\centering
\begin{tikzpicture}[baseline=0, every node/.style={font=\small}]
  \node[circle, draw, inner sep=1pt] (K1) at (0,0) {$1$};
  \node[circle, draw, inner sep=1pt] (K2) at (1.6,0) {$2$};
  \draw[-{Stealth[length=2mm]}, bend left=22] (K1) to node[above] {$\alpha$} (K2);
  \draw[-{Stealth[length=2mm]}, bend right=22] (K1) to node[below] {$\beta$} (K2);
  \node at (0.8,-1.4) {\footnotesize $k(1 \rightrightarrows 2)$};
  \node at (0.8,-1.9) {\footnotesize $p = q = 1$ (boundary)};

  \begin{scope}[xshift=3.5cm]
  \node[circle, draw, inner sep=1pt] (C1) at (0,0) {$1$};
  \node[circle, draw, inner sep=1pt] (C2) at (1.1,0) {$2$};
  \node[circle, draw, inner sep=1pt] (C3) at (2.2,0) {$3$};
  \node[circle, draw, inner sep=1pt] (C4) at (3.3,0) {$4$};
  \draw[-{Stealth[length=2mm]}] (C1) -- (C2);
  \draw[-{Stealth[length=2mm]}] (C2) -- (C3);
  \draw[-{Stealth[length=2mm]}] (C3) -- (C4);
  \draw[-{Stealth[length=2mm]}, bend right=28] (C1) to node[below] {$\gamma$} (C4);
  \node at (1.65,-1.4) {\footnotesize $\tilde{A}_{3,1}$ (crown)};
  \node at (1.65,-1.9) {\footnotesize $q = 1$};
  \end{scope}

  \begin{scope}[xshift=8.5cm]
  \node[circle, draw, inner sep=1pt] (N1) at (0,0) {$1$};
  \node[circle, draw, inner sep=1pt] (N2) at (1.1,0.7) {$2$};
  \node[circle, draw, inner sep=1pt] (N3) at (2.2,0.7) {$3$};
  \node[circle, draw, inner sep=1pt] (N4) at (1.1,-0.7) {$4$};
  \node[circle, draw, inner sep=1pt] (N5) at (3.3,0) {$5$};
  \draw[-{Stealth[length=2mm]}] (N1) -- (N2);
  \draw[-{Stealth[length=2mm]}] (N2) -- (N3);
  \draw[-{Stealth[length=2mm]}] (N3) -- (N5);
  \draw[-{Stealth[length=2mm]}] (N1) -- (N4);
  \draw[-{Stealth[length=2mm]}] (N4) -- (N5);
  \node at (1.65,-1.4) {\footnotesize $\tilde{A}_{3,2}$ (no-bypass)};
  \node at (1.65,-1.9) {\footnotesize $p, q \geq 2$};
  \end{scope}
\end{tikzpicture}
\caption{The three quivers. Left: the Kronecker algebra $k(1
\rightrightarrows 2)$, the boundary case $p = q = 1$. Middle: the crown
quiver $\tilde{A}_{3,1}$, with the spine $1 \to 2 \to 3 \to 4$ and the
bypass arrow $\gamma \colon 1 \to 4$. Right: the no-bypass quiver
$\tilde{A}_{3,2}$, with upper arm $1 \to 2 \to 3 \to 5$ and lower arm
$1 \to 4 \to 5$. The defining feature of the crown quivers is a single
arrow from source to sink disjoint from the spine; in the no-bypass
case both arms have length $\ge 2$ and no such distinguished arrow
exists. In the Kronecker boundary case $p = q = 1$ both arms have
length $1$; neither is distinguished, and the two simple regular modules
$M(\alpha)$ and $M(\beta)$ play the role of boundary data for the two
homogeneous boundary tubes $T_0$ and $T_\infty$. This distinction
between the crown case $q = 1$ and the no-bypass case $p, q \geq 2$ is
what drives the two regimes of \cref{thm:main-intro}.}
\label{fig:three-quivers}
\end{figure}
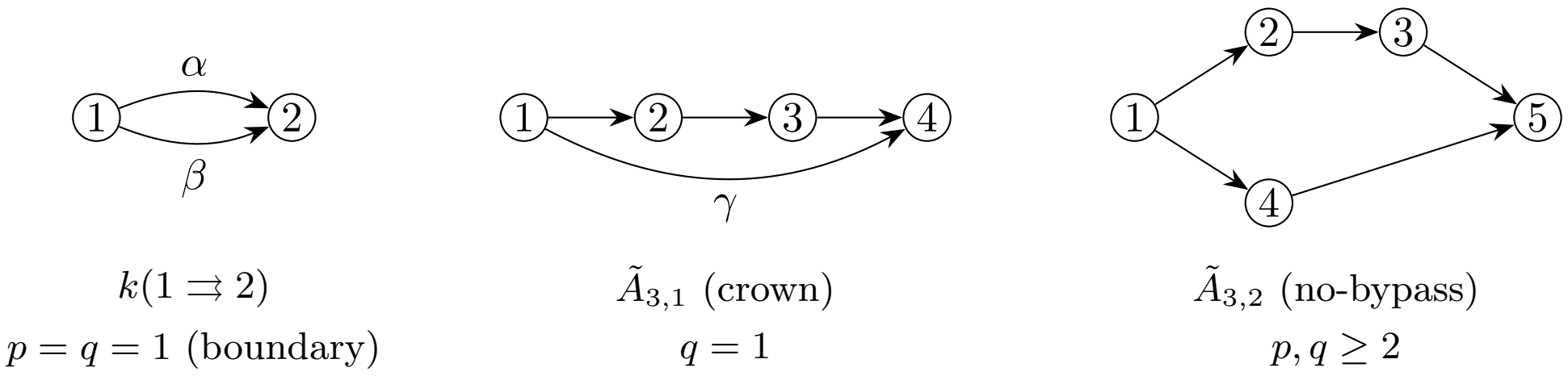

\subsection{Organisation}
\label{sec:intro-organisation}

The paper is organised as follows. Section 2 collects the preliminaries
on string algebras, pp-definable subgroups, the Zimmermann-Huisgen
criterion, and Ringel's classification of the Ziegler spectrum. Section 3
establishes the structure of the preprojective component
$\Gamma(\mathcal{P})$ of $k\tilde{A}_{p,q}$: the bicartesian mesh lemma,
the Type~I and Type~II arrows, the cylindrical grid decomposition, and
the East and North rays. Section 4 proves the Kronecker case by means of
the polynomial model. Section 5 treats the crown case $q = 1$: the
bypass perturbations, the cokernels of probe composites, and the failure
of $(\mathrm{H})$ on every adic module. Section 6 treats the no-bypass
case $p, q \geq 2$: arm separation, the boundary-tube confinement of
preprojective cokernels, and the satisfaction of $(\mathrm{H})$ on
interior adic modules. Section 7 assembles the proof of
\cref{thm:main-intro}, including the notation dictionary between the
polynomial model of Section 4 and the grid model of Section 3. Section 8
relates the dichotomy to the Cantor--Bendixson stratification and the
Krull--Gabriel dimension of $k\tilde{A}_{p,q}$, and isolates the
radical-filtration mechanism. Section 9 discusses open problems and answers some of them in part.
Appendices A and B record explicit computations for the crown quivers
$\tilde{A}_{p,1}$ with $p \in \{2, 3, 4\}$ and the no-bypass quivers
$\tilde{A}_{p,q}$ with $(p, q) \in \{(2,2), (3,2), (3,3), (4,2)\}$.

\section{Preliminaries}
\label{sec:prelim}

This section collects the background used in the rest of the paper. We
recall string algebras in \S\ref{sec:prelim-strings}, indecomposable
modules over them in \S\ref{sec:prelim-modules}, pp-definable subgroups
and the Zimmermann-Huisgen criterion in \S\ref{sec:prelim-pp}, the
endofinite and Artinian criteria in \S\ref{sec:prelim-endofinite},
Ringel's classification of the Ziegler spectrum in
\S\ref{sec:prelim-ringel}, the defect formula and tube structure of
$k\tilde{A}_{p,q}$ in \S\ref{sec:prelim-Apq}, and the
pp-definability of precomposition images together with
Proposition~\ref{prop:ZH-implies-H} in \S\ref{sec:prelim-hammock}.

Throughout, $k$ is an algebraically closed field, $A$ is a finite
dimensional $k$-algebra, $\Mod(A)$ is the category of right
$A$-modules, and $\mod(A)$ is the subcategory of finite dimensional
ones. We write $\Zg(A)$ for the Ziegler spectrum of $A$, whose points
are the isomorphism classes of indecomposable pure-injective right
$A$-modules.

\subsection{String algebras, strings, and bands}
\label{sec:prelim-strings}

\paragraph{Convention on right modules.}
\label{conv:right-modules}
Paths are composed from right to left. For $\Lambda = kQ/\langle\rho\rangle$
as in Definition~\ref{def:string-algebra}, a ``$\Lambda$-module'' means a
representation of $Q$ satisfying $\rho$, that is, a right module over $\Lambda^{\mathrm{op}}$. Accordingly, $k\tilde{A}_{p,q}$-modules are representations of $\tilde{A}_{p,q}$, and $(\underline{\dim}\, P(i))_j$ is
the number of directed paths from $i$ to $j$. We do not write the $\mathrm{op}$ explicitly below.

We follow the conventions of \cite{GKS21}. A quiver $Q = (Q_0, Q_1,
s, t)$ consists of a set $Q_0$ of vertices, a set $Q_1$ of arrows, and
maps $s, t \colon Q_1 \to Q_0$. A finite path of positive length in
$Q$ is a finite sequence $a_n \ldots a_1$ of arrows with $s(a_{j+1})
= t(a_j)$ for $1 \leq j < n$; in addition there is a lazy path
$1_{(v, 1)}$ of length $0$ at each $v \in Q_0$. We write $Q_1^-$ for
the set of formal inverses of arrows of $Q_1$: if $b_i \in Q_1$ then
$B_i$ denotes the corresponding element of $Q_1^-$. We extend $s$
and $t$ to $Q_1^-$ by $s(B_i) = t(b_i)$ and $t(B_i) = s(b_i)$. A
\emph{syllable} is a small or capital roman letter; we use Greek
letters $\alpha, \beta, \gamma$ for syllables.

\begin{definition}[String algebra]\label{def:string-algebra}
A \emph{string algebra} is an algebra $\Lambda = kQ / \langle \rho
\rangle$ presented by a finite quiver $Q$ and a set $\rho$ of monomial
relations, satisfying:
\begin{enumerate}[label=\textup{(\alph*)}]
\item each element of $\rho$ is a path of length at least $2$;
\item each vertex of $Q_0$ is the source of at most two arrows and the
  target of at most two arrows;
\item for each arrow $b$, there is at most one arrow $c$ with $s(c) =
  t(b)$ and $cb \notin \rho$, and at most one arrow $a$ with $s(b) =
  t(a)$ and $ba \notin \rho$.
\item all sufficiently long paths lie in $\langle\rho\rangle$.
\end{enumerate}
\end{definition}

\begin{example}\label{ex:standard-strings}
Two standard families of string algebras are:
\begin{enumerate}[label=\textup{(\arabic*)}]
\item $\Lambda_2$: the quiver with vertices $v_1, v_2, v_3, v_4$,
  arrows $a, b \colon v_1 \rightrightarrows v_2$, $c \colon v_2 \to
  v_3$, and $d, e \colon v_3 \rightrightarrows v_4$, with relations
  $\rho = \{cb,\, dc\}$ (i.e., the composites $c \circ b$ and $d
  \circ c$ are zero). The algebra $\Lambda_2$ is domestic with
  finitely many bands, namely $aB, bA, dE, eD$ up to cyclic
  permutation.
\item $GP_{n,m}$ with $n, m \geq 2$: the Gelfand--Ponomarev algebra;
  see \cite[Examples~2.1.2(2)]{GKS21} for the precise presentation.
  It is a non-domestic string algebra for $n + m \geq 5$; the case
  $(n, m) = (2, 2)$ is domestic.
\end{enumerate}
\end{example}

Fix maps $\sigma, \varepsilon \colon Q_1 \to \{-1, 1\}$ satisfying
three compatibility conditions as in \cite[\S2.1]{GKS21}:
\begin{enumerate}[label=\textup{(\alph*)}]
\item if $b_1 \neq b_2$ are arrows with $s(b_1) = s(b_2)$, then
  $\sigma(b_1) = -\sigma(b_2)$;
\item if $c_1 \neq c_2$ are arrows with $t(c_1) = t(c_2)$, then
  $\varepsilon(c_1) = -\varepsilon(c_2)$;
\item if $b, c$ are arrows with $s(b) = t(c)$ and $bc \notin \rho$,
  then $\sigma(b) = -\varepsilon(c)$.
\end{enumerate}
We extend $\sigma, \varepsilon$ to syllables by $\sigma(B) =
\varepsilon(b)$ and $\varepsilon(B) = \sigma(b)$, and to strings by
$\sigma(u) = \sigma(\alpha_1)$, $\varepsilon(u) =
\varepsilon(\alpha_n)$ for $u = \alpha_n \cdots \alpha_1$.

\begin{definition}\label{def:string}
A \emph{word} is a lazy path, its inverse, or a finite sequence
$\alpha_n \cdots \alpha_2 \alpha_1$ of syllables with $s(\alpha_{i+1})
= t(\alpha_i)$ for $1 \leq i < n$. A word is \emph{reduced} if
$\alpha_i \neq \alpha_{i+1}^{-1}$ for $1 \leq i < n$. A \emph{string}
is a reduced word none of whose subwords (or the inverses of these)
lies in $\rho$. We write $\operatorname{Str}(\Lambda)$ for the set of
finite strings of $\Lambda$.
\end{definition}

We extend $s$ and $t$ to all words by $s(u) = s(\alpha_1)$ and $t(u)
= t(\alpha_n)$. A string $\xi$ is a \emph{left substring} of $\eta$
if $\eta = \zeta \xi$ for some string $\zeta$ of possibly zero
length; right substrings are defined dually.

\begin{definition}\label{def:band}
A string $b = \alpha_n \cdots \alpha_2 \alpha_1$ with $n > 1$ is
\emph{cyclic} if $t(\alpha_n) = s(\alpha_1)$. A cyclic string $b$ is
a \emph{band} if all its positive powers $b^m$ are strings, $\alpha_1
\in Q_1^-$, $\alpha_n \in Q_1$, and $b$ is not a power of any of its
proper substrings. We write $\operatorname{Ba}(\Lambda)$ for the set
of bands up to cyclic permutation. A string algebra is \emph{domestic}
if $\operatorname{Ba}(\Lambda)$ is finite, and \emph{non-domestic}
otherwise.
\end{definition}

\begin{example}\label{ex:band-A31}
Consider the crown quiver $\tilde{A}_{3,1}$ of
Example~\ref{ex:crown-quiver}, with spine $1 \xrightarrow{\alpha_1}
2 \xrightarrow{\alpha_2} 3 \xrightarrow{\alpha_3} 4$ and bypass
arrow $\gamma \colon 1 \to 4$. The cyclic string
\[
\alpha_3 \alpha_2 \alpha_1 \gamma^{-1}
\]
is a band: it is reduced, all its positive powers are strings, and it
is primitive. Its length is $4$. Every band of $\tilde{A}_{3,1}$ is a
cyclic permutation of this string or of its inverse; so
$\tilde{A}_{3,1}$ is domestic, with
$\operatorname{Ba}(\tilde{A}_{3,1})=\{[b],[b^{-1}]\}$ modulo cyclic
permutation (equivalently, a single band up to cyclic permutation and
inversion).

The band module $B(\alpha_3 \alpha_2 \alpha_1 \gamma^{-1}, 2, \lambda)$
(for $\lambda \in k^\times$) has dimension vector $2\delta = (2, 2, 2,
2)$ because every position of the band carries a $2$-dimensional
vector space whose monodromy is a $2 \times 2$ Jordan block, not
because the band is "traversed twice". The string module
$M(\alpha_3 \alpha_2 \alpha_1 \gamma^{-1})$ has dimension vector
$(1, 1, 1, 2)$ at vertices $(1, 2, 3, 4)$: reading the string
right-to-left (so $\gamma^{-1}$ is applied first), the walk visits
vertices $4 \to 1 \to 2 \to 3 \to 4$, so vertex $4$ is counted twice
(as source of the first syllable and target of the last) and vertices
$1, 2, 3$ once each.
\end{example}

\subsection{Modules over a string algebra}
\label{sec:prelim-modules}

Let $\Lambda$ be a string algebra. Each string $v \in
\operatorname{Str}(\Lambda)$ gives a \emph{string module} $M(v)$, and
each triple $(b, n, \lambda)$ with $b \in \operatorname{Ba}(\Lambda)$,
$n \in \mathbb{Z}_{>0}$ and $\lambda \in k^\times$ gives a \emph{band
module} $B(b, n, \lambda)$. We recall from
\cite{ButlerRingel87, CrawleyBoevey89, Krause91} that:
\begin{itemize}
\item each $M(v)$ and each $B(b, n, \lambda)$ is indecomposable;
\item $M(v) \cong M(v')$ if and only if $v' = v^{\pm 1}$;
\item $B(b, n, \lambda) \cong B(b', n', \lambda')$ if and only if
  $n = n'$ and either
  \begin{itemize}
  \item $b'$ is a cyclic rotation of $b$ and $\lambda' = \lambda$, or
  \item $b'$ is a cyclic rotation of $b^{-1}$ and $\lambda' =
    \lambda^{-1}$;
  \end{itemize}
\item no string module is isomorphic to a band module;
\item every indecomposable finite dimensional $\Lambda$-module is of
  one of these two types.
\end{itemize}

The Auslander--Reiten quiver $\Gamma_\Lambda$ of $\Lambda$ has as
vertices the isomorphism classes of indecomposable finite dimensional
$\Lambda$-modules, and as arrows a $k$-basis of irreducible morphisms
between them. A \emph{graph map} $M(v) \to M(u)$ is a composite
\[
M(v) \twoheadrightarrow M(w) \hookrightarrow M(u),
\]
where $M(w)$ is determined by a factor substring of $v$ and an image
substring of $u$ (up to inversion of $w$); the graph maps form a
$k$-basis of $\Hom_A(M(v), M(u))$. Graph maps involving band modules
are described in \cite[\S2.4]{GKS21} and \cite{Krause91}.

\subsection{pp-definable subgroups and the Zimmermann-Huisgen criterion}
\label{sec:prelim-pp}

Let $A$ be a finite dimensional $k$-algebra, and let $E \in \Mod(A)$.

\begin{definition}[pp-formula]\label{def:pp-formula}
A \emph{positive-primitive formula} (abbreviated \emph{pp-formula}) in
$n$ free variables $x_1, \dots, x_n$ is an existentially quantified
system of $A$-linear equations
\[
\varphi(x_1, \dots, x_n) \;\equiv\;
\exists\, y_1, \dots, y_m\;
\biggl(\,
\bigwedge_{\ell=1}^{r}
\biggl( \sum_{j=1}^{n} x_j a_{j,\ell} +
\sum_{i=1}^{m} y_i b_{i,\ell} = 0 \biggr)
\,\biggr),
\]
where $a_{j,\ell}, b_{i,\ell} \in A$ are coefficients.
\end{definition}

For $E \in \Mod(A)$, the \emph{solution set} $\varphi(E) \subseteq
E^n$ consists of the $n$-tuples of elements of $E$ satisfying the
formula for some choice of the existential variables. It is a
$k$-subspace of $E^n$ and moreover a left $\End_A(E)$-submodule of
$E^n$ under the diagonal action. We call $\varphi(E)$ a
\emph{pp-definable subgroup} of $E^n$.

\begin{definition}[$\Sigma$-pure-injective]\label{def:sigma-PI}
A right $A$-module $E$ is \emph{pure-injective} if every pure exact
sequence $0 \to E \to Y \to Z \to 0$ in $\Mod(A)$ splits, and
\emph{$\Sigma$-pure-injective} if every direct sum $E^{(I)}$ of copies
of $E$ is pure-injective.
\end{definition}

\begin{theorem}[Zimmermann-Huisgen criterion]\label{thm:ZH}
Let $E \in \Mod(A)$. The following are equivalent.
\begin{enumerate}[label=\textup{(\roman*)}]
\item $E$ is $\Sigma$-pure-injective.
\item Every descending chain
\[
\varphi_1(E) \;\supseteq\; \varphi_2(E) \;\supseteq\;
\varphi_3(E) \;\supseteq\; \cdots
\]
of one-variable pp-definable subgroups of $E$ stabilizes.
\end{enumerate}
\end{theorem}

\begin{proof}
See \cite[Theorem~4.4.5]{Pre09}; the criterion is due to \cite{Zim77,ZH79}.
\end{proof}

We refer to condition~\textup{(ii)} of Theorem~\ref{thm:ZH} as
$(\mathrm{ZH})$, and recall from Definition~\ref{def:H} the hammock
descent condition $(\mathrm{H})$. The implication $(\mathrm{ZH})
\Rightarrow (\mathrm{H})$ is Proposition~\ref{prop:ZH-implies-H}
below.

\begin{example}\label{ex:pp-formula-S1-S2}
Let $A = k(1 \rightrightarrows 2)$ be the Kronecker algebra, and
consider the pp-formula
\[
\varphi(x) \;\equiv\; \exists y\, (x = y e_1).
\]
Then $\varphi(E)$ is the image of the projection $E \to E e_1$, i.e.,
the vertex-$1$ part of $E$. On the two simple modules:
\begin{itemize}
\item $\varphi(S_1) = S_1$, since $S_1 = S_1 e_1$;
\item $\varphi(S_2) = 0$, since $S_2 e_1 = 0$.
\end{itemize}
On the indecomposable projective $P_1 = P(1)$, one has $\varphi(P_1) =
P_1 e_1$, of dimension $1$; on the injective module $I_2 = I(2)$ of
dimension vector $(2, 1)$, one has $\varphi(I_2) = I_2 e_1$, of
dimension $2$.
\end{example}

\subsection{Endofinite and Artinian modules over the endomorphism ring}
\label{sec:prelim-endofinite}

\begin{definition}\label{def:endofinite}
A right $A$-module $M$ is \emph{endofinite} if $M$ has finite length
when viewed as a left module over $\End_A(M)$.
\end{definition}

\begin{proposition}
\label{prop:artinian-implies-ZH}
Let $M \in \Mod(A)$ be Artinian as a left $\End_A(M)$-module. Then $M$
satisfies $(\mathrm{ZH})$, hence is $\Sigma$-pure-injective. In
particular, every endofinite $M$ is $\Sigma$-pure-injective.
\end{proposition}

\begin{proof}
By Definition~\ref{def:pp-formula}, every one-variable pp-definable
subgroup of $M$ is a left $\End_A(M)$-submodule of $M$. A descending
chain of such subgroups is therefore a descending chain of
$\End_A(M)$-submodules, which stabilizes since $M$ is Artinian over
$\End_A(M)$.
\end{proof}

\begin{lemma}\label{lem:fd-endofinite}
Every finite dimensional right $A$-module $E \in \mod(A)$ is
endofinite, hence $\Sigma$-pure-injective.
\end{lemma}

\begin{proof}
The length of $E$ over $\End_A(E)$ is at most $\dim_k E < \infty$.
\end{proof}

\subsection{Ringel's classification of the Ziegler spectrum}
\label{sec:prelim-ringel}

Throughout this subsection, $A$ is additionally assumed to be
\emph{connected and representation-infinite}, so that the null root
$\delta$, the $\PP^1(k)$-family of stable tubes, and the generic
module $G$ are unique. Let $A$ be a finite dimensional tame hereditary
$k$-algebra. The Auslander--Reiten quiver $\Gamma_A$ of $\mod(A)$
splits into a preprojective component $\mathcal{P}$, a $\PP^1(k)$-family
of stable tubes $\mathcal{R} = \bigsqcup_{\lambda \in \PP^1(k)}
T_\lambda$, and a preinjective component $\mathcal{Q}$. Each stable
tube $T_\lambda$ of rank $r_\lambda \geq 1$ has a mouth consisting of
$r_\lambda$ quasi-simple regular modules $S_1, \dots, S_{r_\lambda}$
with $\tau S_{j+1} \cong S_j$ (indices modulo $r_\lambda$). For each
quasi-simple $S$ at the mouth and each $m \geq 1$, let $S[m]$ denote
the unique uniserial module of regular length $m$ with socle $S$, and
let $[m]S$ denote the unique uniserial module of regular length $m$
with \emph{top} $S$.

The socle inclusions $S[1] \hookrightarrow S[2] \hookrightarrow \cdots$
and the coray epimorphisms $\cdots \twoheadrightarrow [2]S
\twoheadrightarrow [1]S$ give the \emph{Pr\"ufer module}
\[
S[\infty] \;=\; \varinjlim_m S[m]
\]
and the \emph{adic module}
\[
\widehat{S} \;=\; \varprojlim_m [m]S.
\]
When the tube has rank $1$ one has $[m]S \cong S[m]$ and this reduces
to the usual homogeneous-tube definition. In tubes of rank $>1$ the
socle-fixed and top-fixed towers differ (for example
$\operatorname{top}(S[2]) = \tau^{-1}S \not\cong S$), so it is the
top-fixed tower that appears in the inverse limit.

Note that in a tube of rank $r$ the module $S[mr]$ has top $\tau S$, so $\varprojlim_m S[mr] \cong \widehat{\tau S}$.

\begin{theorem}[Ringel's classification]\label{thm:ringel}
Let $A$ be a finite dimensional tame hereditary $k$-algebra with
null root $\delta$. The points of $\Zg(A)$ are exhausted by:
\begin{enumerate}[label=\textup{(\arabic*)}]
\item the finite dimensional indecomposables $E \in \ind(\mod A)$;
\item the Pr\"ufer modules $S[\infty]$, one for each quasi-simple
  regular module $S \in \mathcal{R}$;
\item the adic modules $\widehat{S}$, one for each quasi-simple
  regular module $S \in \mathcal{R}$;
\item the unique generic module $G$, with $\End_A(G) \cong k(t)$ and
  $\dim_{k(t)} G = \delta$.
\end{enumerate}
\end{theorem}

\begin{proof}
See \cite[Section~6]{Rin98} and \cite[Theorem~12.2.15]{Pre09}.
\end{proof}

\begin{proposition}\label{prop:sigma-PI-four-classes}
Let $A$ be a finite dimensional tame hereditary $k$-algebra.
\begin{enumerate}[label=\textup{(\roman*)}]
\item Every finite dimensional indecomposable module satisfies
  $(\mathrm{ZH})$ and $(\mathrm{H})$.
\item Every Pr\"ufer module $S[\infty]$ is Artinian over
  $\End_A(S[\infty])$, hence satisfies $(\mathrm{ZH})$ and
  $(\mathrm{H})$.
\item Every adic module $\widehat{S}$ fails $(\mathrm{ZH})$.
\item The generic module $G$ is endofinite of endolength
  $\sum_{i \in Q_0} \delta_i$ over $\End_A(G) \cong k(t)$, hence
  satisfies $(\mathrm{ZH})$ and $(\mathrm{H})$.
\end{enumerate}
\end{proposition}

\begin{proof}
\textup{(i)} Lemma~\ref{lem:fd-endofinite} and
Proposition~\ref{prop:ZH-implies-H}.

\textup{(ii)} By \cite[Section~4]{Rin98} and
\cite[Section~12.1.2, p.~552]{Pre09}, the Pr\"ufer module $S[\infty]$
is Artinian over its endomorphism ring; see also
\cite[Lemma~5.4]{Krause98}. Then apply
Proposition~\ref{prop:artinian-implies-ZH} and
Proposition~\ref{prop:ZH-implies-H}.

\textup{(iii)} Let $T$ be the left Pr\"ufer module with $\widehat{S}\cong\Hom_k(T,k)$.
$\widehat{S}$. Since $T$ is $\Sigma$-pure-injective, the pp-type of
every element $a \in T$ is generated by a single pp-formula
$\varphi_a$, and pure-injectivity gives
$\varphi_a(T) = \End(T)a$.

Let $r$ be the rank of the tube containing $S$, let $T[m]$ be the
submodule of $T$ of regular length $m$, and let $\pi \in \End(T)$ be
an epimorphism with kernel $T[r]$ (a coray epimorphism). Pick
$0 \ne a_1 \in e_i T$ for some vertex $i$, and inductively pick
$a_{n+1} \in e_i T$ with $\pi(a_{n+1}) = a_n$. Then
$\End(T)a_n \subseteq \End(T)a_{n+1}$. Let $\ell(a)$ be the least $m$
with $a \in T[m]$. Since $\pi(T[m]) = T[m - r]$ for $m \ge r$, we
have $\ell(a_n) \le \ell(a_{n+1}) - r$. Each $T[m]$ is stable under
$\End(T)$, so $\End(T)a_n \subseteq T[\ell(a_n)]$, while
$a_{n+1} \notin T[\ell(a_n)]$. Hence the inclusion
$\End(T)a_n \subsetneq \End(T)a_{n+1}$ is strict.

Elementary duality, in the form
\[
\psi(\widehat{S}) = \operatorname{ann}\bigl((D\psi)(T)\bigr),
\]
turns this strictly ascending chain of pp-definable subgroups of $T$
into a strictly descending chain of pp-definable subgroups of
$\widehat{S}$. Hence $\widehat{S}$ fails $(\mathrm{ZH})$.

\textup{(iv)} By \cite[Section~5]{Rin98} and
\cite[Section~12.1.2, p.~553]{Pre09}, $\dim_{k(t)} G e_i = \delta_i$
for each $i \in Q_0$, and $\End_A(G) = k(t)$. The endolength is
$\sum_i \delta_i$. Then apply
Proposition~\ref{prop:artinian-implies-ZH} and
Proposition~\ref{prop:ZH-implies-H}.
\end{proof}

\begin{remark}\label{rem:CB}
Since the Krull--Gabriel dimension of a tame hereditary algebra $A$
is $2$ (\cite[Theorem~4.3]{Gei85}), the Cantor--Bendixson rank of
$\Zg(A)$ is $2$ (\cite[Theorem~8.6]{Ziegler84},
\cite[Theorem~5.3.60 and Corollary~7.3.6]{Pre09}). The four families
of Theorem~\ref{thm:ringel} are stratified by CB rank as follows:
\[
\CB(E) = \begin{cases}
0, & E \in \ind(\mod A), \\
1, & E = S[\infty] \text{ or } E = \widehat{S}, \\
2, & E = G.
\end{cases}
\]
\end{remark}

\subsection{The tame hereditary string algebra $k\tilde{A}_{p,q}$}
\label{sec:prelim-Apq}

Let $p \geq q \geq 1$. The quiver $\tilde{A}_{p,q}$ has vertices
$1, 2, \dots, N$ with $N = p + q$, a unique source $1$ and a unique
sink $N$, and consists of an upper arm of length $p$
\[
1 = u_0 \xrightarrow{\alpha_1} u_1 \xrightarrow{\alpha_2} \cdots
\xrightarrow{\alpha_p} u_p = N,
\]
and a lower arm of length $q$
\[
1 = v_0 \xrightarrow{\beta_1} v_1 \xrightarrow{\beta_2} \cdots
\xrightarrow{\beta_q} v_q = N.
\]
When $q = 1$, the lower arm is a single arrow $\gamma = \beta_1
\colon 1 \to N$; we call $\gamma$ the \emph{bypass arrow} and say
that $\tilde{A}_{p,1}$ is a \emph{crown quiver}. When $p, q \geq 2$,
both arms have internal vertices and no bypass arrow exists.

Since $A = k\tilde{A}_{p,q}$ is hereditary, the Euler form is
\[
\langle x, y \rangle \;=\; \sum_{i \in Q_0} x_i y_i -
\sum_{a \in Q_1} x_{s(a)} y_{t(a)}
\;=\; \dim_k \Hom_A(X, Y) - \dim_k \Ext^1_A(X, Y)
\]
for $X, Y \in \mod(A)$ with $\underline{\dim}\, X = x$ and
$\underline{\dim}\, Y = y$. The null root is $\delta = (1, 1, \dots,
1) \in \mathbb{Z}^N$.

\begin{lemma}[Defect formula]\label{lem:defect}
For every $y \in \mathbb{Z}^N$, the defect $\partial(y) := \langle
\delta, y \rangle$ satisfies
\[
\partial(y) \;=\; -\langle y, \delta \rangle \;=\; y_1 - y_N.
\]
Moreover, $\partial(\underline{\dim}\, X) = -1$ for every $X \in
\ind(\mathcal{P})$, $\partial(\underline{\dim}\, R) = 0$ for every
$R \in \mathcal{R}$, and $\partial(\underline{\dim}\, I) = +1$ for
every $I \in \ind(\mathcal{Q})$.
\end{lemma}

\begin{proof}
Since $\delta_i = 1$ for all $i$, we compute
\[
\langle y, \delta \rangle
= \sum_j y_j - \sum_{a \in Q_1} y_{s(a)}
= \sum_j (1 - \deg^+(j)) y_j
= y_N - y_1,
\]
since the source has outdegree $2$, the sink has outdegree $0$, and every
other vertex has outdegree $1$. Dually, using indegrees,
\[
\langle \delta, y \rangle
= \sum_j y_j - \sum_{a \in Q_1} y_{t(a)}
= \sum_j (1 - \deg^-(j)) y_j
= y_1 - y_N.
\]

The Coxeter transformation preserves the Euler form and fixes
$\delta$, so $\partial(y) = \langle \delta, y \rangle$ is constant on
$\tau$-orbits. For each indecomposable projective $P(i)$,
\[
\langle \underline{\dim}\, P(i), \delta \rangle
= \sum_j \underline{\dim}\, P(i)_j
- \sum_a \underline{\dim}\, P(i)_{s(a)}.
\]
By \eqref{eq:dim-P}, $\underline{\dim}\, P(i)_j = \#\{\text{paths } i
\to j\}$; each path from $i$ of length $\geq 1$ contributes once to
the second sum (via its last arrow), and all paths (including the
lazy path at $i$) contribute to the first sum, so the difference is
the number of lazy paths, i.e., $\delta_i = 1$. Hence
$\langle \underline{\dim}\, P(i), \delta \rangle = 1$. Dually, for
each injective $I(i)$ one has $\langle \delta, \underline{\dim}\,
I(i) \rangle = 1$. On the regular component, every quasi-simple has
$(\underline{\dim}\, S)_1 = (\underline{\dim}\, S)_N$, so $\partial = 0$
on tubes, and $\partial$ is additive. Therefore $\partial = -1$ on
$\ind(\mathcal{P})$, $\partial = 0$ on $\mathcal{R}$, and
$\partial = +1$ on $\ind(\mathcal{Q})$.
\end{proof}

\begin{example}
\label{ex:defect-A32}
For $A = k\tilde{A}_{3,2}$ with vertices $1, 2, 3, 4, 5$ (see
Example~\ref{ex:nobypass-quiver}), the indecomposable projectives
$P(i) = e_i A$ have dimension vector equal to the number of directed
paths from $i$ to $j$:
\[
\begin{array}{c|c|c}
i & \underline{\dim}\, P(i) & \partial(P(i)) \\ \hline
1 & (1, 1, 1, 1, 2) & 1 - 2 = -1 \\
2 & (0, 1, 1, 0, 1) & 0 - 1 = -1 \\
3 & (0, 0, 1, 0, 1) & 0 - 1 = -1 \\
4 & (0, 0, 0, 1, 1) & 0 - 1 = -1 \\
5 & (0, 0, 0, 0, 1) & 0 - 1 = -1
\end{array}
\]
In each case the defect is $-1$, consistent with
Lemma~\ref{lem:defect}.
\end{example}

\begin{figure}[ht]
\centering
\begin{tikzpicture}[every node/.style={font=\small}, baseline=0]
\node[circle, draw, inner sep=1pt] (1) at (0,0) {$1$};
\node[circle, draw, inner sep=1pt] (2) at (2.5,1.2) {$2$};
\node[circle, draw, inner sep=1pt] (3) at (4.5,1.2) {$3$};
\node[circle, draw, inner sep=1pt] (4) at (2.5,-1.2) {$4$};
\node[circle, draw, inner sep=1pt] (5) at (7,0) {$5$};
\draw[-{Stealth[length=2mm]}] (1) -- (2);
\draw[-{Stealth[length=2mm]}] (2) -- (3);
\draw[-{Stealth[length=2mm]}] (3) -- (5);
\draw[-{Stealth[length=2mm]}] (1) -- (4);
\draw[-{Stealth[length=2mm]}] (4) -- (5);
\draw[-{Stealth[length=2mm]}] (1) -- node[above left] {$\alpha_1$} (2);
\draw[-{Stealth[length=2mm]}] (2) -- node[below] {$\alpha_2$} (3);
\draw[-{Stealth[length=2mm]}] (3) -- node[above right] {$\alpha_3$} (5);
\draw[-{Stealth[length=2mm]}] (1) -- node[below left] {$\beta_1$} (4);
\draw[-{Stealth[length=2mm]}] (4) -- node[below right] {$\beta_2$} (5);
\node[below=3pt of 1] {\footnotesize $(1,1,1,1,2)$};
\node[above=3pt of 2] {\footnotesize $(0,1,1,0,1)$};
\node[above=3pt of 3] {\footnotesize $(0,0,1,0,1)$};
\node[below=3pt of 4] {\footnotesize $(0,0,0,1,1)$};
\node[below=3pt of 5] {\footnotesize $(0,0,0,0,1)$};
\end{tikzpicture}
\caption{The no-bypass quiver $\tilde{A}_{3,2}$ with the dimension
vector of each indecomposable projective $P(i)$ written beneath or
above the corresponding vertex. The defect $\partial(P(i))$ equals
$-1$ in each case.}
\label{fig:A32-projectives}
\end{figure}
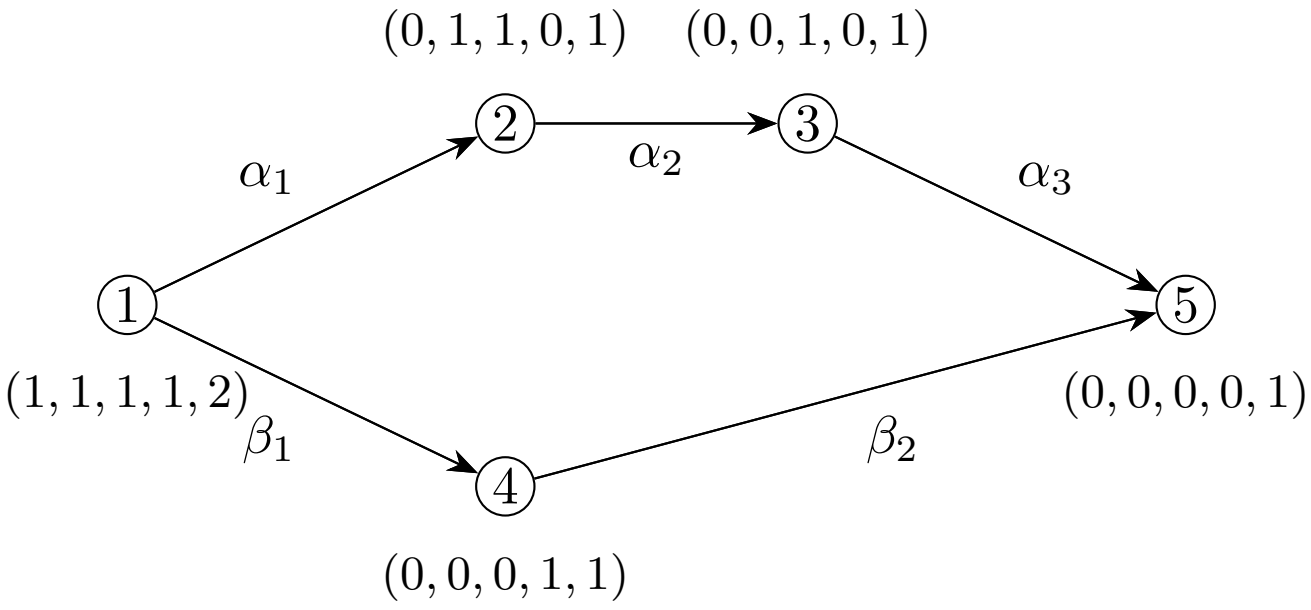

For $A = k\tilde{A}_{p,q}$, the regular component $\mathcal{R}$
consists of two \emph{boundary tubes} $T_0$ (of rank $p$) and
$T_\infty$ (of rank $q$), together with a $k^\times$-indexed family of homogeneous \emph{interior tubes} $T_\lambda$ of rank $1$. The boundary tube $T_0$ is homogeneous iff $p = 1$ (the Kronecker case, where $p = q = 1$) and non-homogeneous if $p \geq 2$; the boundary tube $T_\infty$ is homogeneous iff $q = 1$ and non-homogeneous if $q \geq 2$. The mouth of $T_0$ consists of the $p$ quasi-simples
\[
S_r^{(0)} := S(u_{p-r}) \quad (1 \leq r \leq p-1), \qquad
S_p^{(0)} := M(\beta_q \cdots \beta_1),
\]
and the mouth of $T_\infty$ consists of the $q$ quasi-simples
\[
S_s^{(\infty)} := S(v_{q-s}) \quad (1 \leq s \leq q-1), \qquad
S_q^{(\infty)} := M(\alpha_p \cdots \alpha_1),
\]
with $\sum_{r=1}^p \underline{\dim}\, S_r^{(0)} = \delta =
\sum_{s=1}^q \underline{\dim}\, S_s^{(\infty)}$. For $\lambda \in
k^\times$ and $m \geq 1$, the tube $T_\lambda$ contains a unique
uniserial module $B(\lambda, m)$ of regular length $m$, of dimension
vector $m \delta$.

\subsection{Hammock descent and pp-definability of precomposition images}
\label{sec:prelim-hammock}

\begin{lemma}
\label{lem:pp-definable-images}
Let $C_0, C \in \mod(A)$ with $m = \dim_k C_0$ and $n = \dim_k C$,
and let $f \colon C_0 \to C$ be an $A$-module homomorphism. For every
$E \in \Mod(A)$, under the evaluation embedding $\Hom_A(C_0, E)
\hookrightarrow E^m$ given by a $k$-basis of $C_0$, the image
$\im(f^* \colon \Hom_A(C, E) \to \Hom_A(C_0, E))$ is an $m$-variable
pp-definable subgroup of $E^m$.
\end{lemma}

\begin{proof}
Choose $k$-bases $(\varepsilon_1, \dots, \varepsilon_m)$ of $C_0$ and
$(\varepsilon'_1, \dots, \varepsilon'_n)$ of $C$. Let $a_1, \dots,
a_s$ be a $k$-basis of $A$, and write $\varepsilon'_j a_t = \sum_l
\varepsilon'_l r_{j,l}^{(t)}$ with $r_{j,l}^{(t)} \in k$ (right
multiplication by scalar multiples of $1_A$; $k$ is central), and
$f(\varepsilon_i) = \sum_j \varepsilon'_j \mu_{i,j}$ with $\mu_{i,j}
\in k$.

An $n$-tuple $(z_1, \dots, z_n) \in E^n$ corresponds to an $A$-linear
map $h \colon C \to E$ via $h(\varepsilon'_j) = z_j$ if and only if
$z_j a_t = \sum_l z_l r_{j,l}^{(t)}$ for all $j$ and $t$. Given such
$(z_j)$, the composite $g = h \circ f$ has coordinates
$(g(\varepsilon_1), \dots, g(\varepsilon_m)) = (y_1, \dots, y_m)$
where $y_i = \sum_j z_j \mu_{i,j}$. Conversely, every element of
$\im(f^*)$ arises this way. Hence $\im(f^*)$, viewed as a subset of
$E^m$, is cut out by the $m$-variable pp-formula
\[
\exists z_1, \dots, z_n \colon
\Bigl( \bigwedge_{j,t} z_j a_t = \sum_l z_l r_{j,l}^{(t)} \Bigr)
\wedge
\Bigl( \bigwedge_i y_i = \sum_j z_j \mu_{i,j} \Bigr).
\qedhere
\]
\end{proof}

\begin{lemma}
\label{lem:dcc-vars}
Let $E \in \Mod(A)$ be a module satisfying $(\mathrm{ZH})$. Then for
every $d \geq 1$, every descending chain $U_1 \supseteq U_2 \supseteq
\cdots$ of $d$-variable pp-definable subgroups of $E^d$ stabilizes.
\end{lemma}

\begin{proof}
Induction on $d$, the case $d = 1$ being $(\mathrm{ZH})$. Let $d \geq
2$ and let $U_1 \supseteq U_2 \supseteq \cdots$ be a descending chain
of $d$-variable pp-definable subgroups of $E^d$. For each $i$, the
projection $\pi(U_i) \subseteq E^{d-1}$ onto the first $d-1$
coordinates is a $(d-1)$-variable pp-definable subgroup (add one
existential quantifier), and the section $K(U_i) = \{x_d \colon (0,
\dots, 0, x_d) \in U_i\}$ is a one-variable pp-definable subgroup
(substitute $0$ for the first $d-1$ variables).

Both chains $\pi(U_1) \supseteq \pi(U_2) \supseteq \cdots$ and
$K(U_1) \supseteq K(U_2) \supseteq \cdots$ stabilize; let $i_0$ be
the maximum of their stabilization indices. For $i \geq i_0$, let $u
\in U_i$. Since $\pi(u) \in \pi(U_i) = \pi(U_{i+1})$, there exists
$u' \in U_{i+1}$ with $\pi(u') = \pi(u)$. Then $u - u' \in U_i$ (as
$U_{i+1} \subseteq U_i$) and $\pi(u - u') = 0$, so $u - u' = (0,
\dots, 0, t)$ with $t \in K(U_i) = K(U_{i+1})$. Hence $(0, \dots, 0,
t) \in U_{i+1}$ and $u \in U_{i+1}$. So $U_i = U_{i+1}$ for all $i
\geq i_0$.
\end{proof}

\begin{proposition}\label{prop:ZH-implies-H}
Let $A$ be a finite dimensional $k$-algebra and let $E \in \Mod(A)$
satisfy $(\mathrm{ZH})$. Then $E$ satisfies $(\mathrm{H})$.
\end{proposition}

\begin{proof}
Let $C_0 \in \ind(\mod A)$ with $d = \dim_k C_0$, and let $C_0
\xrightarrow{f_1} C_1 \xrightarrow{f_2} \cdots$ be an infinite path
of irreducible morphisms. By Lemma~\ref{lem:pp-definable-images}, each
image $\im((f_n \cdots f_1)^*)$ is a $d$-variable pp-definable
subgroup of $E^d$; these form a descending chain, which stabilizes by
Lemma~\ref{lem:dcc-vars}. Since $C_0$ and the path were arbitrary, $E$
satisfies $(\mathrm{H})$.
\end{proof}
\section{The preprojective component of $k\tilde{A}_{p,q}$}
\label{sec:structure}

This section establishes the structural properties of the preprojective
component $\mathcal{P}$ of $\Gamma_A$ for $A = k\tilde{A}_{p,q}$ with
$p \geq q \geq 1$. In \S\ref{sec:structure-mesh} we prove the bicartesian
mesh lemma. In \S\ref{sec:structure-type-I} and \S\ref{sec:structure-type-II}
we compute the cokernels of all Type~I and Type~II arrows starting at the
projective section. In \S\ref{sec:structure-east-north} we establish the
cylindrical grid structure of $\Gamma(\mathcal{P}) \cong (-\mathbb{N})
Q^{\mathrm{op}}$, and in \S\ref{sec:structure-rays} we compute the
cokernels of the East and North rays. In \S\ref{sec:structure-mouth} we
record the boundary mouth modules.

Throughout, $A = k\tilde{A}_{p,q}$ with $p \geq q \geq 1$, and we follow
the vertex and tube conventions of \S\ref{sec:prelim-Apq}. In particular
we order the mouth quasi-simple modules of the rank-$p$ boundary tube
$T_0$ and of the rank-$q$ boundary tube $T_\infty$ cyclically by
\begin{align}
S_r^{(0)} &:= S(u_{p-r}) \quad (1 \leq r \leq p - 1), &
S_p^{(0)} &:= M(\beta_q \cdots \beta_1), \label{eq:T0-mouth} \\
S_s^{(\infty)} &:= S(v_{q-s}) \quad (1 \leq s \leq q - 1), &
S_q^{(\infty)} &:= M(\alpha_p \cdots \alpha_1), \label{eq:Tinf-mouth}
\end{align}
so that $\tau S_{r+1}^{(0)} \cong S_r^{(0)}$ (indices modulo $p$),
$\tau S_{s+1}^{(\infty)} \cong S_s^{(\infty)}$ (indices modulo $q$),
and
\[
\sum_{r=1}^{p} \underline{\dim}\, S_r^{(0)} \;=\; \delta \;=\;
\sum_{s=1}^{q} \underline{\dim}\, S_s^{(\infty)}.
\]
We denote the set of all $p + q$ boundary mouth quasi-simple modules by
\[
\mathcal{M}_\partial \;:=\; \bigl\{S_1^{(0)}, \dots, S_p^{(0)}\bigr\}
\;\cup\; \bigl\{S_1^{(\infty)}, \dots, S_q^{(\infty)}\bigr\}
\;\subset\; T_0 \cup T_\infty.
\]

\subsection{Almost split sequences and the bicartesian mesh lemma}
\label{sec:structure-mesh}

Because every vertex of $Q = \tilde{A}_{p,q}$ has total degree $2$, every
almost split sequence in the preprojective component $\mathcal{P}$ has a
middle term that decomposes into exactly two indecomposable summands:
\begin{equation}\label{eq:almost-split}
0 \longrightarrow X \xrightarrow{\;\binom{u_1}{u_2}\;} Y_1 \oplus Y_2
\xrightarrow{\;(v_1,\, -v_2)\;} \tau^{-1}X \longrightarrow 0.
\end{equation}
In the Auslander--Reiten quiver $\Gamma(\mathcal{P})$, \eqref{eq:almost-split}
corresponds to the commutative mesh square
\begin{equation}\label{eq:mesh}
\begin{tikzcd}[column sep=normal, row sep=normal]
X \arrow[r, "u_1"] \arrow[d, "u_2"'] & Y_1 \arrow[d, "v_1"] \\
Y_2 \arrow[r, "v_2"'] & \tau^{-1}X
\end{tikzcd} \qquad (v_1 u_1 = v_2 u_2).
\end{equation}

\begin{lemma}\label{lem:bicartesian-mesh}
For every almost split sequence \eqref{eq:almost-split} in $\mod(A)$, the
commutative square \eqref{eq:mesh} is bicartesian (both a pullback and a
pushout) in $\mod(A)$. Consequently:
\begin{enumerate}[label=\textup{(\roman*)}]
\item $\ker(u_1) \cong \ker(v_2)$ and $\ker(u_2) \cong \ker(v_1)$; in
particular, $u_1$ (resp.\ $u_2$) is a monomorphism if and only if $v_2$
(resp.\ $v_1$) is a monomorphism.
\item $\coker(u_1) \cong \coker(v_2)$ and $\coker(u_2) \cong \coker(v_1)$.
\end{enumerate}
\end{lemma}

\begin{proof}
Exactness of \eqref{eq:almost-split} at $X$ says $\binom{u_1}{u_2}$ is
the kernel of $(v_1, -v_2)$, i.e., $X \cong Y_1 \times_{\tau^{-1}X} Y_2$.
Exactness at $Y_1 \oplus Y_2$ says $(v_1, -v_2)$ is the cokernel of
$\binom{u_1}{u_2}$, i.e., $\tau^{-1}X \cong Y_1 \sqcup_X Y_2$. In any
pullback square in an abelian category, $\ker(u_1) \cong \ker(v_2)$ and
$\ker(u_2) \cong \ker(v_1)$; in any pushout square the dual
isomorphisms hold.
\end{proof}

\begin{remark}[Convention]\label{rem:ass-convention}
In this paper, ``the almost split sequence at $X$'' refers to the
sequence \eqref{eq:almost-split} written with $X$ as the leftmost
term, i.e., $0 \to X \to Y_1 \oplus Y_2 \to \tau^{-1}X \to 0$; in
standard terminology this is the almost split sequence ending at
$\tau^{-1}X$ (starting at $X$).
\end{remark}

\begin{example}
\label{ex:almost-split-A21}
Consider the crown quiver $\tilde{A}_{2,1}$ with vertices $1, 2, 3$,
spine $\alpha_1 \colon 1 \to 2$, $\alpha_2 \colon 2 \to 3$, and
bypass $\gamma \colon 1 \to 3$. The projectives have dimension vectors
\[
\underline{\dim}\, P(3) = (0, 0, 1), \quad
\underline{\dim}\, P(2) = (0, 1, 1), \quad
\underline{\dim}\, P(1) = (1, 1, 2).
\]
The sink $N = 3$ has two incoming arrows ($\alpha_2$ and $\gamma$), so
the middle term of the almost split sequence at $P(3)$ is $P(2) \oplus
P(1)$. The sequence is
\[
0 \longrightarrow P(3) \longrightarrow P(2) \oplus P(1)
\longrightarrow \tau^{-1}P(3) \longrightarrow 0,
\]
with $\underline{\dim}\, \tau^{-1}P(3) = (0, 1, 1) + (1, 1, 2) - (0,
0, 1) = (1, 2, 2)$. The mesh square \eqref{eq:mesh} is
\[
\begin{tikzcd}
P(3) \arrow[r] \arrow[d] & P(2) \arrow[d] \\
P(1) \arrow[r] & \tau^{-1}P(3)
\end{tikzcd}.
\]
The horizontal arrow $P(3) \hookrightarrow P(2)$ is the Type~I
inclusion for $\alpha_2$, with cokernel $S(2) = S_1^{(0)} \in T_0$
(Lemma~\ref{lem:type-I-cokers}\textup{(i)}). The vertical arrow
$P(3) \hookrightarrow P(1)$ is the Type~I inclusion for $\gamma$, with
cokernel $M(\alpha_2 \alpha_1) = S_1^{(\infty)} \in T_\infty$
(Lemma~\ref{lem:type-I-cokers}\textup{(ii)}). By
Lemma~\ref{lem:bicartesian-mesh}, the cokernel of the opposite side
$P(1) \hookrightarrow \tau^{-1}P(3)$ equals
$\coker(P(3) \hookrightarrow P(2)) = S_1^{(0)}$, and the cokernel of
the opposite side $P(2) \hookrightarrow \tau^{-1}P(3)$ equals
$\coker(P(3) \hookrightarrow P(1)) = S_1^{(\infty)}$.
\end{example}

\subsection{Type I arrows and their cokernels}
\label{sec:structure-type-I}

The indecomposable projectives $\{P(i) \mid i \in Q_0\}$ form a faithful
section $\Sigma \cong Q^{\mathrm{op}}$ of $\Gamma(\mathcal{P})$; see
\cite[Proposition~VIII.2.1(a)]{ASS06}. For an arrow $x \to i$ in $Q$,
left multiplication on $A$ by that arrow defines an irreducible
monomorphism $P(i) \hookrightarrow P(x)$ in $\Sigma$, called a
\emph{Type~I arrow}.

\begin{lemma}\label{lem:type-I-cokers}
Every Type~I arrow is a monomorphism whose cokernel lies in
$\mathcal{M}_\partial$. More precisely:
\begin{enumerate}[label=\textup{(\roman*)}]
\item For an upper-arm arrow $\alpha_a \colon u_{a-1} \to u_a$, the
  cokernel of the Type~I map $P(u_a) \hookrightarrow P(u_{a-1})$ is
  \[
  \coker\bigl(P(u_a)\hookrightarrow P(u_{a-1})\bigr)
  \;\cong\;
  \begin{cases}
  M(\beta_q\cdots\beta_1) = S_p^{(0)}, & a = 1,\\[2mm]
  S(u_{a-1}) = S_{p+1-a}^{(0)}, & 2 \le a \le p-1
  \quad\text{(only if }p \ge 3\text{)},\\[2mm]
  S(u_{p-1}) = S_1^{(0)}, & a = p
  \quad\text{(only if }p \ge 2\text{)}.
  \end{cases}
  \]
  When $p = 1$, the only upper-arm arrow is $a = 1 = p$, and the
  cokernel is $S_p^{(0)} = S_1^{(0)} = M(\beta_q\cdots\beta_1)$.
\item For a lower-arm arrow $\beta_b \colon v_{b-1} \to v_b$, the
  cokernel of the Type~I map $P(v_b) \hookrightarrow P(v_{b-1})$ is
  \[
  \coker\bigl(P(v_b)\hookrightarrow P(v_{b-1})\bigr)
  \;\cong\;
  \begin{cases}
  M(\alpha_p\cdots\alpha_1) = S_q^{(\infty)}, & b = 1,\\[2mm]
  S(v_{b-1}) = S_{q+1-b}^{(\infty)}, & 2 \le b \le q-1
  \quad\text{(only if }q \ge 3\text{)},\\[2mm]
  S(v_{q-1}) = S_1^{(\infty)}, & b = q
  \quad\text{(only if }q \ge 2\text{)}.
  \end{cases}
  \]
  When $q = 1$, the only lower-arm arrow is $b = 1 = q$, and the
  cokernel is $S_q^{(\infty)} = S_1^{(\infty)} = M(\alpha_p\cdots\alpha_1)$.
\end{enumerate}
\end{lemma}

\begin{proof}
For each vertex $i \in Q_0$, the projective $P(i) = e_i A$ has $k$-basis
consisting of all directed paths in $Q$ starting at $i$, so
\begin{equation}\label{eq:dim-P}
\bigl(\underline{\dim}\, P(i)\bigr)_j \;=\;
\#\{\text{directed paths in } Q \text{ from } i \text{ to } j\}.
\end{equation}
For an upper-arm arrow $\alpha_a \colon u_{a-1} \to u_a$, left
multiplication by $\alpha_a$ embeds $P(u_a)$ into $P(u_{a-1})$ as the
subspace spanned by all paths beginning with $\alpha_a$.

If $a = 1$, the quotient has basis consisting of the lazy path at $1$
together with the directed paths along the lower arm
$1 = v_0 \to v_1 \to \cdots \to v_q = N$; hence the quotient is
$M(\beta_q\cdots\beta_1) = S_p^{(0)}$.

If $2 \le a \le p-1$, the only surviving basis element is the lazy path
at $u_{a-1}$, so the quotient is $S(u_{a-1}) = S_{p+1-a}^{(0)}$.

If $a = p$ and $p \ge 2$, again only the lazy path at $u_{p-1}$ survives,
so the quotient is $S(u_{p-1}) = S_1^{(0)}$. When $p = 1$, the cases
$a = 1$ and $a = p$ coincide and the first formula applies. Part
\textup{(ii)} is symmetric.
\end{proof}

\begin{example}\label{ex:type-I-A32}
In the quiver $\tilde{A}_{3,2}$ with spine $1 \xrightarrow{\alpha_1} 2
\xrightarrow{\alpha_2} 3 \xrightarrow{\alpha_3} 5$ and lower arm $1
\xrightarrow{\beta_1} 4 \xrightarrow{\beta_2} 5$, consider the
upper-arm arrow $\alpha_3 \colon 3 \to 5$. The corresponding Type~I
arrow is $P(5) \hookrightarrow P(3)$. By \eqref{eq:dim-P}, $\underline
{\dim}\, P(5) = (0, 0, 0, 0, 1)$ and $\underline{\dim}\, P(3) = (0, 0,
1, 0, 1)$. The quotient has dimension vector $(0, 0, 1, 0, 0) = S(3) =
S_1^{(0)} \in T_0$, matching Lemma~\ref{lem:type-I-cokers}\textup{(i)}.
\end{example}

\subsection{Type II arrows and their cokernels}
\label{sec:structure-type-II}

The arrows in $\Gamma(\mathcal{P}) \cong (-\mathbb{N}) Q^{\mathrm{op}}$
starting at a projective $P(x)$ are the Type~I arrows $P(x) \to P(z)$
(incoming arrows $z \to x$ in $Q$) and the \emph{Type~II arrows} $P(x)
\to \tau^{-1}P(y)$ (outgoing arrows $x \to y$ in $Q$).

\begin{lemma}\label{lem:type-II-cokers}
Every Type~II arrow $P(x) \to \tau^{-1}P(y)$ is a monomorphism whose
cokernel lies in $\mathcal{M}_\partial$. Specifically:
\begin{enumerate}[label=\textup{(\roman*)}]
\item For every upper-arm arrow $u_{a-1} \to u_a$, the Type~II arrow
$P(u_{a-1}) \to \tau^{-1}P(u_a)$ has cokernel $\cong S_1^{(\infty)} \in
T_\infty$.
\item For every lower-arm arrow $v_{b-1} \to v_b$, the Type~II arrow
$P(v_{b-1}) \to \tau^{-1}P(v_b)$ has cokernel $\cong S_1^{(0)} \in T_0$.
\end{enumerate}
\end{lemma}

\begin{proof}
At the sink $N$, the almost split sequence is $0 \to P(N) \to
P(u_{p-1}) \oplus P(v_{q-1}) \to \tau^{-1}P(N) \to 0$. Applying
Lemma~\ref{lem:bicartesian-mesh} and Lemma~\ref{lem:type-I-cokers}
gives the result at $a = p$ and $b = q$. For an internal upper-arm
vertex $u_a$ ($1 \leq a \leq p-1$), the almost split sequence at
$P(u_a)$ is $0 \to P(u_a) \to P(u_{a-1}) \oplus \tau^{-1}P(u_{a+1})
\to \tau^{-1}P(u_a) \to 0$; the mesh lemma then gives $\coker\bigl(P
(u_{a-1}) \hookrightarrow \tau^{-1}P(u_a)\bigr) \cong \coker\bigl(P
(u_a) \hookrightarrow \tau^{-1}P(u_{a+1})\bigr)$, and downward
induction on $a$ yields the result. Part \textup{(ii)} is symmetric.
\end{proof}

\begin{example}\label{ex:type-II-A32}
Consider the upper-arm arrow $\alpha_1 \colon 1 \to 2$ in
$\tilde{A}_{3,2}$. The corresponding Type~II arrow is $P(1) \to \tau^{-1}P
(2)$. Using $\underline{\dim}\, P(1) = (1, 1, 1, 1, 2)$ and the almost
split sequences at $P(3)$ and $P(2)$, one computes
\[
\underline{\dim}\,\tau^{-1}P(5) = (0,0,1,1,1), \qquad
\underline{\dim}\,\tau^{-1}P(3) = (0,1,1,1,1),
\]
and hence
\[
\underline{\dim}\, \tau^{-1}P(2) = (1, 1, 1, 2, 2).
\]
The cokernel of $P(1) \to \tau^{-1}P(2)$ has dimension vector
$(1, 1, 1, 2, 2) - (1, 1, 1, 1, 2) = (0, 0, 0, 1, 0) = S(4) =
S_1^{(\infty)} \in T_\infty$, matching
Lemma~\ref{lem:type-II-cokers}\textup{(i)}.
\end{example}

\subsection{The cylindrical grid}
\label{sec:structure-east-north}

The projective section $\Sigma \cong Q^{\mathrm{op}}$ gives an
identification of $\Gamma(\mathcal{P})$ with the cylindrical grid
$\mathbb{N}^2 / \langle (p, -q) \rangle$.

\begin{lemma}\label{lem:east-north}
On $\mathbb{N}^2$, let $\sim$ denote the equivalence relation generated
by $(i + p, j) \sim (i, j + q)$. Place the $N = p + q$ indecomposable
projectives on the boundary by
\[
C(0, 0) := P(N), \quad C(r, 0) := P(u_{p-r}) \quad (1 \leq r \leq p-1),
\]
\[
C(0, s) := P(v_{q-s}) \quad (1 \leq s \leq q-1), \quad
C(p, 0) = C(0, q) := P(1).
\]
Then:
\begin{enumerate}[label=\textup{(\roman*)}]
\item Every $(i, j) \in \mathbb{N}^2$ is $\sim$-equivalent to a unique
pair of the form $(i_0 + m, j_0 + m)$ with $(i_0, j_0) \in \mathcal{B}
:= \{(0, 0)\} \cup \{(r, 0) : 1 \leq r \leq p-1\} \cup \{(0, s) : 1 \leq
s \leq q-1\} \cup \{(p, 0)\}$ and $m \in \mathbb{N}$. Setting $C(i, j)
:= \tau^{-m} C(i_0, j_0)$ gives a bijection $\mathbb{N}^2 / {\sim} \to
\ind(\mathcal{P})$ satisfying $C(i + p, j) = C(i, j + q)$ and
$\tau^{-1} C(i, j) = C(i + 1, j + 1)$.
\item For every $(i, j)$, the almost split sequence at $C(i, j)$ is the
elementary unit-square mesh
\begin{equation}\label{eq:grid-mesh}
0 \to C(i, j) \xrightarrow{\;\binom{e_{i, j}}{n_{i, j}}\;}
C(i+1, j) \oplus C(i, j+1)
\xrightarrow{\;(-n_{i+1, j},\, e_{i, j+1})\;}
C(i+1, j+1) \to 0.
\end{equation}
\item Every arrow in $\Gamma(\mathcal{P})$ is a monomorphism. The East
arrow $e_{i, j}$ and the North arrow $n_{i, j}$ have cokernels
\begin{equation}\label{eq:grid-cokers}
\coker(e_{i, j}) \cong S_{(i \bmod p) + 1}^{(0)} \in T_0, \qquad
\coker(n_{i, j}) \cong S_{(j \bmod q) + 1}^{(\infty)} \in T_\infty.
\end{equation}
\end{enumerate}
\end{lemma}

\begin{proof}
\textup{(i)} Under $(i, j) \mapsto (i + p, j - q)$ the difference $i -
j$ shifts by $p + q = N$, and $qi + pj$ is invariant. On the boundary
points of $\mathcal{B}$ the integers $i_0 - j_0$ take the values $0;\,
1, \dots, p-1;\, -1, \dots, -(q-1);\, p$, which are pairwise distinct
modulo $N$. So every $(i, j)$ has a unique $(i_0, j_0) \in \mathcal{B}$
and integer $k$ with $(i - j) - (i_0 - j_0) = k(p+q)$. Setting $m := i
- i_0 - kp = j - j_0 + kq$ gives $(i, j) = (i_0 + m + kp, j_0 + m -
kq) \sim (i_0 + m, j_0 + m)$ and $qi + pj = qi_0 + pj_0 + m(p+q)$. To
see $m \geq 0$: if $k \geq 0$ and $i_0 > 0$, then $j_0 = 0$ and $m = j
+ kq \geq 0$; if $k \geq 0$ and $i_0 = 0$, then $m = i \geq 0$ when
$k = 0$ and $m = j - j_0 + kq \geq 1$ when $k \geq 1$; if $k \leq -1$,
then $m = i - i_0 + |k|p \geq -p + |k|p \geq 0$. Finally
$\tau^{-1}C(i, j) = C(i + 1, j + 1)$ since $(i+1, j+1)$ has the same
$(i_0, j_0, k)$ and parameter $m + 1$.

\textup{(ii)} At $m = 0$, the standard almost split sequences for
projectives evaluate explicitly to \eqref{eq:grid-mesh}. We spell out
the four boundary cases. Let the Type~I arrows be inclusions.

\emph{Case $C(0,0) = P(N)$.} The almost split sequence at $P(N)$ is
\[
0 \to P(N) \to P(u_{p-1}) \oplus P(v_{q-1}) \to \tau^{-1}P(N) \to 0.
\]
In the grid, $C(1,0) = P(u_{p-1})$ and $C(0,1) = P(v_{q-1})$ by the
boundary assignments, and $C(1,1) = \tau^{-1}C(0,0) = \tau^{-1}P(N)$.
So \eqref{eq:grid-mesh} at $(0,0)$ is this sequence.

\emph{Case $C(r,0) = P(u_{p-r})$ for $1 \le r \le p-1$.} Write $a :=
p - r \in \{1,\dots,p-1\}$. The almost split sequence at $P(u_a)$ is
\[
0 \to P(u_a) \to P(u_{a-1}) \oplus \tau^{-1}P(u_{a+1})
\to \tau^{-1}P(u_a) \to 0.
\]
Here $C(r+1, 0) = P(u_{p-r-1}) = P(u_{a-1})$, $C(r, 1) =
\tau^{-1}C(r-1, 0) = \tau^{-1}P(u_{p-r+1}) = \tau^{-1}P(u_{a+1})$,
and $C(r+1, 1) = \tau^{-1}C(r, 0) = \tau^{-1}P(u_a)$. So
\eqref{eq:grid-mesh} at $(r, 0)$ is this sequence.

\emph{Case $C(0,s) = P(v_{q-s})$ for $1 \le s \le q-1$.} Write $b :=
q - s \in \{1,\dots,q-1\}$. The almost split sequence at $P(v_b)$ is
\[
0 \to P(v_b) \to P(v_{b-1}) \oplus \tau^{-1}P(v_{b+1})
\to \tau^{-1}P(v_b) \to 0.
\]
Here $C(0, s+1) = P(v_{q-s-1}) = P(v_{b-1})$, $C(1, s) =
\tau^{-1}C(0, s-1) = \tau^{-1}P(v_{q-s+1}) = \tau^{-1}P(v_{b+1})$
when $s \ge 1$, and $C(1, s+1) = \tau^{-1}C(0, s) = \tau^{-1}P(v_b)$.
So \eqref{eq:grid-mesh} at $(0, s)$ is this sequence.

\emph{Case $C(p,0) = P(1) = P(u_0) = P(v_0)$.} The almost split
sequence at $P(1)$ is
\[
0 \to P(1) \to \tau^{-1}P(u_1) \oplus \tau^{-1}P(v_1)
\to \tau^{-1}P(1) \to 0.
\]
Here $C(p,1) = \tau^{-1}C(p-1, 0) = \tau^{-1}P(u_1)$ and, using the
reduction $C(p+1, 0) = C(1, q)$ (from $C(i+p, j) = C(i, j+q)$), one
gets $C(1, q) = \tau^{-1}C(0, q-1) = \tau^{-1}P(v_1)$ for $q \ge 2$,
and $C(1, 1) = \tau^{-1}P(N) = \tau^{-1}P(v_1)$ for $q = 1$. In both
cases $C(p+1, 0) = \tau^{-1}P(v_1)$. And $C(p+1,1) = \tau^{-1}C(p,0)
= \tau^{-1}P(1)$. So \eqref{eq:grid-mesh} at $(p, 0)$ is this
sequence.

For general $(i,j) = (i_0 + m, j_0 + m)$ with $(i_0,j_0) \in
\mathcal{B}$ and $m \ge 0$, apply $\tau^{-m}$ to the mesh at
$(i_0, j_0)$; since $\tau^{-1}C(i,j) = C(i+1,j+1)$, this gives
\eqref{eq:grid-mesh} at $(i,j)$.

\textup{(iii)} By Lemma~\ref{lem:type-I-cokers}, along $j = 0$ the East
arrow $e_{i, 0}$ has cokernel $S_{i+1}^{(0)} \in T_0$ for $0 \leq i
\leq p-1$; along $i = 0$ the North arrow $n_{0, j}$ has cokernel
$S_{j+1}^{(\infty)} \in T_\infty$ for $0 \leq j \leq q-1$. By
Lemma~\ref{lem:bicartesian-mesh} applied to \eqref{eq:grid-mesh},
$\coker(e_{i, j+1}) \cong \coker(e_{i, j})$ and $\coker(n_{i+1, j})
\cong \coker(n_{i, j})$; induction on $j$ and cylindricity give
\eqref{eq:grid-cokers}. That every grid arrow is a monomorphism
follows from Lemma~\ref{lem:preproj-mono} below, applied to the
nonzero morphisms $e_{i,j}$, $n_{i,j}$.
\end{proof}

\begin{remark}[All irreducible morphisms between grid neighbours]
\label{rem:all-irreducibles-grid}
The arrows $e_{i,j}$ and $n_{i,j}$ of \eqref{eq:grid-mesh} are chosen
representatives in all cases. More precisely:
\begin{enumerate}[label=\textup{(\roman*)}]
\item If $p, q \ge 2$, then by Lemma~\ref{lem:arm-separation}
  (\S\ref{sec:no-bypass-separation}) the space
  $\Hom_A(C(i,j), C(i+1,j))$ is $1$-dimensional, spanned by $e_{i,j}$;
  similarly $\Hom_A(C(i,j), C(i,j+1))$ is $1$-dimensional, spanned by
  $n_{i,j}$. So every irreducible morphism between grid neighbours is
  a nonzero multiple of a chosen representative.
\item If $q = 1 < p$, then $\Hom_A(C(i,j), C(i,j+1))$ is
  $2$-dimensional, and every irreducible morphism
  $C(i,j) \to C(i,j+1)$ has the form $a\,n_{i,j} + b\,\Phi_p^{(0)}$
  with $a \neq 0$, where $\Phi_p^{(0)}$ is the $p$-step East spine
  composite (a class in $\rad^p \subseteq \rad^2$).
\item If $p = q = 1$ (Kronecker), then $\Hom_A(C(i,j), C(i+1,j))$ is
  $2$-dimensional, and every irreducible morphism
  $C(i,j) \to C(i+1,j)$ has the form $a\,e_{i,j} + b\,n_{i,j}$ with
  $(a,b) \neq (0,0)$.
\end{enumerate}
This is important because Definition~\ref{def:H} quantifies over all
irreducible morphisms, not only over the chosen basis elements.
\end{remark}

\begin{lemma}
\label{lem:preproj-mono}
Let $f \colon X \to Y$ be a nonzero morphism between indecomposable
preprojective modules. Then $f$ is a monomorphism.
\end{lemma}

\begin{proof}
Both $\operatorname{Ker}f$ and $\operatorname{Im}f$ are preprojective, (the preprojective component is closed under kernels and images of maps
between its objects, being the category of $\tau^{-m}P(i)$). Additivity
of the defect (Lemma~\ref{lem:defect}) gives
\[
-1 = \partial(X) = \partial(\operatorname{Ker}f)
+ \partial(\operatorname{Im}f).
\]
If $\operatorname{Ker}f \neq 0$, then
$\partial(\operatorname{Ker}f) \le -1$, and also
$\partial(\operatorname{Im}f) \le -1$, so the right-hand side is
$\le -2$, contradicting the left-hand side $-1$. Hence
$\operatorname{Ker}f = 0$.
\end{proof}

\subsection{East and North rays and their cokernels}
\label{sec:structure-rays}

\begin{definition}[East and North rays]\label{def:east-north-rays}
Let $X = C(i_0, j_0) \in \ind(\mathcal{P})$. The \emph{East ray from
$X$} is the infinite path $C(i_0, j_0) \xrightarrow{e_{i_0, j_0}}
C(i_0 + 1, j_0) \xrightarrow{e_{i_0 + 1, j_0}} \cdots$. The
\emph{North ray} is defined symmetrically with North arrows.
\end{definition}

\begin{lemma}\label{lem:tube-ext-closed}
Let $T$ be a tube in the regular component $\mathcal{R}$ of
$k\tilde{A}_{p,q}$. The subcategory $\mathrm{add}(T)$ is closed under
extensions: if $0 \to X \to Z \to Y \to 0$ is exact with $X, Y \in
\mathrm{add}(T)$, then $Z \in \mathrm{add}(T)$.
\end{lemma}

\begin{proof}
Let $Z'$ be an indecomposable summand of $Z$, with $\iota \colon Z' \to Z$
and $\pi \colon Z \to Z'$ satisfying $\pi \iota = 1$, and suppose $Z'
\notin \mathrm{add}(T)$.

\emph{Case 1: $Z'$ is preprojective.} Then $\Hom_A(X, Z') = \Hom_A(Y,
Z') = 0$ by the orthogonality between the regular and preprojective
components. So $\pi \circ j = 0$, where $j \colon X \to Z$ is the
inclusion. Hence $\pi$ factors through $Y$; but $\Hom_A(Y, Z') = 0$, so
$\pi = 0$, a contradiction.

\emph{Case 2: $Z'$ is preinjective, or lies in a tube $T' \neq T$.}
Then $\Hom_A(Z', X) = \Hom_A(Z', Y) = 0$ by the same orthogonality. So
$g \circ \iota = 0$, where $g \colon Z \to Y$ is the projection. Hence
$\iota$ factors through $X$; but $\Hom_A(Z', X) = 0$, so $\iota = 0$, a
contradiction.
\end{proof}

\begin{lemma}[Cokernels of East and North rays]\label{lem:coker-rays}
Let $X = C(i_0, j_0)$, and set $r := (i_0 \bmod p) + 1$ and $s := (j_0
\bmod q) + 1$.
\begin{enumerate}[label=\textup{(\roman*)}]
\item For every $k \geq 1$, the $k$-step East composite $\Phi_k^{(0)}
\colon C(i_0, j_0) \hookrightarrow C(i_0 + k, j_0)$ has cokernel
$S_r^{(0)}[k] \in T_0$; at $k = mp$, the cokernel has dimension vector
$m\delta$.
\item For every $k \geq 1$, the $k$-step North composite
$\Phi_k^{(\infty)} \colon C(i_0, j_0) \hookrightarrow C(i_0, j_0 + k)$
has cokernel $S_s^{(\infty)}[k] \in T_\infty$; at $k = mq$, the
cokernel has dimension vector $m\delta$.
\end{enumerate}
\end{lemma}

\begin{proof}
We prove \textup{(i)}; \textup{(ii)} is symmetric.

\emph{Step 1 (the cokernel lies in $\mathrm{add}(T_0)$, with a
filtration).} For $0 \leq j \leq k-1$, let $e_j := e_{i_0 + j, j_0}
\colon C(i_0 + j, j_0) \to C(i_0 + j + 1, j_0)$. By
Lemma~\ref{lem:east-north}\textup{(iii)}, $\coker(e_j) \cong
S_{r+j}^{(0)}$ (indices modulo $p$). We prove by induction on $k \geq 1$
that $R_k := \coker(\Phi_k^{(0)}) \in \mathrm{add}(T_0)$ with a regular
filtration whose successive subquotients are $S_r^{(0)}, \dots,
S_{r+k-1}^{(0)}$.

Base case $k = 1$: $R_1 = \coker(e_0) = S_r^{(0)} \in T_0$.

Induction step. Write $\Phi_{k-1} \colon C(i_0, j_0) \to C(i_0 + k - 1,
j_0)$ and $\Phi_k = e_{k-1} \circ \Phi_{k-1}$. Applying the snake lemma
to the map of short exact sequences
\[
\begin{tikzcd}
0 \arrow[r] & C(i_0, j_0) \arrow[r, "\Phi_{k-1}"] \arrow[d, equal] &
C(i_0 + k - 1, j_0) \arrow[r] \arrow[d, "e_{k-1}"] & R_{k-1} \arrow[r]
\arrow[d] & 0 \\
0 \arrow[r] & C(i_0, j_0) \arrow[r, "\Phi_k"'] &
C(i_0 + k, j_0) \arrow[r] & R_k \arrow[r] & 0
\end{tikzcd}
\]
produces the exact sequence
\begin{equation}\label{eq:coker-recursion}
0 \to R_{k-1} \to R_k \to S_{r+k-1}^{(0)} \to 0.
\end{equation}
Both $R_{k-1}$ and $S_{r+k-1}^{(0)}$ lie in $\mathrm{add}(T_0)$. By
Lemma~\ref{lem:tube-ext-closed}, $\mathrm{add}(T_0)$ is closed under extensions, so $R_k \in \mathrm{add}(T_0)$; the filtration of $R_{k-1}$ concatenated with $S_{r+k-1}^{(0)}$ gives the filtration of $R_k$.

\emph{Step 2 (simple top).} Set $C := C(i_0, j_0)$ and $C' := C(i_0 +
k, j_0)$, and abbreviate $S_j := S_j^{(0)}$ for $1 \leq j \leq p$. The
module $C'$ is preprojective, so $\Ext^1_A(C', -)$ vanishes on regular
modules. Therefore
\[
\begin{aligned}
\sum_{j=1}^{p} \dim_k \Hom_A(C', S_j)
&= \sum_{j=1}^{p} \langle \underline{\dim}\, C',\, \underline{\dim}\, S_j \rangle \\
&= \Bigl\langle \underline{\dim}\, C',\, \sum_{j=1}^{p} \underline{\dim}\, S_j \Bigr\rangle
= \langle \underline{\dim}\, C',\, \delta \rangle
= -\partial(C') = 1,
\end{aligned}
\]
using $\sum_j \underline{\dim}\, S_j = \delta$ and
Lemma~\ref{lem:defect}. Now apply $\Hom_A(-, S_j)$ to the short exact
sequence $0 \to C \xrightarrow{\Phi_k^{(0)}} C' \to R_k \to 0$; this gives
\[
0 \to \Hom_A(R_k, S_j) \to \Hom_A(C', S_j) \to \Hom_A(C, S_j).
\]
The map $\Hom_A(C', S_j) \to \Hom_A(C, S_j)$ need not vanish, but we do
not need it to: from the exact sequence we only obtain
$\dim_k \Hom_A(R_k, S_j) \leq \dim_k \Hom_A(C', S_j)$ for every $j$.
Summing over $j$ and using the sum identity established above,
\[
\sum_{j=1}^{p} \dim_k \Hom_A(R_k, S_j)
\;\leq\; \sum_{j=1}^{p} \dim_k \Hom_A(C', S_j) \;=\; 1.
\]
Since $R_k \neq 0$, its top is nonzero, so the sum on the left is at
least $1$. Hence $\sum_j \dim_k \Hom_A(R_k, S_j) = 1$. The multiplicity
of a simple $S_j$ in $\operatorname{top}(R_k)$ (all tops in Steps 2--3
are taken in the length category $\mathrm{add}(T_0)$, whose simple
objects are $S_1, \dots, S_p$) equals $\dim_k \Hom_A(R_k, S_j)$, so
$\operatorname{top}(R_k)$ consists of a single simple. By
\eqref{eq:coker-recursion} there is a surjection $R_k
\twoheadrightarrow S_{r+k-1}^{(0)}$, so the unique simple top is
$S_{r+k-1}^{(0)}$:
\[
\operatorname{top}(R_k) \;=\; S_{r+k-1}^{(0)}.
\]

\emph{Step 3 (identification).} By Step 2, $R_k$ has simple top
$S_{r+k-1}^{(0)}$ in $\mathrm{add}(T_0)$, so it is indecomposable and
uniserial. It contains $R_1 = S_r^{(0)}$ as a submodule (from the
recursion \eqref{eq:coker-recursion} at $k = 1$), hence its socle is
$S_r^{(0)}$. Its regular length is $k$ (from the filtration), so
$R_k \cong S_r^{(0)}[k]$. At $k = mp$, each $S_j$ appears with
multiplicity $m$ in the filtration, so $\underline{\dim}\, R_{mp} = m
\delta$.
\end{proof}

\begin{remark}\label{rem:top-Sr-mp}
Recall the standard formula $\operatorname{top}(S_r[m]) =
\tau^{-(m-1)} S_r$ for a regular uniserial module with socle $S_r$
and length $m$. In particular,
$\operatorname{top}(S_r[mp]) = \tau^{-(mp-1)} S_r = \tau S_r = S_{r-1}$
for every $p$, using $\tau^p = 1$ and $\tau S_{r+1} = S_r$. This is
consistent with the computation $\operatorname{top}(R_k) =
S_{r+k-1}^{(0)}$ of Step 2: at $k = mp$ both give $S_{r-1}^{(0)}$.
\end{remark}

\begin{example}[East ray from the sink in $\tilde{A}_{2,2}$]
\label{ex:east-ray-A22}
Consider the quiver $\tilde{A}_{2,2}$ with vertices $1, 2, 3, 4$,
upper arm $1 \xrightarrow{\alpha_1} 2 \xrightarrow{\alpha_2} 4$, and
lower arm $1 \xrightarrow{\beta_1} 3 \xrightarrow{\beta_2} 4$. The
boundary points of the cylindrical grid are
\[
C(0, 0) = P(4), \quad C(1, 0) = P(2), \quad C(0, 1) = P(3), \quad
C(2, 0) = C(0, 2) = P(1).
\]
The East ray from $C(0, 0) = P(4)$ begins
\[
P(4) \xrightarrow{\;S(2)\;} P(2) \xrightarrow{\;M(\beta_2 \beta_1)\;}
P(1) \xrightarrow{\;S(2)\;} \tau^{-1}P(3) \xrightarrow{\;M(\beta_2
\beta_1)\;} \tau^{-2}P(4) \to \cdots,
\]
with cokernels cycling through $S_1^{(0)} = S(2)$ and $S_2^{(0)} =
M(\beta_2 \beta_1)$. Every two steps add $\delta = (1, 1, 1, 1)$ to
the dimension vector, so the $2$-step composite $\Phi_2^{(0)} \colon
P(4) \hookrightarrow P(1)$ has cokernel $S_1^{(0)}[2]$ of dimension
vector $\delta$. Likewise, the $4$-step composite has cokernel
$S_1^{(0)}[4]$ of dimension vector $2\delta$, matching
Lemma~\ref{lem:coker-rays}\textup{(i)}.
\end{example}

\begin{figure}[ht]
\centering
\begin{tikzpicture}[x=2cm,y=1.4cm,every node/.style={font=\scriptsize},
  >={Stealth[length=1.5mm]}]
\node (A) at (0,0) {$P(4)$};
\node (B) at (1,0) {$P(2)$};
\node (D) at (2,0) {$P(1)$};
\node (H) at (3,0) {$\tau^{-1}P(3)$};
\node (K) at (4,0) {$\tau^{-2}P(4)$};
\node (C) at (0,1) {$P(3)$};
\node (E) at (1,1) {$\tau^{-1}P(4)$};
\node (F) at (2,1) {$\tau^{-1}P(2)$};
\node (G) at (0,2) {$P(1)$};
\draw[->,blue,thick] (A)--(B); \draw[->,blue,thick] (B)--(D);
\draw[->,blue,thick] (D)--(H); \draw[->,blue,thick] (H)--(K);
\draw[->,red,thick] (A)--(C);  \draw[->,red,thick] (C)--(G);
\draw[->,gray] (B)--(E); \draw[->,gray] (D)--(F);
\draw[->,gray] (C)--(E); \draw[->,gray] (E)--(F);
\end{tikzpicture}
\caption{The unfolded grid cover for $\tilde{A}_{2,2}$. Blue: the
East ray from $P(4)$, i.e., $P(4)\to P(2)\to P(1)\to \tau^{-1}P(3)\to
\tau^{-2}P(4)\to\cdots$, with cokernels alternating $S_1^{(0)},
S_2^{(0)}\in T_0$. Red: the start of the North ray from $P(4)$,
i.e., $P(4)\to P(3)\to P(1)$, with cokernels $S_1^{(\infty)},
S_2^{(\infty)}\in T_\infty$. The figure shows the \emph{unfolded
cover}, in which the identifications $C(i+p,j)\sim C(i,j+q)$ are not
imposed: in particular the node $P(1)$ appears at both $(2,0)$ and
$(0,2)$, and these two nodes are the same module in the cylindrical
quotient.}
\label{fig:grid-A22}
\end{figure}
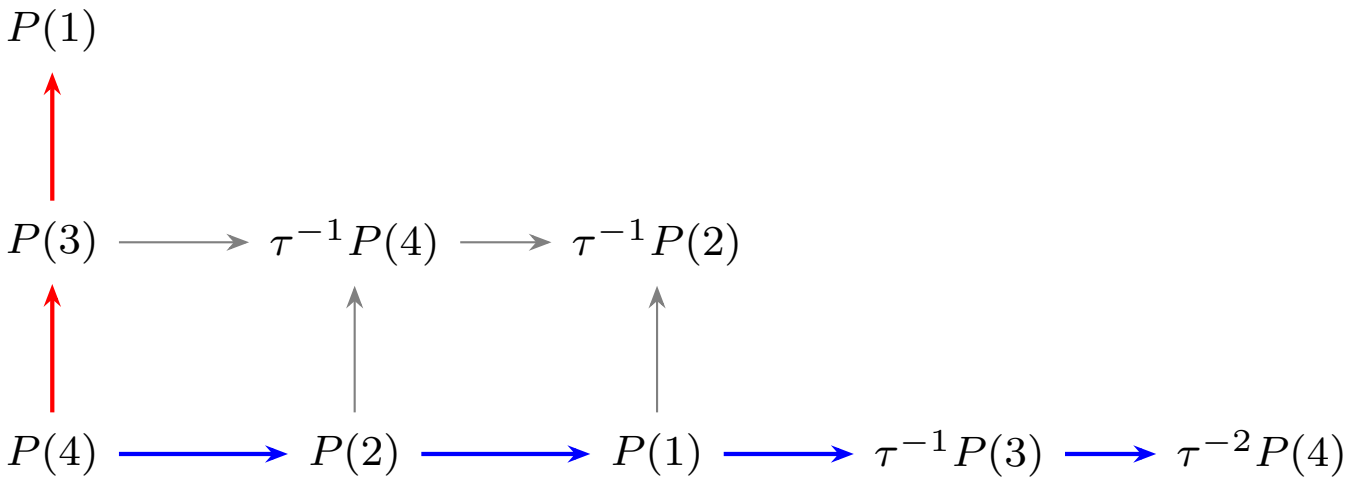

\subsection{The boundary mouth modules}
\label{sec:structure-mouth}

We record a fact already used in Lemma~\ref{lem:coker-rays}, Step 2.

\begin{remark}\label{rem:mouth-sum}
The boundary mouth modules satisfy $\sum_{r=1}^p \underline{\dim}\,
S_r^{(0)} = \delta$ and $\sum_{s=1}^q \underline{\dim}\,
S_s^{(\infty)} = \delta$. Indeed, the upper-arm simples contribute
$e_{u_a}$ for $1 \le a \le p-1$, while the lower-arm string module has
dimension vector
\[
\underline{\dim}\, M(\beta_q\cdots\beta_1)
\;=\; \sum_{j=0}^{q} e_{v_j},
\]
which is $1$ at the source $v_0 = 1$, at the sink $v_q = N$, and at
every lower-arm internal vertex $v_1, \dots, v_{q-1}$. Summing with
the upper-arm simples and using $v_0 = u_0$ and $v_q = u_p$ gives
$(1, 1, \dots, 1) = \delta$. In particular
$\underline{\dim}\, M(\beta_q\cdots\beta_1) = (1, 0, \dots, 0, 1)$
only in the special case $q = 1$. The lower-arm case is symmetric:
\[
\underline{\dim}\, M(\alpha_p\cdots\alpha_1)
\;=\; \sum_{i=0}^{p} e_{u_i}.
\]
\end{remark}

\begin{remark}\label{rem:p-q-1-grid}
When $p = q = 1$ (the Kronecker case), the grid collapses to the
preprojective ray: the equivalence $(i + 1, j) \sim (i, j + 1)$
preserves $i + j$, so $C(i, j) = P_{i+j}$ with $P_0 = P(2) = S_2$,
$P_1 = P(1)$, $P_2 = \tau^{-1}P(2)$, and so on. The East arrow
$e_{i, j}$ and the North arrow $n_{i, j}$ both target $P_{i+j+1}$, but
they are distinct morphisms: their cokernels $S_1^{(0)}$ and
$S_1^{(\infty)}$ lie in different rank-$1$ tubes. The Kronecker case is
treated separately in Section~\ref{sec:kronecker} via the polynomial
model.
\end{remark}
\section{The Kronecker case}
\label{sec:kronecker}

In this section we prove Theorem~\ref{thm:kronecker-intro}: over the
Kronecker algebra $A = k(1 \rightrightarrows 2)$, the hammock descent
condition $(\mathrm{H})$ and the Zimmermann-Huisgen condition
$(\mathrm{ZH})$ coincide on $\Zg(A)$. The proof uses a polynomial
model for the preprojective modules in which every precomposition map
becomes an explicit multiplication operator on one of three natural
$k[X]$-modules. This avoids both Auslander--Reiten duality and
inverse-limit arguments in the computation.

Throughout, $A = k(1 \rightrightarrows 2)$ with vertices $1, 2$ and
arrows $\alpha, \beta \colon 1 \rightrightarrows 2$. We write $\PP^1(k)
= k \cup \{\infty\}$ and, for $\lambda \in \PP^1(k)$, we denote by
$T_\lambda$ the corresponding homogeneous tube of rank $1$ in the
regular component of $\Gamma_A$. All four families of Ringel's
classification (Theorem~\ref{thm:ringel}) are explicitly computed in
this section.

\subsection{The polynomial model for $P_n$}
\label{sec:kronecker-poly}

For $n \geq 0$, define the representation
\[
P_n \;:=\; \bigl( k[t]_{<n} \rightrightarrows k[t]_{\leq n} \bigr),
\qquad T_\alpha = \text{inclusion}, \quad T_\beta = \times t,
\]
where $k[t]_{<n}$ denotes the space of polynomials of degree $< n$
(with the convention $k[t]_{<0} = 0$) and $k[t]_{\leq n}$ denotes the
space of polynomials of degree $\leq n$. The vertex-$1$ space has
$k$-basis $\{e_i = t^i : 0 \leq i \leq n-1\}$ and the vertex-$2$ space
has $k$-basis $\{u_j = t^j : 0 \leq j \leq n\}$. In these bases,
\[
T_\alpha(e_i) \;=\; u_i, \qquad T_\beta(e_i) \;=\; u_{i+1}
\qquad (0 \leq i \leq n-1).
\]
The dimension vector is $\underline{\dim}\, P_n = (n, n+1)$. In
particular, $P_0 = (0 \rightrightarrows k) = S_2$ is the simple
projective at vertex $2$, $P_1 = (k \rightrightarrows k^2)$ is the
other indecomposable projective $P(1)$, and for $n \geq 2$ the module
$P_n$ is obtained from $P_{n-2}$ by a single application of the inverse
Auslander--Reiten translation: $\tau^{-1} P_{n-2} = P_n$, or
equivalently $\tau P_n = P_{n-2}$ for $n \geq 2$. Consequently
\[
P_{2m} \;=\; \tau^{-m} P_0, \qquad P_{2m+1} \;=\; \tau^{-m} P_1
\qquad (m \geq 0),
\]
and every $P_n$ is the unique indecomposable preprojective module of
dimension vector $(n, n+1)$.

\begin{example}
\label{ex:first-Pn}
In the polynomial model:
\begin{itemize}
\item $P_0 = (k[t]_{<0} \rightrightarrows k[t]_{\leq 0}) = (0
\rightrightarrows k)$ with $V_2 = k \cdot 1$ and $u_0 = 1$. This is
$S_2$.
\item $P_1 = (k \cdot 1 \rightrightarrows \operatorname{span}\{1, t\})$
with $e_0 = 1$, $u_0 = 1$, $u_1 = t$; the maps are $T_\alpha(e_0) =
u_0$ and $T_\beta(e_0) = u_1$. This is $P(1)$.
\item $P_2 = (\operatorname{span}\{1, t\} \rightrightarrows
\operatorname{span}\{1, t, t^2\})$ with $e_0 = 1$, $e_1 = t$, $u_0 =
1$, $u_1 = t$, $u_2 = t^2$; the maps are $T_\alpha(e_0) = u_0$,
$T_\alpha(e_1) = u_1$, $T_\beta(e_0) = u_1$, $T_\beta(e_1) = u_2$.
\end{itemize}
The dimension vectors are $(0, 1)$, $(1, 2)$, $(2, 3)$.
\end{example}

The two natural monomorphisms $P_n \hookrightarrow P_{n+1}$ are:
\begin{itemize}
\item $\iota_0 := \times t$, sending $e_i \mapsto e_{i+1}$ and $u_j
\mapsto u_{j+1}$;
\item $\iota_\infty :=$ inclusion, sending $e_i \mapsto e_i$ and $u_j
\mapsto u_j$.
\end{itemize}

\begin{lemma}\label{lem:kronecker-irreducibles}
The space $\Hom_A(P_n, P_{n+1})$ is $2$-dimensional, with $k$-basis
$\{\iota_0, \iota_\infty\}$. Every non-zero element of $\Hom_A(P_n,
P_{n+1})$ is an irreducible monomorphism. In particular, for every
$\mu \in k$, the morphism $f_{n, \mu} := \iota_0 - \mu \iota_\infty =
\times (t - \mu)$ is irreducible, and $f_{n, \infty} := \iota_\infty =$
inclusion is irreducible.
\end{lemma}

\begin{proof}
The Euler form on $\mathbb{Z}^2$ is $\chi(x, y) = x_1 y_1 + x_2 y_2 -
2 x_1 y_2$. For $x = \underline{\dim}\, P_n = (n, n+1)$ and $y =
\underline{\dim}\, P_{n+1} = (n+1, n+2)$, we compute $\chi(x, y) =
n(n+1) + (n+1)(n+2) - 2n(n+2) = 2$. Since $P_{n+1}$ is preprojective
and (for $n \ge 2$) $\tau P_n = P_{n-2}$ lies strictly "before"
$P_{n+1}$ in the directed component $\mathcal{P}$, one has
$\Hom_A(P_{n+1}, \tau P_n) = 0$ and hence $\Ext^1_A(P_n, P_{n+1}) = 0$
by Auslander--Reiten duality; for $n = 0, 1$ the modules $P_0, P_1$
are projective and $\Ext^1_A(P_n, -) = 0$ directly. So $\dim_k \Hom_A(P_n,
P_{n+1}) = 2$.

The elements $\iota_0$ and $\iota_\infty$ are linearly independent:
for $n \geq 1$, $\iota_0(e_0) = t \neq 1 = \iota_\infty(e_0)$; for
$n = 0$, $\iota_0(u_0) = t \neq 1 = \iota_\infty(u_0)$ in $V_2(P_1)$.
So they form a basis.

\emph{Monomorphism.} Every nonzero element $a\iota_0 + b\iota_\infty$
($(a,b) \neq (0,0)$) acts on each vertex as multiplication by the
nonzero polynomial $at + b$ on $k[t]_{<n}$ (vertex $1$) and
$k[t]_{\leq n}$ (vertex $2$); since $k[t]$ is a domain, this is
injective. So every nonzero element of $\Hom_A(P_n, P_{n+1})$ is a
monomorphism.

\emph{Irreducibility.} Since $P_n \not\cong P_{n+1}$, every nonzero
morphism $P_n \to P_{n+1}$ lies in $\rad(P_n, P_{n+1})$. To show it
lies outside $\rad^2(P_n, P_{n+1})$, consider any composite $P_n
\xrightarrow{f} Z \xrightarrow{g} P_{n+1}$ with both maps in the
radical and $Z$ indecomposable.

If $Z$ is regular or preinjective, then $\Hom_A(Z, P_{n+1}) = 0$ by
orthogonality between the regular/preinjective and preprojective
components; so $g = 0$ and the composite is $0$.

If $Z = P_m$ is preprojective, directedness gives $\Hom_A(P_n, P_m)
\neq 0 \Rightarrow m \geq n$ and $\Hom_A(P_m, P_{n+1}) \neq 0 \Rightarrow
m \leq n+1$. The two cases $m = n$ and $m = n+1$ correspond to:
\begin{itemize}
\item $Z = P_n$: then $f \in \rad(P_n, P_n) = \rad(\End_A(P_n))$.
  Since $P_n$ is a brick ($\End_A(P_n) = k \cdot \mathrm{id}$), we
  have $\rad(\End_A(P_n)) = 0$, so $f = 0$ and the composite is $0$.
\item $Z = P_{n+1}$: then $g \in \rad(P_{n+1}, P_{n+1}) =
  \rad(\End_A(P_{n+1})) = 0$ (again by the brick property), so $g = 0$
  and the composite is $0$.
\end{itemize}

Thus every radical-radical composite is zero, so $\rad^2(P_n, P_{n+1})
= 0$ and every nonzero morphism $P_n \to P_{n+1}$ is irreducible.
\end{proof}

\begin{remark}\label{rem:param-P1}
The parameter $\mu \in \PP^1(k) = k \cup \{\infty\}$ for $f_{n, \mu}$
indexes the homogeneous tubes of $\Gamma_A$. The two special values
$\mu = 0$ and $\mu = \infty$ correspond to the tubes $T_0$ and
$T_\infty$ whose mouth quasi-simple modules are $M(\alpha)$ and
$M(\beta)$ respectively (in the polynomial parametrization of this
section, $B(0, 1) = M(\alpha)$ and $B(\infty, 1) = M(\beta)$). We
refer to \S\ref{sec:assembly-dictionary} for the dictionary between the
polynomial parameter $\mu$ of this section and the grid coordinates of
Section~\ref{sec:structure}; in particular, the reader should not
confuse the tube $T_0$ of \S\ref{sec:prelim-Apq} (which at $p = q = 1$
contains $M(\beta)$) with the tube $T_0$ of this section (which
contains $M(\alpha)$) without first consulting that dictionary.
\end{remark}

\begin{figure}[ht]
\centering
\begin{tikzpicture}[scale=0.85, every node/.style={font=\footnotesize}]
  \node (P0) at (0, 0) {$P_0$};
  \node (P1) at (1.6, 0) {$P_1$};
  \node (P2) at (3.2, 0) {$P_2$};
  \node (P3) at (4.8, 0) {$\cdots$};
  \draw[-{Stealth[length=2mm]}, bend left=18] (P0) to node[above]
    {$\scriptstyle \iota_0$} (P1);
  \draw[-{Stealth[length=2mm]}, bend right=18] (P0) to node[below]
    {$\scriptstyle \iota_\infty$} (P1);
  \draw[-{Stealth[length=2mm]}, bend left=18] (P1) to (P2);
  \draw[-{Stealth[length=2mm]}, bend right=18] (P1) to (P2);
  \draw[-{Stealth[length=2mm]}, bend left=18] (P2) to (P3);
  \draw[-{Stealth[length=2mm]}, bend right=18] (P2) to (P3);
  \node at (2.4, -1.1) {$\mathcal{P}$ (preprojective ray)};
  \node (Tlam) at (6.6, 1.2) {$T_\lambda$};
  \node (T0) at (6.6, 0.3) {$T_0$};
  \node at (6.6, -0.3) {$\vdots$};
  \node (Tinf) at (6.6, -1.1) {$T_\infty$};
  \node at (6.6, -1.6) {$\mathcal{R}$ (tubes)};
  \node (Idots) at (9.4, 0) {$\cdots$};
  \node (I1) at (10.8, 0) {$I_1$};
  \node (I0) at (12.2, 0) {$I_0$};
  \draw[-{Stealth[length=2mm]}, bend left=18] (Idots) to (I1);
  \draw[-{Stealth[length=2mm]}, bend right=18] (Idots) to (I1);
  \draw[-{Stealth[length=2mm]}, bend left=18] (I1) to (I0);
  \draw[-{Stealth[length=2mm]}, bend right=18] (I1) to (I0);
  \node at (11.4, -1.1) {$\mathcal{Q}$ (preinjective ray)};
\end{tikzpicture}
\caption{The Auslander--Reiten quiver of the Kronecker algebra. The
preprojective ray is drawn with the two irreducible morphisms $\iota_0
= \times t$ and $\iota_\infty =$ inclusion between consecutive
modules. The regular component is a $\PP^1(k)$-family of homogeneous
tubes of rank $1$. The preinjective ray is drawn dually.}
\label{fig:kronecker-ar}
\end{figure}
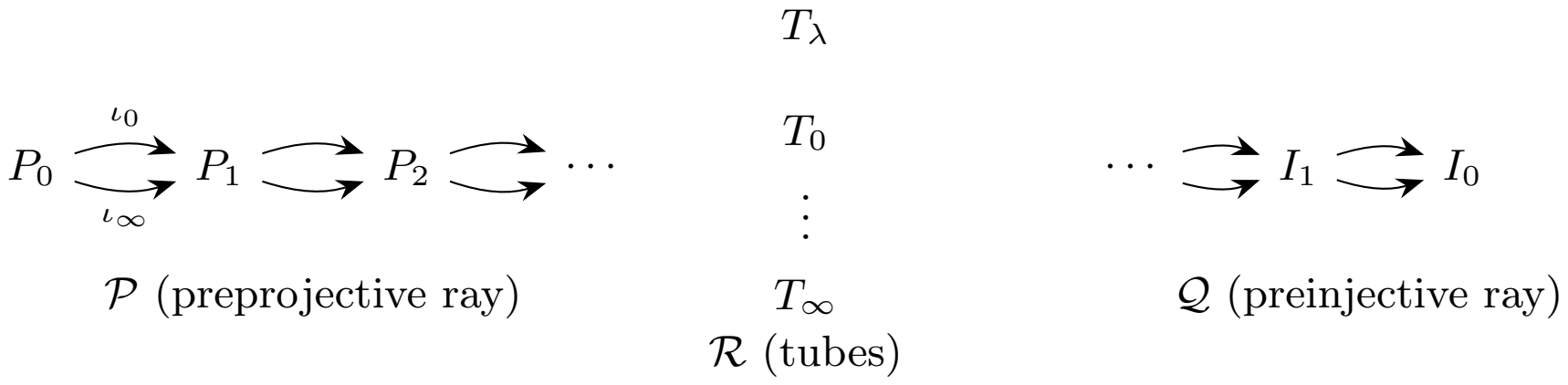

\subsection{The action of a nonzero polynomial}
\label{sec:kronecker-action}

For a $k[X]$-module $N$ and an element $x \in k[X]$, set
\[
M^x_N := (N \rightrightarrows N), \qquad T_\alpha = \mathrm{id}_N,
\quad T_\beta = x,
\]
and
\[
M'^x_N := (N \rightrightarrows N), \qquad T_\alpha = x, \quad T_\beta
= \mathrm{id}_N.
\]
The two models are related by exchanging $\alpha$ and $\beta$. Set
\[
\mathcal{Q} \;:=\; k[X, X^{-1}]/k[X],
\]
a $k[X]$-module (here $X$ is a formal indeterminate, and the $k[X]$-action
is by multiplication). This will be the underlying module of every
Pr\"ufer module in the Kronecker case.

\begin{lemma}\label{lem:kronecker-hom}
Let $N$ be a $k[X]$-module and $x \in k[X]$.
\begin{enumerate}[label=\textup{(\roman*)}]
\item The map $\Hom_A(P_n, M^x_N) \to N$, $h \mapsto h_2(u_0) =
  h_2(1)$, is a $k$-linear bijection with inverse $c \mapsto h$, where
  $h_2(t^j) = x^j c$ for $0 \leq j \leq n$ and $h_1(t^i) = h_2(u_i)
  = x^i c$ for $0 \leq i \leq n-1$.

  The map $\Hom_A(P_n, M'^x_N) \to N$, $h \mapsto h_2(u_n) =
  h_2(t^n)$, is a $k$-linear bijection with inverse $c' \mapsto h$,
  where
  \[
  h_2(t^j) = x^{n-j} c' \quad (0 \leq j \leq n), \qquad
  h_1(t^i) = h_2(u_{i+1}) = x^{n-i-1} c' \quad (0 \leq i \leq n-1).
  \]
\item For every $q \in k[t]_{\leq n}$, the morphism $\Phi_q \colon P_0
  \to P_n$ sending $1 \mapsto q$ induces, under the identifications of
  \textup{(i)},
  \[
  \Phi_q^* \colon N \to N,\qquad c \mapsto q(x) c
  \qquad\text{for }M^x_N,
  \]
  and
  \[
  \Phi_q^* \colon N \to N,\qquad c' \mapsto \tilde q^{(n)}(x) c'
  \qquad\text{for }M'^x_N,
  \]
  where $\tilde q^{(n)}(X) := \sum_{j=0}^{n} q_j X^{n-j}$ for $q =
  \sum_{j=0}^{n} q_j t^j$ (a polynomial of degree $\leq n$ in $X$).
\item More generally, if $F \colon P_m \to P_{m+n}$ is a morphism acting
  on $V_2$ as multiplication by $q(t)$ with $\deg q \leq n$, then
  precomposition with $F$ acts on $\Hom_A(P_{m+n}, M^x_N) \to
  \Hom_A(P_m, M^x_N)$ as multiplication by $q(x)$ under the
  identification $h \mapsto h_2(u_0^{(m+n)})$ on the source and
  $g \mapsto g_2(u_0^{(m)})$ on the target; and it acts as
  multiplication by $\tilde q^{(n)}(x)$ under the identification
  $h \mapsto h_2(u_{m+n}^{(m+n)})$ on the source and $g \mapsto
  g_2(u_m^{(m)})$ on the target.
\end{enumerate}
\end{lemma}

\begin{proof}
\textup{(i)} For $M^x_N$, an $A$-linear map $(h_1, h_2)$ satisfies
$h_2(u_i) = h_1(t^i)$ and $h_2(u_{i+1}) = x h_1(t^i)$ for $0 \leq i
\leq n-1$. Hence $h_2(u_j) = x^j h_2(u_0) = x^j c$ where $c = h_2(u_0)
= h_2(1)$, and $h_1(t^i) = h_2(u_i) = x^i c$. Thus $h$ is determined
by $c$, and any $c \in N$ yields an $A$-linear map by these formulas.

For $M'^x_N$, the compatibilities are $h_2(u_i) = x h_1(t^i)$ and
$h_2(u_{i+1}) = h_1(t^i)$, hence $h_2(u_j) = x^{n-j} h_2(u_n)$ for $0
\leq j \leq n$. Thus $h$ is determined by $c' = h_2(u_n) = h_2(t^n)$,
and any $c' \in N$ yields an $A$-linear map by the displayed formulas.

\textup{(ii)} For $M^x_N$, under $h \mapsto h_2(1)$, precomposition
with $\Phi_q$ sends $c$ to $(\Phi_q^* h)_2(1) = h_2(q) = q(x) c$. For
$M'^x_N$, under $h \mapsto h_2(t^n)$ on the source and $g \mapsto
g_2(1)$ on the target, precomposition with $\Phi_q$ sends $c'$ to
$(\Phi_q^* h)_2(1) = h_2(q) = \sum_{j=0}^n q_j h_2(t^j) = \sum_{j=0}^n
q_j x^{n-j} c' = \tilde q^{(n)}(x) c'$.

\textup{(iii)} The same computation with source $P_m$, target $P_{m+n}$, and $F = \times q(t)$ on $V_2$ gives the stated formulas.
\end{proof}

\begin{lemma}\label{lem:kronecker-valuation}
Let $0 \neq g \in k[X]$ and write $g = X^s u(X)$ with $u(0) \neq 0$.
Then:
\begin{enumerate}[label=\textup{(\alph*)}]
\item on $k[[X]]$: multiplication by $g$ is injective, with image
$X^s k[[X]]$ and codimension $s$;
\item on a field $K \supseteq k[X]$: multiplication by $g$ is bijective;
\item on $\mathcal{Q} = k[X, X^{-1}]/k[X]$: multiplication by $g$ is
surjective, with kernel $\ker X^s$ of dimension $s$.
\end{enumerate}
\end{lemma}

\begin{proof}
\textup{(a)} $u \in k[[X]]^\times$ is a unit, so $\im g = X^s
k[[X]]$; injectivity is clear since $k[[X]]$ is a domain and $g \neq 0$.

\textup{(b)} $g \neq 0$ is a unit in the field $K$.

\textup{(c)} Write $\mathcal{Q} = \bigcup_{j \geq 1} \mathcal{Q}_j$
with $\mathcal{Q}_j := \ker X^j \cong k[X]/(X^j)$. On each
$\mathcal{Q}_j$, $X$ acts nilpotently, so $u(X) = u(0)(1 - X w(X))$
is a unit of $\End(\mathcal{Q}_j)$, hence bijective on $\mathcal{Q}_j$;
so $u(X)$ is bijective on $\mathcal{Q}$. Multiplication by $X$ on
$\mathcal{Q}$ is surjective, since every $X^{-m} \bmod k[X]$ equals $X
\cdot X^{-(m+1)} \bmod k[X]$. The composite $g = X^s u$ is therefore
surjective, with kernel $u^{-1} \ker X^s = \ker X^s$ (since $u$
preserves $\ker X^s$).
\end{proof}

\begin{example}[A Jordan block and its action on $\mathcal{Q}$]
\label{ex:jordan-action}
The module $B(\lambda, 2) \in T_\lambda$ (for $\lambda \in k$) is
$M^{\lambda + X}_{k[X]/(X^2)}$. Explicitly, in the basis
$\{w_1 = X,\, w_2 = 1\}$ of $k[X]/(X^2)$, the module
$B(\lambda, 2) = (k^2 \rightrightarrows k^2)$ has $T_\alpha = I_2$ and
$T_\beta = \begin{pmatrix} \lambda & 1 \\ 0 & \lambda \end{pmatrix}$;
in the reversed basis $\{1, X\}$, the same operator is
$\begin{pmatrix} \lambda & 0 \\ 1 & \lambda \end{pmatrix}$ (the
transpose), reflecting that both matrices are conjugate to the
$2 \times 2$ Jordan block $J_2(\lambda)$.

Consider the morphism $\Phi_{(t-\lambda)^2} \colon P_0 \to P_2$
sending $1 \mapsto (t - \lambda)^2$. In the adic module $A_\infty^
\lambda = M^{\lambda + X}_{k[[X]]}$, the induced map
$\Phi_{(t-\lambda)^2}^*$ is multiplication by $(t - \lambda)^2
|_{t = \lambda + X} = X^2$ on $k[[X]]$. The image is $X^2 k[[X]]$, of
codimension $2$.

The same polynomial $q = (t - \lambda)^2$ acts on $\mathcal{Q}$ (for
the Pr\"ufer module $P_\infty^\lambda = M^{\lambda + X}_{\mathcal{Q}}$)
as multiplication by $X^2$, which is surjective by
Lemma~\ref{lem:kronecker-valuation}\textup{(c)}, with kernel $\ker X^2$
of dimension $2$.
\end{example}

\subsection{Adic modules fail both conditions}
\label{sec:kronecker-adic}

For $\lambda \in k$, the adic module $A_\infty^\lambda$ is
$M^{\lambda + X}_{k[[X]]}$. For $\lambda = \infty$, set
$A_\infty^\infty := M'^X_{k[[X]]}$. Both are the inverse limits
$\varprojlim_m B(\lambda, m)$ along the coray epimorphisms, with
$B(\lambda, m) = M^{\lambda + X}_{k[X]/(X^m)}$ for $\lambda \in k$ and
$B(\infty, m) = M'^X_{k[X]/(X^m)}$ for $\lambda = \infty$.

\begin{lemma}
\label{lem:kronecker-adic-H}
For every $\lambda \in \PP^1(k)$, the adic module $A_\infty^\lambda$
fails $(\mathrm{H})$.
\end{lemma}

\begin{proof}
\emph{Case $\lambda \in k$.} Take the chain $P_0 \xrightarrow{f_{0,
\lambda}} P_1 \xrightarrow{f_{1, \lambda}} P_2 \to \cdots$, with
$f_{n, \lambda} = \iota_0 - \lambda \iota_\infty = \times(t -
\lambda)$. By Lemma~\ref{lem:kronecker-irreducibles}, every $f_{n,
\lambda}$ is irreducible. The $n$-step composite $\Phi_n$ acts on $V_2$
as $\times(t - \lambda)^n$, so it sends $1 \mapsto (t - \lambda)^n$.
By Lemma~\ref{lem:kronecker-hom}\textup{(iii)} applied with $N =
k[[X]]$, $x = \lambda + X$, and $q(t) = (t - \lambda)^n$ of degree
$n$, $\Phi_n^*$ is multiplication by $(t - \lambda)^n|_{t = \lambda +
X} = X^n$ on $k[[X]]$. By Lemma~\ref{lem:kronecker-valuation}\textup{(a)},
$\im \Phi_n^* = X^n k[[X]]$ has codimension $n$. Since the codimension
strictly grows with $n$, the chain $\im \Phi_1^* \supseteq \im \Phi_2^*
\supseteq \cdots$ does not stabilize.

\emph{Case $\lambda = \infty$.} Take the chain $P_0 \xrightarrow{f_{0,
\infty}} P_1 \xrightarrow{f_{1, \infty}} P_2 \to \cdots$, with
$f_{n, \infty} = \iota_\infty =$ inclusion. The $n$-step composite
$\Phi_n$ is the inclusion $P_0 \hookrightarrow P_n$, so $\Phi_n(1) =
1$, i.e., $q(t) = 1$. By Lemma~\ref{lem:kronecker-hom}\textup{(iii)}
applied to $M'^X_{k[[X]]}$ with $q = 1$, $\tilde q^{(n)}(X) = X^n$, so
$\Phi_n^*$ is multiplication by $X^n$ on $k[[X]]$. Same codimension
calculation: the chain does not stabilize.
\end{proof}

\begin{lemma}
\label{lem:kronecker-adic-ZH}
For every $\lambda \in \PP^1(k)$, the adic module $A_\infty^\lambda$
fails $(\mathrm{ZH})$.
\end{lemma}

\begin{proof}
\emph{Case $\lambda \in k$.} Set $\gamma := \beta - \lambda \alpha$,
so $T_\gamma = T_\beta - \lambda T_\alpha = (\lambda + X) - \lambda
\cdot \mathrm{id} = X$ on $A_\infty^\lambda$. For each $m \geq 1$,
consider the one-variable pp-formula
\[
\varphi_m(y) \;\equiv\; \exists z_1, \dots, z_m\;
\Bigl( y = z_1 \gamma \wedge \bigwedge_{i=1}^{m-1} z_i \alpha =
z_{i+1} \gamma \Bigr).
\]
On $A_\infty^\lambda$, $T_\alpha = \mathrm{id}$ and $T_\gamma = X$, so
$z_i \alpha = z_{i+1} \gamma$ reads $z_i = X z_{i+1}$, giving $z_1 =
X^{m-1} z_m$, and $y = z_1 \gamma = X^m z_m$. As $z_m$ ranges over
$k[[X]]$, $\varphi_m(A_\infty^\lambda) = X^m k[[X]]$. The chain
$k[[X]] \supsetneq X k[[X]] \supsetneq X^2 k[[X]] \supsetneq \cdots$
does not stabilize, so $A_\infty^\lambda$ fails $(\mathrm{ZH})$.

\emph{Case $\lambda = \infty$.} Set $\gamma := \alpha$ (so $T_\gamma
= X$), and use the pp-formula
\[
\varphi_m(y) \;\equiv\; \exists z_1, \dots, z_m\;
\Bigl( y = z_1 \gamma \wedge \bigwedge_{i=1}^{m-1} z_i \beta =
z_{i+1} \gamma \Bigr).
\]
On $A_\infty^\infty$, $T_\beta = \mathrm{id}$ and $T_\gamma = X$, so
$z_i \beta = z_{i+1} \gamma$ reads $z_i = X z_{i+1}$. Same
computation: $\varphi_m(A_\infty^\infty) = X^m k[[X]]$.
\end{proof}

\subsection{Pr\"ufer modules satisfy both conditions}
\label{sec:kronecker-prufer}

For $\lambda \in k$, the Pr\"ufer module $P_\infty^\lambda$ is
$M^{\lambda + X}_{\mathcal{Q}}$. For $\lambda = \infty$, set
$P_\infty^\infty := M'^X_{\mathcal{Q}}$.

\begin{lemma}
\label{lem:kronecker-prufer}
For every $\lambda \in \PP^1(k)$, the Pr\"ufer module $P_\infty^\lambda$
satisfies both $(\mathrm{H})$ and $(\mathrm{ZH})$.
\end{lemma}

\begin{proof}
\emph{Verification of $(\mathrm{H})$.} Let $C_0 \xrightarrow{f_1}
C_1 \xrightarrow{f_2} \cdots$ be an infinite path of irreducible
morphisms in $\mod(A)$. Since the preprojective, regular, and
preinjective components are disjoint, the path lies entirely in one
component.

\emph{Case 1: the path lies in the preprojective ray.} Then $C_0 = P_m$
for some $m \geq 0$. Let $\mu_0, \mu_1, \dots \in \PP^1(k)$ be the
parameters of the successive steps $f_{m, \mu_0}, f_{m+1, \mu_1},
\dots$, and put $q_n := \prod_{0 \leq i < n,\, \mu_i \neq \infty} (t
- \mu_i)$, so $q_n \in k[t]_{\leq n}$ and $q_n \neq 0$ (a product of
$(t - \mu)$ factors, or the empty product $1$). The $n$-step composite
$\Phi_n \colon P_m \to P_{m+n}$ acts on $V_2$ as $\times q_n(t)$ (since
each $f_{m, \mu}$ acts as $\times(t - \mu)$ for $\mu \in k$ and as
inclusion for $\mu = \infty$); in particular it sends $1 \mapsto
q_n(t)$.

\emph{Case $\lambda \in k$.} Then $P_\infty^\lambda = M^{\lambda +
X}_{\mathcal{Q}}$. By Lemma~\ref{lem:kronecker-hom}\textup{(iii)}, the
precomposition $\Phi_n^* \colon \Hom_A(P_{m+n}, P_\infty^\lambda) \to
\Hom_A(P_m, P_\infty^\lambda)$ is multiplication by $q_n(\lambda + X)$
on $\mathcal{Q}$. Since $q_n \neq 0$ in $k[t]$, and $t \mapsto \lambda
+ X$ is an isomorphism $k[t] \xrightarrow{\sim} k[X]$, we have
$q_n(\lambda + X) \neq 0$ in $k[X]$. By
Lemma~\ref{lem:kronecker-valuation}\textup{(c)}, multiplication by
$q_n(\lambda + X)$ is surjective on $\mathcal{Q}$, so $\im \Phi_n^* =
\Hom_A(C_0, P_\infty^\lambda)$ and the chain is constant.

\emph{Case $\lambda = \infty$.} Then $P_\infty^\infty = M'^X_{\mathcal{Q}}$.
By Lemma~\ref{lem:kronecker-hom}\textup{(iii)}, $\Phi_n^*$ is
multiplication by $\tilde q_n^{(n)}(X)$ on $\mathcal{Q}$. Since $q_n
\neq 0$, the polynomial $\tilde q_n^{(n)}$ is also nonzero (its coefficients are those of $q_n$ in reverse order), so
$\tilde q_n^{(n)}(X) \neq 0$ in $k[X]$. Multiplication by
$\tilde q_n^{(n)}(X)$ on $\mathcal{Q}$ is surjective by
Lemma~\ref{lem:kronecker-valuation}\textup{(c)}, so $\im \Phi_n^* =
\Hom_A(C_0, P_\infty^\infty)$ and the chain is constant.

\emph{Case 2: the path lies in the tube $T_\lambda$.} Then $C_0 =
B(\lambda, m_0)$ for some $m_0 \geq 1$. By the standard formula for the
homogeneous tube, $\Hom_A(B(\lambda, m_0), B(\lambda, m)) \cong
k^{\min(m_0, m)}$, and since $B(\lambda, m_0)$ is finitely presented,
$\Hom_A(B(\lambda, m_0), -)$ commutes with the direct limit $P_\infty^\lambda
= \varinjlim_m B(\lambda, m)$. Hence
\[
\Hom_A(B(\lambda, m_0), P_\infty^\lambda)
\cong \varinjlim_m \Hom_A\bigl(B(\lambda, m_0), B(\lambda, m)\bigr)
\cong k^{m_0}
\]
(the direct system stabilizes at $m \geq m_0$). Since the ambient space
is finite dimensional, every descending chain of subspaces stabilizes.

\emph{Case 3: the path lies in a tube $T_\mu$ with $\mu \neq \lambda$.}
Then $\Hom_A(C_0, B(\lambda, m)) = 0$ for all $m$ by tube
orthogonality, so $\Hom_A(C_0, P_\infty^\lambda) = 0$ and the chain is
trivially constant.

\emph{Case 4: the path lies in the preinjective component.} Then
$\Hom_A(C_0, P_\infty^\lambda) = 0$ by preinjective-to-regular
orthogonality.

\emph{Verification of $(\mathrm{ZH})$.} The endomorphism ring
$\End_A(P_\infty^\lambda)$ contains $k[X]$ (multiplication by $X$ at both vertices). Every pp-definable subgroup of
$P_\infty^\lambda$ is stable under $\End_A(P_\infty^\lambda)$ (see
Definition~\ref{def:pp-formula} and the discussion after it); in
particular it is a $k[X]$-submodule of $P_\infty^\lambda \cong
\mathcal{Q} \oplus \mathcal{Q}$.

The $k[X]$-submodules of $\mathcal{Q} = k[X, X^{-1}]/k[X]$ are exactly
\[
0 = \ker X^0 \subsetneq \ker X^1 \subsetneq \ker X^2 \subsetneq
\cdots \subsetneq \mathcal{Q}.
\]
Indeed, every non-zero $a \in \mathcal{Q}$ has a minimal $j \geq 1$
with $X^j a = 0$; then $a, Xa, \dots, X^{j-1} a$ span $\ker X^j$, so
$k[X] a = \ker X^j$. A submodule is the union of the $k[X] a$ over its
non-zero elements, hence equals some $\ker X^j$ or $\mathcal{Q}$. The
index set $\{0, 1, 2, \dots, \infty\}$ is well ordered, so $\mathcal{Q}$
is Artinian over $k[X]$; consequently $\mathcal{Q} \oplus \mathcal{Q}$
is Artinian over $k[X]$. So every descending chain of pp-definable
subgroups of $P_\infty^\lambda$ stabilizes, and $P_\infty^\lambda$
satisfies $(\mathrm{ZH})$.
\end{proof}

\begin{example}
\label{ex:prufer-artinian}
The module $\mathcal{Q} = k[X, X^{-1}]/k[X]$ has $k$-basis $\{X^{-1},
X^{-2}, \dots\}$. The $k[X]$-submodules $\ker X^j = \operatorname{span}
\{X^{-1}, \dots, X^{-j}\}$ form a strictly ascending chain $0
\subsetneq \ker X \subsetneq \ker X^2 \subsetneq \cdots$, so
$\mathcal{Q}$ is not Noetherian over $k[X]$. On the other hand,
submodules are totally ordered by inclusion, so $\mathcal{Q}$ is
Artinian over $k[X]$. In particular, $P_\infty^\lambda \cong
\mathcal{Q} \oplus \mathcal{Q}$ is Artinian over $k[X]$ and hence
satisfies $(\mathrm{ZH})$.
\end{example}

\subsection{The generic module}
\label{sec:kronecker-generic}

The generic module $G$ is $M^t_{k(t)} = (k(t) \rightrightarrows k(t))$
with $T_\alpha = \mathrm{id}$ and $T_\beta = \times t$ (so $x = t$;
here $k(t)$ is viewed as a $k[X]$-module via $X \mapsto t$). Recall
that $\End_A(G) = k(t)$ and $\dim_{k(t)} G = 2$.

\begin{lemma}\label{lem:kronecker-generic}
The generic module $G$ satisfies both $(\mathrm{H})$ and
$(\mathrm{ZH})$.
\end{lemma}

\begin{proof}
\emph{Verification of $(\mathrm{H})$.} Let $C_0 \xrightarrow{f_1}
C_1 \xrightarrow{f_2} \cdots$ be an infinite path of irreducible
morphisms in $\mod(A)$.

\emph{Case 1: the path lies in the preprojective ray.} Then $C_0 = P_m$
for some $m \geq 0$. By Lemma~\ref{lem:kronecker-hom}\textup{(iii)}
with $M^x_N = G$ (i.e., $N = k(t)$, $x = t$) and $q = q_n$ of degree
$\leq n$, the $n$-step composite $\Phi_n$ induces $\Phi_n^* = \times
q_n(t) \neq 0$ on $k(t)$, which is bijective by
Lemma~\ref{lem:kronecker-valuation}\textup{(b)}. So $\im \Phi_n^* =
\Hom_A(C_0, G) = k(t)$ for all $n$.

\emph{Cases 2--4.} For any $C_0$ in the regular or preinjective
component, $\Hom_A(C_0, G) = 0$ by regular orthogonality of the generic
module, \cite[\S5]{Rin98}. The chain is trivially constant.

\emph{Verification of $(\mathrm{ZH})$.} Since $\End_A(G) = k(t)$ and
$\dim_{k(t)} G = 2$, every pp-definable subgroup of $G$ is a
$k(t)$-subspace of the $2$-dimensional space $G$. Descending chains of
subspaces have length at most $2$. So $G$ satisfies $(\mathrm{ZH})$.
\end{proof}

\subsection{Finite-dimensional modules}
\label{sec:kronecker-fd}

\begin{lemma}\label{lem:kronecker-fd}
Every finite dimensional $A$-module $E$ satisfies $(\mathrm{H})$ and
$(\mathrm{ZH})$.
\end{lemma}

\begin{proof}
Both conditions hold trivially. The pp-definable subgroups of $E$ are
$k$-subspaces of the finite dimensional space $E$, and $\Hom_A(C_0, E)$
is finite dimensional for any finite dimensional $C_0$.
\end{proof}

\subsection{Assembly: the Kronecker theorem}
\label{sec:kronecker-assembly}

\begin{proof}[Proof of Theorem~\ref{thm:kronecker-intro}]
Let $E \in \Zg(A)$ be an indecomposable pure-injective right $A$-module.
By Ringel's classification (Theorem~\ref{thm:ringel}), $E$ belongs to
one of the four families: finite dimensional, Pr\"ufer, adic, or
generic.
\begin{itemize}
\item Finite dimensional: both conditions hold
(Lemma~\ref{lem:kronecker-fd}).
\item Pr\"ufer $P_\infty^\lambda$: both hold
(Lemma~\ref{lem:kronecker-prufer}).
\item Adic $A_\infty^\lambda$: $(\mathrm{H})$ fails
(Lemma~\ref{lem:kronecker-adic-H}) and $(\mathrm{ZH})$ fails
(Lemma~\ref{lem:kronecker-adic-ZH}).
\item Generic $G$: both hold (Lemma~\ref{lem:kronecker-generic}).
\end{itemize}
In every case, $(\mathrm{H}) \Leftrightarrow (\mathrm{ZH})$.
\end{proof}

\begin{remark}\label{rem:three-way}
The proofs above reveal the elementary mechanism. For a nonzero
polynomial $g \in k[X]$ with $g = X^s u(X)$ and $u(0) \neq 0$, the
three $k[X]$-modules that carry the four families of $\Zg(A)$ behave
as follows:
\begin{enumerate}[label=\textup{(\arabic*)}]
\item on $k[[X]]$ (the adic module): multiplication by $g$ is
injective, with image of codimension $s$;
\item on $\mathcal{Q} = k[X, X^{-1}]/k[X]$ (the Pr\"ufer module):
multiplication by $g$ is surjective, with kernel of dimension $s$;
\item on $k(t)$ (the generic module, viewed as a $k[X]$-module via
$X \mapsto t$): multiplication by $g$ is bijective.
\end{enumerate}

The three modules are, respectively, the $(X)$-adic completion of
$k[X]$, the $(X)$-primary component of $\operatorname{Frac}(k[X])/k[X]$
(equivalently, $k[X, X^{-1}]/k[X]$, the Pr\"ufer module of $k[X]$ at
$(X)$), and the fraction field $k(t)$ of $k[t]$ (viewed as a $k[X]$-module
via $X \mapsto t$). They implement, in a single $k[X]$-module framework,
the three distinct behaviours that give the adic, Pr\"ufer, and generic
cases their respective answers. This is the local form of the elementary
duality between Pr\"ufer and adic modules; see the discussion in
Section~\ref{sec:applications}.
\end{remark}

\section{The crown case}
\label{sec:crown}

In this section we prove Theorem~\ref{thm:main-intro}\textup{(a)} for
$p \geq 2$: over $A = k\tilde{A}_{p,1}$ with $p \geq 2$, the hammock
descent condition $(\mathrm{H})$ and the Zimmermann-Huisgen condition
$(\mathrm{ZH})$ coincide on $\Zg(A)$. The case $p = 1$ (Kronecker) is
Theorem~\ref{thm:kronecker-intro}, proved in
Section~\ref{sec:kronecker}.

By Proposition~\ref{prop:sigma-PI-four-classes}, the finite dimensional
indecomposables, the Pr\"ufer modules, and the generic module already
satisfy $(\mathrm{H})$ and $(\mathrm{ZH})$, while every adic module
fails $(\mathrm{ZH})$. So it suffices to prove that every adic module
--- boundary or interior --- fails $(\mathrm{H})$.

\subsection{Uniform ordering and perturbed probe paths}
\label{sec:crown-paths}

Assume throughout this section that $p \geq 2$ and $q = 1$. We follow
the quiver and tube conventions of \S\ref{sec:prelim-Apq} and
\S\ref{sec:structure}: the crown quiver $\tilde{A}_{p,1}$ has upper
spine $1 = u_0 \xrightarrow{\alpha_1} u_1 \xrightarrow{\alpha_2}
\cdots \xrightarrow{\alpha_p} u_p = N$ of length $p$, and bypass arrow
$\gamma \colon 1 \to N$ of length $q = 1$. The null root is $\delta =
(1, \dots, 1)$ and the defect is $\partial(y) = y_1 - y_N$
(Lemma~\ref{lem:defect}).

Order the indecomposable projectives as $C_r := P(u_{p+1-r})$ for $1
\leq r \leq p + 1$, and the entire preprojective component as $C_{m(p+1)
+ r} := \tau^{-m} C_r$ for $m \geq 0$ and $1 \leq r \leq p + 1$. In the
grid coordinates of Lemma~\ref{lem:east-north} (with $q = 1$), the
identification is
\[
C(i, j) \;=\; C_{1 + i + p j} \qquad (i \in \{0, \dots, p\},\ j \geq 0).
\]
In particular $C(0,0) = C_1 = P(N)$; $C(i,0) = C_{i+1}$ for $0 \leq i
\leq p$, so $C(p,0) = C_{p+1} = P(1)$; $C(0,1) = C_{p+1} = C(p,0)$
(consistent with the identification $C(i+p, j) = C(i, j+q)$); and in
general $\tau^{-1}C(i,j) = C(i+1, j+1)$.

\begin{lemma}\label{lem:crown-ass}
For every $n \geq 1$, the almost split sequence at $C_n$ is
\begin{equation}\label{eq:crown-ass}
0 \longrightarrow C_n \xrightarrow{\;\binom{f_n}{g_n}\;}
C_{n+1} \oplus C_{n+p}
\xrightarrow{\;(-g_{n+1},\, f_{n+p})\;} C_{n+p+1}
\longrightarrow 0,
\end{equation}
where $f_n$ is the spine (East) irreducible monomorphism and $g_n$ is
the shortcut (North) irreducible monomorphism. The dimension vectors
satisfy
\begin{equation}\label{eq:crown-dim-vectors}
\underline{\dim}\, C_{kp+r} \;=\; \bigl(k^{p+1-r},\,(k+1)^{\,r}\bigr)
\quad \text{for } k \geq 0,\ 1 \leq r \leq p,
\end{equation}
where $k^{p+1-r}$ denotes the constant vector $(k, \dots, k)$ of length
$p + 1 - r$ and $(k+1)^r$ likewise; and $\underline{\dim}\, C_{n+p} =
\underline{\dim}\, C_n + \delta$ for all $n \geq 1$.
\end{lemma}

\begin{proof}
At the projective section (i.e., $m = 0$ in $C_{m(p+1)+r}$), we check
\eqref{eq:crown-ass} for the three vertex types:
\begin{itemize}
\item \emph{Sink $r = 1$ ($C_1 = P(N)$):} $N$ has two incoming arrows
  $\alpha_p$ (from $u_{p-1}$) and $\gamma$ (from $u_0$) and no outgoing
  arrows. The almost split sequence at $P(N)$ has middle term
  $P(u_{p-1}) \oplus P(1) = C_2 \oplus C_{p+1}$ and right term
  $\tau^{-1}C_1 = C_{p+2}$.
\item \emph{Internal $2 \leq r \leq p$ ($C_r = P(u_a)$ with $a =
  p+1-r \in \{1, \dots, p-1\}$):} $u_a$ has unique incoming
  $\alpha_a \colon u_{a-1} \to u_a$ and unique outgoing $\alpha_{a+1}
  \colon u_a \to u_{a+1}$. The almost split sequence at $P(u_a)$ has
  middle term $P(u_{a-1}) \oplus \tau^{-1}P(u_{a+1}) = C_{r+1} \oplus
  \tau^{-1}C_{r-1} = C_{r+1} \oplus C_{r+p}$ and right term
  $\tau^{-1}C_r = C_{r+p+1}$.
\item \emph{Source wraparound $r = p+1$ ($C_{p+1} = P(1)$):} the
  source has no incoming arrows and two outgoing $\gamma$ (to $N$) and
  $\alpha_1$ (to $u_1$). The almost split sequence at $P(1)$ has middle
  term $\tau^{-1}P(N) \oplus \tau^{-1}P(u_1) = \tau^{-1}C_1 \oplus
  \tau^{-1}C_p = C_{p+2} \oplus C_{2p+1}$ and right term
  $\tau^{-1}C_{p+1} = C_{2p+2}$.
\end{itemize}
All three agree with \eqref{eq:crown-ass}. For general $n = m(p+1) +
r$ with $m \geq 1$ and $1 \leq r \leq p+1$, applying $\tau^{-m}$ shifts
the indices by $m(p+1)$ and gives \eqref{eq:crown-ass} structurally.

For \eqref{eq:crown-dim-vectors}: at $k = 0$ and $1 \leq r \leq p$,
$\underline{\dim}\, C_r = \underline{\dim}\, P(u_{p+1-r}) = (0^{p+1-r},
1^r)$ by \eqref{eq:dim-P}, since the paths from $u_{p+1-r}$ to itself
and to the vertices further along the spine are precisely the $r$
vertices $u_{p+1-r}, \dots, u_{p-1}, N$. Also $\underline{\dim}\,
C_{p+1} = \underline{\dim}\, P(1) = (1^p, 2) = \underline{\dim}\,
C_1 + \delta$. Induction on $n$ via $\underline{\dim}\, C_{n+p+1} -
\underline{\dim}\, C_{n+1} = \underline{\dim}\, C_{n+p} -
\underline{\dim}\, C_n$ (which follows from \eqref{eq:crown-ass})
gives $\underline{\dim}\, C_{n+p} = \underline{\dim}\, C_n + \delta$
for all $n \geq 1$ and \eqref{eq:crown-dim-vectors} for all $k \geq 0$.
\end{proof}

\begin{corollary}\label{cor:crown-dim-Hom}
For every $n \geq 1$, we have $\dim_k \Hom_A(C_n, C_{n+1}) = 1$
(spanned by $f_n$) and $\dim_k \Hom_A(C_n, C_{n+p}) = 2$. Moreover
$\rad^2(C_n, C_{n+p}) = k \cdot (f_{n+p-1} \circ \cdots \circ f_n)$ is
$1$-dimensional, and $\Hom_A(C_n, C_{n+p})$ has $k$-basis $\{g_n,
f_{n+p-1} \circ \cdots \circ f_n\}$.
\end{corollary}

\begin{proof}
Since $C_n$ is a preprojective brick, $\End_A(C_n) \cong k$. Since
$C_{n+1}$ succeeds $C_n$ in the preprojective component,
$\Ext^1_A(C_n, C_{n+1}) \cong D\Hom_A(C_{n+1}, \tau C_n) = 0$; and
similarly $\Ext^1_A(C_n, C_{n+p}) = 0$ because $C_{n+p}$ also succeeds
$C_n$. So $\dim_k \Hom_A(C_n, C_{n+1}) = \langle \underline{\dim}\,
C_n, \underline{\dim}\, C_{n+1} \rangle$ and $\dim_k \Hom_A(C_n,
C_{n+p}) = \langle \underline{\dim}\, C_n, \underline{\dim}\,
C_{n+p} \rangle$.

The Euler form on $\tilde{A}_{p,1}$ is
\[
  \langle x, y \rangle \;=\; \sum_{a=0}^{p} x_{u_a} y_{u_a}
  - \sum_{a=1}^{p} x_{u_{a-1}} y_{u_a}
  - x_{u_0} y_{u_p}.
\]

\emph{Computation of $\langle \underline{\dim}\, C_n, \underline{\dim}\,
C_{n+1} \rangle$.} Write $n = kp + r$ with $k \geq 0$ and $1 \leq r
\leq p$; then $\underline{\dim}\, C_n = (k^{p+1-r}, (k+1)^r)$ by
\eqref{eq:crown-dim-vectors}. We consider two cases.

\emph{Case $r < p$.} Then $\underline{\dim}\, C_{n+1} = (k^{p-r},
(k+1)^{r+1})$ (since $n+1 = kp + (r+1)$ with $r+1 \leq p$). Set
$x = \underline{\dim}\, C_n$ and $y = \underline{\dim}\, C_{n+1}$, so
$x_a = k$ for $a \leq p-r$, $x_a = k+1$ for $a \geq p-r+1$, $y_a = k$
for $a \leq p-r-1$, $y_a = k+1$ for $a \geq p-r$. Then:
\[
  \sum_{a=0}^{p} x_a y_a = k^2 (p-r) + k(k+1) + (k+1)^2 r,
\]
\[
  \sum_{a=1}^{p} x_{a-1} y_a = k^2 (p-r-1) + 2k(k+1) + (k+1)^2 (r-1),
  \qquad x_0 y_p = k(k+1).
\]
So $\langle x, y \rangle = k^2 - 2k(k+1) + (k+1)^2 = 1$.

\emph{Case $r = p$.} Then $n = (k+1)p$ and $\underline{\dim}\, C_{n+1}
= ((k+1)^p, k+2)$ (by \eqref{eq:crown-dim-vectors} with $n+1 = (k+1)p
+ 1$: parameter $(k+1, 1)$). Set $x = (k, (k+1)^p)$ and $y = ((k+1)^p,
k+2)$, so $x_0 = k$, $x_a = k+1$ for $a \geq 1$; $y_a = k+1$ for
$a \leq p-1$, $y_p = k+2$. Then:
\[
  \sum_{a=0}^{p} x_a y_a = k(k+1) + (p-1)(k+1)^2 + (k+1)(k+2)
  = (p+1)(k+1)^2,
\]
\[
  \sum_{a=1}^{p} x_{a-1} y_a = k(k+1) + (p-2)(k+1)^2 + (k+1)(k+2)
  = p(k+1)^2,
  \qquad x_0 y_p = k(k+2).
\]
So $\langle x, y \rangle = (k+1)^2 - k(k+2) = 1$.

In both cases $\dim_k \Hom_A(C_n, C_{n+1}) = 1$.

\emph{Computation of $\langle \underline{\dim}\, C_n, \underline{\dim}\,
C_{n+p} \rangle$.} By Lemma~\ref{lem:crown-ass},
$\underline{\dim}\, C_{n+p} = \underline{\dim}\, C_n + \delta$. So
\[
  \dim_k \Hom_A(C_n, C_{n+p})
  = \langle \underline{\dim}\, C_n, \underline{\dim}\, C_n + \delta \rangle
  = \langle \underline{\dim}\, C_n, \underline{\dim}\, C_n \rangle
  + \langle \underline{\dim}\, C_n, \delta \rangle
  = 1 + 1 = 2,
\]
using $\langle \underline{\dim}\, C_n, \underline{\dim}\, C_n \rangle
= 1$ (brick) and $\langle \underline{\dim}\, C_n, \delta \rangle =
-\partial(C_n) = 1$ (Lemma~\ref{lem:defect}).

\emph{The radical square $\rad^2(C_n, C_{n+p})$.} Every morphism
between preprojective modules is a finite sum of composites of
irreducible morphisms (since $\mathcal{P}$ is directed and the radical
filtration exhausts $\Hom$). Any factorization of a morphism $C_n \to
C_{n+p}$ through an intermediate indecomposable $C_m$ with $n < m <
n+p$ uses only spine steps (each shortcut $g_k$ adds $p$ to the index,
overshooting $C_{n+p}$); hence the composite is a scalar multiple of
$f_{n+p-1} \circ \cdots \circ f_n$. Conversely, for each $m$ with $n <
m < n+p$, the $(n, m)$-spine and the $(m, n+p)$-spine composites
witness this factorization. So $\rad^2(C_n, C_{n+p}) = k \cdot
(f_{n+p-1} \circ \cdots \circ f_n)$ is $1$-dimensional. Since $C_n
\not\cong C_{n+p}$, we have $\rad(C_n, C_{n+p}) = \Hom_A(C_n, C_{n+p})$
of dimension $2$; and $g_n \in \rad \setminus \rad^2$ (a single-step
irreducible). So $\{g_n, f_{n+p-1} \circ \cdots \circ f_n\}$ is a
$k$-basis of $\Hom_A(C_n, C_{n+p})$.
\end{proof}

\begin{definition}[Perturbed probe paths]\label{def:probe-path}
For $j \geq 0$, set $G_j := g_{jp+1} \colon C_{jp+1} \to C_{(j+1)p+1}$
and $F_j := f_{(j+1)p} \circ \cdots \circ f_{jp+1} \colon C_{jp+1} \to
C_{(j+1)p+1}$. For $\lambda \in k^\times$, put
\[
h_\lambda^{(j)} := G_j - \lambda F_j \colon C_{jp+1} \to C_{(j+1)p+1}.
\]
The \emph{probe path at $\lambda$} is the infinite path
\[
C_1 \xrightarrow{\;h_\lambda^{(0)}\;} C_{p+1}
\xrightarrow{\;h_\lambda^{(1)}\;} C_{2p+1} \xrightarrow{\;h_\lambda^{(2)}\;}
C_{3p+1} \longrightarrow \cdots.
\]
\end{definition}

\begin{lemma}\label{lem:probe-irreducible}
For every $\lambda \in k^\times$ and $j \geq 0$, the morphism
$h_\lambda^{(j)}$ is an irreducible monomorphism.
\end{lemma}

\begin{proof}
By Corollary~\ref{cor:crown-dim-Hom}, $G_j \in \rad \setminus \rad^2$
and $F_j \in \rad^p \subseteq \rad^2$ (using $p \geq 2$). Hence
$h_\lambda^{(j)} = G_j - \lambda F_j \in \rad \setminus \rad^2$ and
is irreducible by \cite[Proposition~IV.1.7]{ARS95}. Every irreducible
morphism between indecomposables is a proper mono or proper epi
(\cite[Lemma~IV.1.6]{ARS95}); since $\dim_k C_{jp+1} < \dim_k
C_{(j+1)p+1}$ (\eqref{eq:crown-dim-vectors}), $h_\lambda^{(j)}$ cannot
be epi, hence is mono.
\end{proof}

\begin{remark}\label{rem:probe-irreducible-p1}
The argument above requires $p \geq 2$ (so that $F_j \in \rad^p
\subseteq \rad^2$). For $p = 1$ (Kronecker), $F_j = f_{j+1}$ is a
single arrow, so $F_j \in \rad \setminus \rad^2$ and the argument
breaks. But $h_\lambda^{(j)} = g_{j+1} - \lambda f_{j+1}$ is still
irreducible: for the Kronecker algebra $\dim_k \rad(P_0, P_1) = 2$ and
$\rad^2 = 0$ (\cite[Lemma~IV.1.6]{ARS95}), so every nonzero linear
combination of $\iota_0$ and $\iota_\infty$ is in $\rad \setminus
\rad^2$. The Kronecker case is treated separately in
Section~\ref{sec:kronecker} via the polynomial model.
\end{remark}

\begin{example}\label{ex:probe-A21}
Consider the crown quiver $\tilde{A}_{2,1}$ with vertices $1, 2, 3$,
spine $1 \xrightarrow{\alpha_1} 2 \xrightarrow{\alpha_2} 3$, and bypass
$\gamma \colon 1 \to 3$. Then $p = 2$, $N = 3$, and the projectives are
\[
C_1 = P(3) = (0, 0, 1), \quad C_2 = P(2) = (0, 1, 1), \quad C_3 = P(1) = (1, 1, 2).
\]
The probe path at $\lambda \in k^\times$ is $C_1 \to C_3 \to C_5 \to
C_7 \to \cdots$. Explicitly:
\begin{itemize}
\item $h_\lambda^{(0)} = G_0 - \lambda F_0 = \gamma - \lambda(\alpha_2
  \alpha_1) \colon P(3) \hookrightarrow P(1)$, $e_3 \mapsto \gamma
  - \lambda \alpha_2 \alpha_1$. Its cokernel is $B(\lambda, 1) \in
  T_\lambda$ (Proposition~\ref{prop:crown-coker} for $k = 1$).
\item $h_\lambda^{(1)} = g_3 - \lambda (f_4 \circ f_3) \colon P(1) \hookrightarrow \tau^{-1}P(2)$,
  where $g_3$ is the shortcut (North) arrow $C_3 \to C_5$ and $f_4 \circ f_3$ is
  the spine composite $C_3 \to C_4 \to C_5$.  Since $\tau^{-1}P(2) = C_5$ has dimension vector
  $(2, 2, 3)$, this is a morphism $P(1) \hookrightarrow \tau^{-1}P(2)$,
  with cokernel $B(\lambda, 1) \in T_\lambda$ by
  Proposition~\ref{prop:crown-coker}.
\end{itemize}
The composite $\Phi_2^\lambda = h_\lambda^{(1)} \circ h_\lambda^{(0)}
\colon C_1 \to C_5$ has cokernel $B(\lambda, 2)$, of dimension vector
$2\delta = (2, 2, 2)$.
\end{example}

\subsection{The explicit polynomial model for the crown case}
\label{sec:crown-Mn}

The probe-cokernel argument requires a normal form for $F_j$ and $G_j$
in a concrete model of $C_{jp+1}$. This is what we now supply.

For $n \geq 0$, let $M_n$ be the representation of $\tilde{A}_{p,1}$
with vertex spaces
\[
M_n(u_a) \;=\; k[t]_{<n} \quad (0 \leq a \leq p-1), \qquad
M_n(N) \;=\; k[t]_{\leq n},
\]
and arrow actions $\alpha_a = \mathrm{id}$ for $a < p$, $\alpha_p
\colon k[t]_{<n} \hookrightarrow k[t]_{\leq n}$ the natural inclusion,
and $\gamma = \times t \colon k[t]_{<n} \to k[t]_{\leq n}$. The
dimension vector is $(n^p, n+1)$.

\begin{lemma}\label{lem:Mn-iso}
For every $n \geq 0$, $M_n$ is indecomposable of defect $-1$, and the
dimension vector $(n^p, n+1)$ matches $\underline{\dim}\, C_{np+1}$
(\eqref{eq:crown-dim-vectors} with $k = n$, $r = 1$). Therefore $M_n
\cong C_{np+1}$.
\end{lemma}

\begin{proof}
For $n=0$, $M_0$ is the simple projective $P(N)=C_1$. Let $n\ge1$ and
$h\in\End_A(M_n)$. Since $\alpha_a=\mathrm{id}$ for $a<p$, the maps
$h_{u_0},\dots,h_{u_{p-1}}$ coincide; call this map $f$ and put $g:=h_N$.
Compatibility with $\alpha_p$ and $\gamma$ gives $g(x)=f(x)$ and
$g(tx)=t\,f(x)$ for all $x\in k[t]_{<n}$. With $c:=g(1)$, induction on $j$
gives $g(t^j)=t^jc$ for $0\le j\le n$. Since
$g(t^{n-1})=f(t^{n-1})\in k[t]_{<n}$, the polynomial $c$ is constant.
Hence $\End_A(M_n)=k$, so $M_n$ is indecomposable. Its defect is
$n-(n+1)=-1$, so it is preprojective. Indecomposable preprojective modules
are determined by their dimension vectors, so $M_n\cong C_{np+1}$ by
\eqref{eq:crown-dim-vectors}.
\end{proof}

The two natural maps $M_n \to M_{n+1}$ are:
\begin{itemize}
\item $\iota_n$: inclusion at each vertex ($k[t]_{<n} \hookrightarrow
  k[t]_{<n+1}$ and $k[t]_{\leq n} \hookrightarrow k[t]_{\leq n+1}$);
\item $\sigma_n$: multiplication by $t$ at each vertex ($\times t$
  composed with the natural inclusion).
\end{itemize}
These are morphisms of representations (they commute with $\alpha_a$
and $\gamma$ because multiplication by $t$ commutes with $\times t$),
and they form a $k$-basis of the $2$-dimensional space $\Hom_A(M_n,
M_{n+1})$.

\begin{proposition}[Cokernels of the two basis maps]\label{prop:Mn-coker}
For every $n \geq 0$:
\begin{enumerate}[label=\textup{(\roman*)}]
\item $\coker(\iota_n) \in T_0$;
\item $\coker(\sigma_n) \in T_\infty$;
\item $\coker(a \sigma_n + b \iota_n)$ lies in an interior tube
  $T_\lambda$ for some $\lambda \in k^\times$ whenever $a b \neq 0$.
\end{enumerate}
\end{proposition}

\begin{proof}
\textup{(i)} The cokernel $R$ of $\iota_n$ is spanned by the class of $t^n$
at each $u_a$ ($a<p$) and of $t^{n+1}$ at $N$. Here $\alpha_a$ ($a<p$) and
$\gamma$ are isomorphisms and $\alpha_p=0$. So $R$ is indecomposable. The
vertices $u_1,\dots,u_{p-1}$ support a submodule $U$ with composition
factors $S(u_1),\dots,S(u_{p-1})$, and $R/U\cong M(\gamma)$. All these
factors are mouth modules of $T_0$, so $R\in\mathrm{add}(T_0)$ by
Lemma~\ref{lem:tube-ext-closed}.

\textup{(ii)} The cokernel of $\sigma_n$ is spanned by the class of $1$ at
every vertex. All arrows $\alpha_a$ (including $\alpha_p$) act as
isomorphisms, and $\gamma=0$ since $t$ lies in the image of $\sigma_n$.
Hence $\coker(\sigma_n)\cong M(\alpha_p\cdots\alpha_1)=S_1^{(\infty)}$.

\textup{(iii)} Let $ab\neq0$ and $\mu:=-b/a$. The map $a\sigma_n+b\iota_n$
is multiplication by $a(t-\mu)$ at every vertex. Evaluation at $t=\mu$
identifies each vertex space of the cokernel with $k$. All $\alpha_a$
become the identity and $\gamma$ becomes multiplication by $\mu$. Hence the
cokernel is $B(\mu,1)\in T_\mu$, with $\mu\in k^\times$.
\end{proof}

\begin{proposition}\label{prop:FG-normal-form}
Fix isomorphisms $\varphi_j \colon M_j \xrightarrow{\sim} C_{jp+1}$.
There exist nonzero scalars $c_j, d_j \in k^\times$ such that
\[
F_j \;=\; c_j \, \varphi_{j+1} \iota_j \varphi_j^{-1},
\qquad
G_j \;=\; d_j \, \varphi_{j+1} \sigma_j \varphi_j^{-1}
\qquad (j \geq 0).
\]
Moreover, after a further rescaling of the isomorphisms $\varphi_j$ and
of the morphisms $g_n$ (each $g_n \mapsto \alpha g_n$ with a common
scalar $\alpha$), one can arrange
\[
F_j \;=\; \varphi_{j+1} \iota_j \varphi_j^{-1},
\qquad
G_j \;=\; \varphi_{j+1} \sigma_j \varphi_j^{-1}
\qquad (j \geq 0).
\]
\end{proposition}

\begin{proof}
Under the identifications $\varphi_j$, the space $\Hom_A(C_{jp+1},
C_{(j+1)p+1})$ is identified with $\Hom_A(M_j, M_{j+1}) = k \cdot
\iota_j \oplus k \cdot \sigma_j$. The cokernel of $F_j = f_{(j+1)p}
\circ \cdots \circ f_{jp+1}$ (the $p$-step spine composite) is the
cokernel of the $p$-step East composite $\Phi_p^{(0)}$ from $C(0, j)$,
which by Lemma~\ref{lem:coker-rays}\textup{(i)} equals $S_1^{(0)}[p]
\in T_0$. By Proposition~\ref{prop:Mn-coker}\textup{(i)}, only the
$\iota_j$-component has cokernel in $T_0$; hence $F_j$ is a nonzero
scalar multiple of $\varphi_{j+1}\iota_j\varphi_j^{-1}$, giving $F_j =
c_j \varphi_{j+1}\iota_j\varphi_j^{-1}$.

Similarly, the cokernel of $G_j = g_{jp+1}$ is $\coker(n_{0,j}) =
S_1^{(\infty)} \in T_\infty$ by \eqref{eq:grid-cokers} (since $q = 1$,
$(j \bmod 1) + 1 = 1$). By Proposition~\ref{prop:Mn-coker}\textup{(ii)},
only the $\sigma_j$-component has cokernel in $T_\infty$; hence
$G_j = d_j \varphi_{j+1}\sigma_j\varphi_j^{-1}$.

\emph{Mesh relations.} The mesh relation $g_{n+1} f_n = f_{n+p} g_n$
of \eqref{eq:crown-ass} iterated $p$ times gives
\[
G_{j+1} F_j \;=\; F_{j+1} G_j
\qquad \text{in } \Hom_A(C_{jp+1}, C_{(j+2)p+1}).
\]
Substituting the normal forms and using $\sigma_{j+1}\iota_j =
\iota_{j+1}\sigma_j$ in $\Hom_A(M_j, M_{j+2})$ (both equal
multiplication by $t$ followed by inclusion):
\[
d_{j+1} c_j \;=\; c_{j+1} d_j \qquad (j \geq 0).
\]
Thus the ratio $c_j / d_j$ is constant in $j$.

\emph{Rescaling.} Rescaling the isomorphisms $\varphi_j$ by
$\varphi_j \mapsto \lambda_j \varphi_j$ replaces $c_j$ by
$(\lambda_j/\lambda_{j+1}) c_j$ (with $\lambda_0$ free, and $\lambda_j$
for $j \geq 1$ determined by $\lambda_0$ and the $c_i$'s). Choose
$\lambda_0 = 1$ and $\lambda_{j+1} = c_j \lambda_j$, so that
$(\lambda_j/\lambda_{j+1}) c_j = 1$. Then $c_j = 1$ for all $j$. From
$c_j / d_j = \text{const}$ we get $d_j = d$ independent of $j$.

Finally, rescale the maps $g_n \mapsto d^{-1} g_n$. This preserves
every mesh relation $g_{n+1} f_n = f_{n+p} g_n$ (both sides scale by
$d^{-1}$), converts $G_j = g_{jp+1}$ into $d^{-1} G_j =
\varphi_{j+1}\sigma_j\varphi_j^{-1}$, and leaves $F_j$ unchanged. So
$F_j = \varphi_{j+1}\iota_j\varphi_j^{-1}$ and $G_j =
\varphi_{j+1}\sigma_j\varphi_j^{-1}$ for all $j \geq 0$.
\end{proof}

\begin{remark}\label{rem:h-lambda-form}
Under the normal form of Proposition~\ref{prop:FG-normal-form},
$h_\lambda^{(j)} = G_j - \lambda F_j$ becomes $\varphi_{j+1}(\sigma_j -
\lambda \iota_j)\varphi_j^{-1}$. At each internal vertex, $\sigma_j -
\lambda \iota_j$ acts as $\times (t - \lambda)$ on $k[t]_{<j} \to
k[t]_{<j+1}$; at $N$, it acts as $\times (t - \lambda)$ on $k[t]_{\leq
j} \to k[t]_{\leq j+1}$.
\end{remark}

\subsection{The cokernels of probe composites}
\label{sec:crown-coker}

\begin{proposition}\label{prop:crown-coker}
For every $\lambda \in k^\times$ and $k \geq 1$, the composite
$\Phi_k^\lambda := h_\lambda^{(k-1)} \circ \cdots \circ h_\lambda^{(0)}
\colon C_1 \hookrightarrow C_{kp+1}$ is a monomorphism with cokernel
$R_\lambda^{(k)} := \coker(\Phi_k^\lambda) \cong B(\lambda, k) \in
T_\lambda$.
\end{proposition}

\begin{proof}
By Proposition~\ref{prop:FG-normal-form}, after rescaling we may assume
$F_j = \iota_j$ and $G_j = \sigma_j$ under the identifications
$\varphi_j \colon M_j \xrightarrow{\sim} C_{jp+1}$. Then
$h_\lambda^{(j)} = \sigma_j - \lambda \iota_j$, which acts at each
vertex as $\times (t - \lambda)$ (see Remark~\ref{rem:h-lambda-form}).
The $k$-step composite $\Phi_k^\lambda$ acts at the sink $N$ of $M_0 =
k[t]_{\leq 0} = k$ as $\times (t - \lambda)^k$: the unique basis
element $1$ is sent to $(t - \lambda)^k \in k[t]_{\leq k} =
M_k(N)$.

The module $C_{kp+1} = M_k$ has a $k$-basis at each vertex; put
\[
e_i^{(a)} := t^{i-1} \quad (1 \leq i \leq k,\ 0 \leq a \leq p-1),
\qquad
w_i := t^{i-1} \quad (1 \leq i \leq k+1),
\]
where $e_i^{(a)}$ lives at $u_a$ and $w_i$ at $N$. The image
$\Phi_k^\lambda(M_0)$ is spanned by $\sum_{m=0}^{k} (-1)^{k-m}
\binom{k}{m} \lambda^{k-m} w_{m+1}$ at $N$ (the image of $1$ under
$\times (t - \lambda)^k$).

Put $R := C_{kp+1}/\im(\Phi_k^\lambda)$. For $1 \leq s \leq k$ define
\[
e_s'^{(a)} := \sum_{m=0}^{k-s} (-1)^{k-s-m} \binom{k-s}{m}
\lambda^{k-s-m} \bar e_{m+1}^{(a)}
\quad (0 \leq a \leq p-1),
\]
\[
w_s' := \sum_{m=0}^{k-s} (-1)^{k-s-m} \binom{k-s}{m}
\lambda^{k-s-m} \bar w_{m+1},
\]
where $\bar{\cdot}$ denotes the class in $R$. Using the arrow actions
$\alpha_a = \mathrm{id}$ ($a < p$), $\alpha_p =$ inclusion,
$\gamma = \times t$, and Pascal's identity, one checks
$T_{\alpha_a}(e_s'^{(a-1)}) = e_s'^{(a)}$ ($a < p$),
$T_{\alpha_p}(e_s'^{(p-1)}) = w_s'$, and
\[
T_\gamma(e_s'^{(0)}) - \lambda w_s' \;=\;
\begin{cases}
0, & \text{if } s = 1, \\
w_{s-1}', & \text{if } 2 \leq s \leq k.
\end{cases}
\]
So in the basis $(e_s'^{(0)}, \dots, e_s'^{(p-1)}, w_s')_{s=1}^k$ the
arrow actions are $T_{\alpha_a} = I_k$ for $1 \leq a \leq p$ and
$T_\gamma = J_k(\lambda)$. Therefore $R \cong B(\lambda, k) \in
T_\lambda$.
\end{proof}

\begin{example}
\label{ex:crown-coker-A21}
For $p = 2$, $k = 2$, $\lambda \in k^\times$: the module
$R_\lambda^{(2)} = B(\lambda, 2)$ has dimension vector $2\delta = (2,
2, 2)$, and on each vertex its basis is
\[
\{w_1', w_2'\}, \qquad \{e_1'^{(0)}, e_2'^{(0)}\}, \qquad
\{e_1'^{(1)}, e_2'^{(1)}\},
\]
with $T_{\alpha_1} = I_2$, $T_{\alpha_2} = I_2$, $T_\gamma =
\begin{pmatrix} \lambda & 1 \\ 0 & \lambda \end{pmatrix}$.
\end{example}

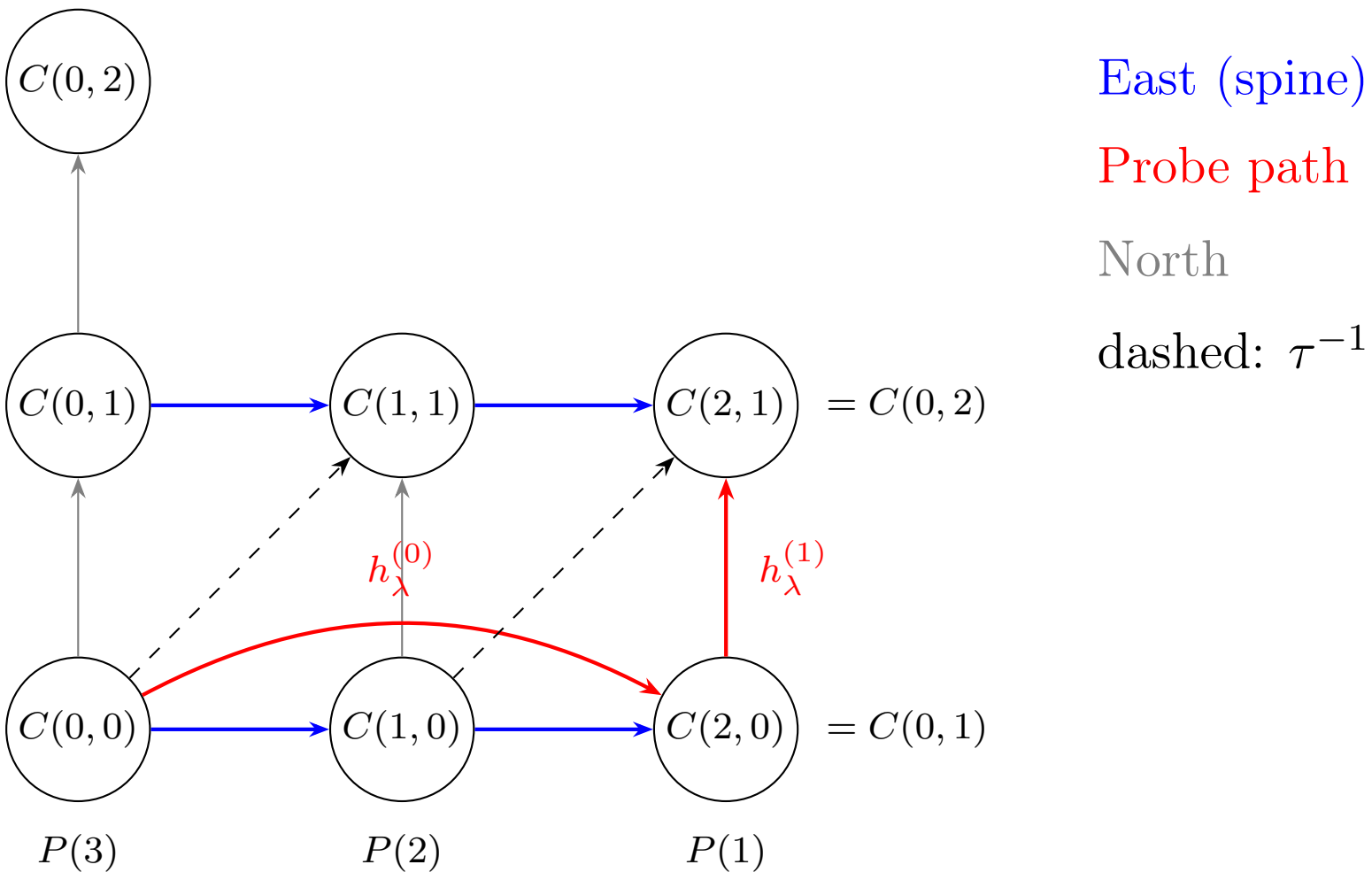
\begin{figure}[ht]
\centering
\begin{tikzpicture}[scale=1.1,
  gridnode/.style={circle, draw, inner sep=1.5pt, minimum size=0.95cm, font=\scriptsize}]
  \node[gridnode] (A) at (0, 0)     {$C(0,0)$};
  \node[gridnode] (B) at (2.2, 0)   {$C(1,0)$};
  \node[gridnode] (C) at (4.4, 0)   {$C(2,0)$};
  \node[gridnode] (D) at (0, 2.2)   {$C(0,1)$};
  \node[gridnode] (E) at (2.2, 2.2) {$C(1,1)$};
  \node[gridnode] (F) at (4.4, 2.2) {$C(2,1)$};
  \node[gridnode] (G) at (0, 4.4)   {$C(0,2)$};

  \draw[-{Stealth[length=1.5mm]}, blue, thick] (A) -- (B);
  \draw[-{Stealth[length=1.5mm]}, blue, thick] (B) -- (C);
  \draw[-{Stealth[length=1.5mm]}, blue, thick] (D) -- (E);
  \draw[-{Stealth[length=1.5mm]}, blue, thick] (E) -- (F);

  \draw[-{Stealth[length=1.5mm]}, gray] (A) -- (D);
  \draw[-{Stealth[length=1.5mm]}, gray] (B) -- (E);
  \draw[-{Stealth[length=1.5mm]}, gray] (D) -- (G);

  \draw[-{Stealth[length=1.6mm]}, red, thick]
    (A) to[bend left=28] node[above=2pt, red, font=\scriptsize] {$h_\lambda^{(0)}$} (C);
  \draw[-{Stealth[length=1.6mm]}, red, thick]
    (C) -- node[right=3pt, red, font=\scriptsize] {$h_\lambda^{(1)}$} (F);

  \draw[-{Stealth[length=1.5mm]}, dashed] (A) -- (E);
  \draw[-{Stealth[length=1.5mm]}, dashed] (B) -- (F);

  \node[below=3pt of A, font=\scriptsize] {$P(3)$};
  \node[below=3pt of B, font=\scriptsize] {$P(2)$};
  \node[below=3pt of C, font=\scriptsize] {$P(1)$};

  \node[right=2pt of C, font=\scriptsize] {$=C(0,1)$};
  \node[right=2pt of F, font=\scriptsize] {$=C(0,2)$};

  \node[blue, anchor=west] at (6.8, 4.4) {East (spine)};
  \node[red, anchor=west]  at (6.8, 3.8) {Probe path};
  \node[gray, anchor=west] at (6.8, 3.2) {North};
  \node[anchor=west]       at (6.8, 2.6) {dashed: $\tau^{-1}$};
\end{tikzpicture}
\caption{The unfolded grid for $\tilde{A}_{2,1}$ ($p=2$, $q=1$).
Blue: East spine arrows. Red: probe path at $\lambda \in k^\times$
with cokernels $B(\lambda,1)$ and $B(\lambda,2)$ in $T_\lambda$.
Gray: North arrows (of which the basis $g_n$ are the $n$-th North
arrows $C_n \to C_{n+p}$). Dashed: $\tau^{-1}$ (diagonal
$(i,j) \mapsto (i+1,j+1)$). Note $C(2,0) = C(0,1)$ and $C(2,1) =
C(0,2)$; the two copies of $P(1)$ are identified in the cylindrical
quotient.}
\label{fig:crown-grid-A21}
\end{figure}

\subsection{Interior adic modules fail $(\mathrm{H})$}
\label{sec:crown-adic-interior}

\begin{lemma}\label{lem:crown-adic-interior-fails}
For every $\lambda \in k^\times$, the interior adic module
$A_\infty^\lambda$ fails $(\mathrm{H})$.
\end{lemma}

\begin{proof}
Realize $E := A_\infty^\lambda$ as the representation with $k[[X]]$ at
every vertex of the crown quiver, $\alpha_a = \mathrm{id}$ for $a < p$,
$\alpha_p = \mathrm{id}$, and $\gamma = \times (\lambda + X)$ (this is
the $q = 1$ specialization of the $M^{\lambda+X}$-model of
Section~\ref{sec:kronecker}).

A morphism $h \colon M_n \to E$ (where $M_n$ is from
\S\ref{sec:crown-Mn}) is determined by $c := h_N(1) \in k[[X]]$ via
$h_N(q) = q(\lambda + X) c$ for $q \in k[t]_{\leq n}$ (compatibility
with $\alpha_p = $ inclusion and $\gamma = \times t$ gives this
formula; see the analogous computation in
Lemma~\ref{lem:kronecker-hom}). Every $c \in k[[X]]$ occurs, so
\[
\Hom_A(M_n, E) \;\cong\; k[[X]], \qquad h \mapsto h_N(1).
\]

Consider the probe path at $\lambda$. By Proposition~\ref{prop:crown-coker}
in its $\iota$/$\sigma$ form (Proposition~\ref{prop:FG-normal-form}),
the $k$-step composite $\Phi_k^\lambda \colon M_0 \to M_k$ acts at $N$
by $\times (t - \lambda)^k$, sending $1$ to $(t - \lambda)^k$. Under
the identification $\Hom_A(M_k, E) \cong k[[X]]$ (via $h \mapsto
h_N(1)$), the precomposition $(\Phi_k^\lambda)^* \colon \Hom_A(M_k, E)
\to \Hom_A(M_0, E)$ sends $h$ (identified with $c = h_N(1)$) to $h
\circ \Phi_k^\lambda$ (identified with $(h \circ \Phi_k^\lambda)_N(1)
= h_N((t - \lambda)^k) = ((\lambda + X) - \lambda)^k c = X^k c$). So
$(\Phi_k^\lambda)^*$ is multiplication by $X^k$ on $k[[X]]$.

Its image is $X^k k[[X]]$, which has $k$-codimension $k$. Since $k$
grows with $k$, the descending chain
\[
\im(\Phi_1^{\lambda*}) \supseteq \im(\Phi_2^{\lambda*}) \supseteq \cdots
\]
does not stabilize. So $A_\infty^\lambda$ fails $(\mathrm{H})$.
\end{proof}

\subsection{Boundary adic modules fail $(\mathrm{H})$}
\label{sec:crown-adic-boundary}

\begin{lemma}\label{lem:crown-adic-boundary-fails}
Every boundary adic module over $A = k\tilde{A}_{p,1}$ with $p \geq 2$
fails $(\mathrm{H})$. Specifically:
\begin{enumerate}[label=\textup{(\roman*)}]
\item For $1 \leq r \leq p$, the boundary adic $\widehat{S}_{r-1}^{(0)}
\in T_0$ (indices modulo $p$) fails $(\mathrm{H})$ along the East ray
from $C(r-1, 0)$.
\item The boundary adic $\widehat{S}_1^{(\infty)} \in T_\infty$ fails
$(\mathrm{H})$ along the North ray from $C(0,0)$.
\end{enumerate}
\end{lemma}

\begin{proof}
\textup{(i)} Fix $r$ with $1 \leq r \leq p$ and set $B_m :=
S_r^{(0)}[mp]$, the uniserial module of regular length $mp$ with socle
$S_r^{(0)}$. By the standard formula $\operatorname{top}(S_r[n]) =
\tau^{-(n-1)} S_r$ and $\tau S_r = S_{r-1}$, we have
$\operatorname{top}(B_m) = \tau^{-(mp-1)} S_r = \tau S_r = S_{r-1}$;
so $B_m = [mp] S_{r-1}^{(0)}$ and the inverse limit along the coray
epimorphisms is the top-fixed adic
\[
\widehat{S}_{r-1}^{(0)} \;=\; \varprojlim_m [mp] S_{r-1}^{(0)}
\;=\; \varprojlim_m B_m.
\]
As $r$ ranges over $\{1, \dots, p\}$, the indices $r - 1$ range modulo
$p$ over all of $T_0$, so all $p$ boundary adics in $T_0$ are covered.

Along the East ray from $C(r-1, 0)$, the $kp$-step East composite
$\Phi_{kp}^{(0)} \colon C(r-1, 0) \hookrightarrow C(r-1+kp, 0)$ has
cokernel $R := S_r^{(0)}[kp] \in T_0$ by
Lemma~\ref{lem:coker-rays}\textup{(i)}. Applying $\Hom_A(-, B_m)$ to
\[
0 \to C(r-1, 0) \xrightarrow{\Phi_{kp}^{(0)}} C(r-1+kp, 0) \to R \to 0
\]
and using $\Ext^1_A(C(r-1+kp, 0), B_m) = 0$ (preprojective to regular)
gives
\begin{equation}\label{eq:crown-boundary-exact}
\begin{aligned}
0 \to \Hom_A(R, B_m) &\to \Hom_A\bigl(C(r-1+kp, 0),\, B_m\bigr) \\
&\to \Hom_A\bigl(C(r-1, 0),\, B_m\bigr)
\to \Ext^1_A(R, B_m) \to 0.
\end{aligned}
\end{equation}
Both middle terms have dimension $m$: since $\partial(\text{preproj}) =
-1$, $\langle \underline{\dim}\, C_n, m\delta \rangle = m$. By the
standard tube formula in a rank-$p$ tube
(\cite[Lemma~XII.2.1]{SS07}),
\[
\dim_k \Hom_A\bigl(S_r^{(0)}[kp],\, S_r^{(0)}[mp]\bigr)
= \#\{\ell \in \{1, \dots, \min(kp, mp)\} : \ell \equiv kp \pmod p\}
= k \qquad (m \geq k),
\]
so $\dim_k \Ext^1_A(R, B_m) = k$ for $m \geq k$.

The coray epimorphisms $B_{m+1}\twoheadrightarrow B_m$ induce maps between
these exact sequences. Since $A$ is hereditary, the induced maps
$\Ext^1_A(R,B_{m+1})\to\Ext^1_A(R,B_m)$ are surjective, hence bijective for
$m\ge k$ by comparing dimensions. All terms are finite dimensional, and
inverse limits are exact on towers of finite-dimensional vector spaces.
Passing to the limit therefore gives an exact sequence
\[
\Hom_A\bigl(C(r-1+kp, 0),\, \widehat{S}_{r-1}^{(0)}\bigr)
\xrightarrow{\;(\Phi_{kp}^{(0)})^*\;}
\Hom_A\bigl(C(r-1, 0),\, \widehat{S}_{r-1}^{(0)}\bigr)
\to \varprojlim_m \Ext^1_A(R, B_m) \to 0.
\]
Hence $\operatorname{codim}_k \im\bigl((\Phi_{kp}^{(0)})^*\bigr) =
\dim_k \varprojlim_m \Ext^1_A(R, B_m) = k$. As $k$ grows, the chain
does not stabilize. So $\widehat{S}_{r-1}^{(0)}$ fails $(\mathrm{H})$.

\textup{(ii)} For $q = 1$ the boundary tube $T_\infty$ has rank $1$,
with a single mouth quasi-simple $S_1^{(\infty)} = M(\alpha_p \cdots
\alpha_1)$ of dimension vector $\delta$. Set $B'_m := S_1^{(\infty)}[m]
= [m]S_1^{(\infty)}$ (since $q = 1$, socle-fixed and top-fixed
coincide), of dimension vector $m\delta$; the adic is
$\widehat{S}_1^{(\infty)} = \varprojlim_m B'_m$.

Along the North ray from $C(0,0)$, the $k$-step North composite
$\Phi_k^{(\infty)} \colon C(0, 0) \hookrightarrow C(0, k)$ has
cokernel $S_1^{(\infty)}[k] \in T_\infty$ by
Lemma~\ref{lem:coker-rays}\textup{(ii)}. Applying $\Hom_A(-, B'_m)$
and using $\Ext^1_A(C(0,k), B'_m) = 0$ gives
\[
0 \to \Hom_A(S_1^{(\infty)}[k], B'_m) \to \Hom_A(C(0,k), B'_m) \to
\Hom_A(C(0,0), B'_m) \to \Ext^1_A(S_1^{(\infty)}[k], B'_m) \to 0.
\]
The two middle terms both have dimension $m$ (Euler form, as above).
By the rank-$1$ tube formula, $\dim_k \Hom_A(S_1^{(\infty)}[k], B'_m)
= \min(k, m) = k$ for $m \geq k$; so $\dim_k \Ext^1_A(S_1^{(\infty)}
[k], B'_m) = k$. The same surjectivity-and-constant-dimension argument
shows the transition maps are isomorphisms for $m \geq k$, so the
inverse system is ML of eventual value $k$. Passing to the limit gives
codimension $k$ in $\Hom_A(C(0,0), \widehat{S}_1^{(\infty)})$, growing
with $k$. So $\widehat{S}_1^{(\infty)}$ fails $(\mathrm{H})$.
\end{proof}

\begin{example}
\label{ex:boundary-adic-A21}
For $A = k\tilde{A}_{2,1}$, consider the boundary adic
$\widehat{S}_1^{(0)} \in T_0$ (rank $p = 2$). Set $B_m :=
S_2^{(0)}[2m]$; since $2m$ is a multiple of the tube rank $p = 2$,
the composition factors of $B_m$ are $m$ copies of each of $S_1^{(0)},
S_2^{(0)}$, so
\[
\underline{\dim}\, B_m \;=\; m\bigl(\underline{\dim}\, S_1^{(0)} +
\underline{\dim}\, S_2^{(0)}\bigr) \;=\; m\delta.
\]
The inverse limit along the coray
epimorphisms is $\widehat{S}_1^{(0)} = \varprojlim_m B_m$.

The East ray from $C(1, 0) = P(2)$ has $2$-step composite
$\Phi_2^{(0)} \colon P(2) \to \tau^{-1}P(3)$ (via $P(2) \to P(1) \to
\tau^{-1}P(3)$) with cokernel $R = S_2^{(0)}[2]$, of dimension vector
$\delta = (1, 1, 1)$. In the exact sequence
\[
0 \to \Hom(R, B_m) \to \Hom(\tau^{-1}P(3), B_m) \to
\Hom(P(2), B_m) \to \Ext^1(R, B_m) \to 0,
\]
the middle terms both have dimension $m$ (Euler form, as above); by
the tube formula $\dim \Hom(S_2^{(0)}[2], S_2^{(0)}[2m]) = 1$ (only
$\ell = 2$ in $\{1, 2\}$ satisfies $\ell \equiv 2 \pmod 2$); so exactness gives $1-m+m-\dim_k\Ext^1_A(R,B_m)=0$, that is,
$\dim_k\Ext^1_A(R,B_m)=1$. After $k$ iterations,
$\dim\Ext^1(R_k, B_m) = k$ for $m \geq k$, giving codimension $k$ in
the precomposition images and hence failure of $(\mathrm{H})$.
\end{example}

\subsection{Pr\"ufer and generic modules}
\label{sec:crown-prufer-generic}

\begin{lemma}\label{lem:crown-prufer}
Every Pr\"ufer module $S[\infty]$ (boundary or interior) over $A =
k\tilde{A}_{p,1}$ with $p \geq 2$ satisfies both $(\mathrm{ZH})$ and
$(\mathrm{H})$. The generic module $G$ satisfies both conditions.
\end{lemma}

\begin{proof}
\textup{Pr\"ufer modules.} By
Proposition~\ref{prop:sigma-PI-four-classes}\textup{(ii)}, every
Pr\"ufer module $S[\infty]$ is Artinian as a left module over its
endomorphism ring $\End_A(S[\infty])$, hence satisfies $(\mathrm{ZH})$.
Then $(\mathrm{H})$ follows by Proposition~\ref{prop:ZH-implies-H}.

\textup{Generic module.} By
Proposition~\ref{prop:sigma-PI-four-classes}\textup{(iv)}, $G$ is
endofinite of endolength $\sum_{i \in Q_0} \delta_i$, hence satisfies
$(\mathrm{ZH})$ and $(\mathrm{H})$ (again via
Proposition~\ref{prop:ZH-implies-H}).
\end{proof}

\subsection{Proof of the crown theorem}
\label{sec:crown-assembly}

\begin{proof}[Proof of Theorem~\ref{thm:main-intro}\textup{(a)} for $p \geq 2$]
Let $E \in \Zg(A)$ be an indecomposable pure-injective right $A$-module.
By Ringel's classification (Theorem~\ref{thm:ringel}), $E$ belongs to
one of the four families.
\begin{itemize}
\item Finite dimensional: both $(\mathrm{H})$ and $(\mathrm{ZH})$ hold
  (Lemma~\ref{lem:fd-endofinite} and
  Proposition~\ref{prop:sigma-PI-four-classes}\textup{(i)}, together
  with Proposition~\ref{prop:ZH-implies-H}).
\item Pr\"ufer $S[\infty]$: both hold (Lemma~\ref{lem:crown-prufer}).
\item Adic $\widehat{S}$: $(\mathrm{ZH})$ fails
  (Proposition~\ref{prop:sigma-PI-four-classes}\textup{(iii)}); and
  $(\mathrm{H})$ fails:
  \begin{itemize}
  \item interior ($\lambda \in k^\times$):
    Lemma~\ref{lem:crown-adic-interior-fails};
  \item boundary: Lemma~\ref{lem:crown-adic-boundary-fails}.
  \end{itemize}
\item Generic $G$: both hold (Lemma~\ref{lem:crown-prufer}).
\end{itemize}
So $(\mathrm{H}) \Leftrightarrow (\mathrm{ZH})$ for every $E \in
\Zg(A)$.
\end{proof}

\begin{remark}\label{rem:crown-p1}
Together with Theorem~\ref{thm:kronecker-intro} (the $p = 1$ case,
Section~\ref{sec:kronecker}), the above establishes
Theorem~\ref{thm:main-intro}\textup{(a)} for all $p \geq 1$.
\end{remark}
%

\section{The no-bypass case}
\label{sec:no-bypass}

In this section we prove Theorem~\ref{thm:main-intro}\textup{(b)} for
$p, q \geq 2$: over $A = k\tilde{A}_{p,q}$ with $p, q \geq 2$, the
hammock descent condition $(\mathrm{H})$ does \emph{not} characterize
$\Sigma$-pure-injectivity. The reason is a sharp combinatorial
constraint imposed by the absence of a bypass arrow: every arrow $X
\to Y$ in the preprojective component satisfies $\dim_k \Hom_A(X, Y)
= 1$, and consequently every path cokernel in $\mathcal{P}$ lies in
the boundary tubes $T_0 \cup T_\infty$. No perturbed irreducible can
reach an interior tube $T_\lambda$ ($\lambda \in k^\times$), so
interior adic modules --- which fail $(\mathrm{ZH})$ by
Proposition~\ref{prop:sigma-PI-four-classes}\textup{(iii)} ---
nevertheless satisfy $(\mathrm{H})$.

The section is organised as follows.
\S\ref{sec:no-bypass-separation} proves arm separation
(Lemma~\ref{lem:arm-separation}) and its consequence
(Corollary~\ref{cor:string-hooks}). \S\ref{sec:no-bypass-cokers}
establishes the boundary confinement of path cokernels
(Proposition~\ref{prop:no-bypass-coker}) and orthogonality with
interior tubes (Corollary~\ref{cor:no-bypass-orthogonality}).
\S\ref{sec:no-bypass-adic} proves that interior adic modules satisfy
$(\mathrm{H})$ (Theorem~\ref{thm:no-bypass-interior-adic}).
\S\ref{sec:no-bypass-boundary} proves that boundary adic modules fail
both conditions (Theorem~\ref{thm:no-bypass-boundary-adic}).
\S\ref{sec:no-bypass-others} records the behaviour of the remaining
families, and \S\ref{sec:no-bypass-proof} assembles the proof of
Theorem~\ref{thm:main-intro}\textup{(b)}.

Throughout, $A = k\tilde{A}_{p,q}$ with $p, q \geq 2$, and we follow the
quiver and tube conventions of \S\ref{sec:prelim-Apq} and
\S\ref{sec:structure}.

\subsection{Arm separation and the combinatorial description of irreducibles}
\label{sec:no-bypass-separation}

\begin{lemma}\label{lem:arm-separation}
Let $A = k\tilde{A}_{p,q}$ with $p, q \geq 2$. For every pair of
indecomposable preprojective modules $X, Y \in \ind(\mathcal{P})$
connected by an arrow $X \to Y$ in $\Gamma(\mathcal{P})$, one has
\[
\dim_k \Hom_A(X, Y) \;=\; 1.
\]
\end{lemma}

\begin{proof}
By \cite[Proposition~VIII.2.1(a)]{ASS06}, every vertex $X$ of
$\Gamma(\mathcal{P})$ has the form $X = \tau^{-m} P(i)$ for a unique
pair $(m, i) \in \mathbb{N} \times Q_0$, and every arrow $X \to Y$ in
$\Gamma(\mathcal{P})$ is the $\tau^{-m}$-translate of an outgoing arrow
$P(i) \to Z$ starting at an indecomposable projective $P(i)$. Since $A$
is hereditary, the preprojective component contains no injective
modules (for connected tame hereditary $A$, injectives are
preinjective), so $\tau^{-m}$ is a well-defined autoequivalence on
$\mathcal{P}$; the induced map
\[
\Hom_A\bigl(\tau^{-m} P(i),\, \tau^{-m} Z\bigr)
\;\longrightarrow\;
\Hom_A(P(i), Z)
\]
is an isomorphism (this is the $\tau$-equivariance of Hom on the
preprojective component, \cite[Corollary~IV.2.15]{ASS06}). Therefore
$\dim_k \Hom_A(X, Y) = \dim_k \Hom_A(P(i), Z) =
(\underline{\dim}\, Z)_i$. We evaluate $(\underline{\dim}\, Z)_i$ for
the two types of arrows starting at $P(i)$
(\cite[Proposition~VIII.1.5]{ASS06}).

\emph{Case A (Type~I arrows).} Here $Z = P(x)$ for an arrow
$x \to i$ in $Q$, and $(\underline{\dim}\, P(x))_i$ equals the number
of directed paths in $Q$ from $x$ to $i$ (\eqref{eq:dim-P}). In
$\tilde{A}_{p,q}$ the only pair of vertices joined by more than one
directed path is $(1, N)$: the upper arm of length $p$ and the lower
arm of length $q$ both connect the source to the sink. When $p, q
\geq 2$ neither arm has length $1$, so there is no arrow $1 \to N$ in
$Q$. Consequently for every arrow $x \to i$ of $Q$ one has $(x, i)
\neq (1, N)$, and the arrow $x \to i$ itself is the unique directed
path from $x$ to $i$. Hence $\dim_k \Hom_A(P(i), P(x)) = 1$.

\emph{Case B (Type~II arrows).} Here $Z = \tau^{-1} P(j)$ for an arrow
$i \to j$ of $Q$, and $\dim_k \Hom_A(P(i), \tau^{-1} P(j))
= (\underline{\dim}\,\tau^{-1} P(j))_i$. We consider three subcases
according to $j$.

\emph{Subcase B.1 ($j = N$, the sink).} From the almost split sequence
$0 \to P(N) \to P(u_{p-1}) \oplus P(v_{q-1}) \to \tau^{-1}P(N) \to 0$
we obtain, in dimension vectors,
\[
\underline{\dim}\,\tau^{-1}P(N)
\;=\; \underline{\dim}\, P(u_{p-1}) + \underline{\dim}\, P(v_{q-1})
    - \underline{\dim}\, P(N).
\]
Since $\underline{\dim}\, P(u_{p-1}) = e_{u_{p-1}} + e_N$ and
$\underline{\dim}\, P(v_{q-1}) = e_{v_{q-1}} + e_N$ (by
\eqref{eq:dim-P}: $u_{p-1}$ and $v_{q-1}$ have only themselves and $N$
as successors) while $\underline{\dim}\, P(N) = e_N$, we obtain
$\underline{\dim}\,\tau^{-1}P(N) = e_{u_{p-1}} + e_{v_{q-1}} + e_N$.
The vertices $u_{p-1}$ and $v_{q-1}$ are distinct because $p, q \geq
2$ makes them internal vertices of opposite arms. Hence for the two
arrows $u_{p-1} \to N$ and $v_{q-1} \to N$ of $Q$:
\[
\bigl(\underline{\dim}\,\tau^{-1}P(N)\bigr)_{u_{p-1}} = 1,
\qquad
\bigl(\underline{\dim}\,\tau^{-1}P(N)\bigr)_{v_{q-1}} = 1.
\]

\emph{Subcase B.2 ($j = u_a$, internal upper-arm vertex, $1 \leq a \leq
p - 1$).} The unique incoming arrow to $u_a$ is $\alpha_a \colon
u_{a-1} \to u_a$ (with $u_0 = 1$). We first establish, by downward
induction on $c \in \{a+1, \dots, p\}$, that
\begin{equation}\label{eq:upstream-vanish}
\bigl(\underline{\dim}\,\tau^{-1}P(u_c)\bigr)_{u_{a-1}} \;=\; 0.
\end{equation}
\emph{Base case $c = p$ ($u_p = N$).} From Subcase B.1,
$\underline{\dim}\,\tau^{-1}P(N)$ has support on $\{u_{p-1}, v_{q-1},
N\}$. Since $a \leq p - 1$ gives $a - 1 \leq p - 2 < p - 1$, the entry
at $u_{a-1}$ is $0$.

\emph{Inductive step $a + 1 \leq c \leq p - 1$.} The almost split
sequence at $P(u_c)$ is
\[
0 \to P(u_c) \to P(u_{c-1}) \oplus \tau^{-1}P(u_{c+1})
\to \tau^{-1}P(u_c) \to 0
\]
(for $1 \leq c \leq p-1$, $u_c$ has unique incoming $\alpha_c$ and
unique outgoing $\alpha_{c+1}$). Hence in dimension vectors
\[
\underline{\dim}\,\tau^{-1}P(u_c)
= \underline{\dim}\, P(u_{c-1})
+ \underline{\dim}\,\tau^{-1}P(u_{c+1})
- \underline{\dim}\, P(u_c).
\]
Taking the $u_{a-1}$-entry: since $c - 1 \geq a > a - 1$, the vertex
$u_{a-1}$ is strictly upstream of both $u_{c-1}$ and $u_c$ in the
directed upper arm, so both preprojective entries vanish
($(\underline{\dim}\, P(u_{c-1}))_{u_{a-1}} = (\underline{\dim}\,
P(u_c))_{u_{a-1}} = 0$). By the induction hypothesis,
$(\underline{\dim}\,\tau^{-1}P(u_{c+1}))_{u_{a-1}} = 0$. So the sum
is $0$, and \eqref{eq:upstream-vanish} follows.

\emph{Final step $c = a$.} Applying the dimension-vector identity at
$c = a$ and reading off the $u_{a-1}$-entry:
\[
\bigl(\underline{\dim}\,\tau^{-1}P(u_a)\bigr)_{u_{a-1}}
= \bigl(\underline{\dim}\, P(u_{a-1})\bigr)_{u_{a-1}}
+ \bigl(\underline{\dim}\,\tau^{-1}P(u_{a+1})\bigr)_{u_{a-1}}
- \bigl(\underline{\dim}\, P(u_a)\bigr)_{u_{a-1}}.
\]
The first term equals $1$ (the lazy path $u_{a-1} \to u_{a-1}$
contributes $\dim_k(e_{u_{a-1}} A e_{u_{a-1}}) = 1$ in the acyclic
quiver); the second term vanishes by \eqref{eq:upstream-vanish}
at $c = a+1$; the third term is $0$ since $u_a \to u_{a-1}$ is
impossible on the directed upper arm. So
$(\underline{\dim}\,\tau^{-1}P(u_a))_{u_{a-1}} = 1$.

\emph{Subcase B.3 ($j = v_b$, internal lower-arm vertex, $1 \leq b
\leq q - 1$).} Symmetric to Subcase B.2 with upper and lower arms
interchanged, giving
$(\underline{\dim}\,\tau^{-1}P(v_b))_{v_{b-1}} = 1$.

Combining Cases A and B, every arrow $X \to Y$ of $\Gamma(\mathcal{P})$
satisfies $\dim_k \Hom_A(X, Y) = 1$.
\end{proof}

\begin{corollary}\label{cor:string-hooks}
Let $A = k\tilde{A}_{p,q}$ with $p, q \geq 2$. Every irreducible
morphism $f \colon X \to Y$ in $\mathcal{P}$ is a nonzero scalar
multiple of the canonical nonzero morphism between the two string
modules $M(v_X)$, $M(v_Y)$ determined by the arrow $X \to Y$ of
$\Gamma(\mathcal{P})$. In particular, the class of irreducibles in
$\mathcal{P}$ coincides up to scalar with the combinatorial string
hook-adjunctions.
\end{corollary}

\begin{proof}
Both $X$ and $Y$ are preprojective, hence finite dimensional string
modules (\cite{ButlerRingel87, Schroer2000}). An arrow of
$\Gamma(\mathcal{P})$ from $X$ to $Y$ is, by definition, an element of
$\rad(X, Y) \setminus \rad^2(X, Y)$ and hence a nonzero morphism.
By Lemma~\ref{lem:arm-separation}, $\dim_k \Hom_A(X, Y) = 1$, so any
nonzero morphism $X \to Y$ is a scalar multiple of the arrow. The
canonical graph map between the string modules $M(v_X)$, $M(v_Y)$,
which exists in $\Hom_A(X, Y) \setminus \{0\}$ by \cite{CrawleyBoevey89}
(the arrow $X \to Y$ in $\Gamma(\mathcal{P})$ is realized by a
string hook-adjunction), is therefore a scalar multiple of that
arrow.
\end{proof}

\begin{example}
\label{ex:arm-sep-A22}
Consider $\tilde{A}_{2,2}$ with vertices $1, 2, 3, 4$, upper arm $1
\xrightarrow{\alpha_1} 2 \xrightarrow{\alpha_2} 4$ and lower arm $1
\xrightarrow{\beta_1} 3 \xrightarrow{\beta_2} 4$. The projective
dimension vectors are
\[
\underline{\dim}\, P(4) = (0, 0, 0, 1), \quad
\underline{\dim}\, P(2) = (0, 1, 0, 1),
\]
\[
\underline{\dim}\, P(3) = (0, 0, 1, 1), \quad
\underline{\dim}\, P(1) = (1, 1, 1, 2).
\]
The four Type~I arrows and their Hom-dimensions:
\[
\begin{array}{c|c|c}
\text{Arrow in } Q & \text{Type~I arrow in } \Gamma(\mathcal{P}) &
\dim_k \Hom_A \\ \hline
\alpha_2 \colon 2 \to 4 & P(4) \hookrightarrow P(2) & (\underline{\dim}\, P(2))_4 = 1 \\
\beta_2 \colon 3 \to 4 & P(4) \hookrightarrow P(3) & (\underline{\dim}\, P(3))_4 = 1 \\
\alpha_1 \colon 1 \to 2 & P(2) \hookrightarrow P(1) & (\underline{\dim}\, P(1))_2 = 1 \\
\beta_1 \colon 1 \to 3 & P(3) \hookrightarrow P(1) & (\underline{\dim}\, P(1))_3 = 1
\end{array}
\]
All four are $1$, confirming arm separation. By contrast, the pair
$(1, 4)$ has two directed paths ($\alpha_2\alpha_1$ and
$\beta_2\beta_1$) but there is no arrow $1 \to 4$ in $Q$. The
$2$-dimensional $\Hom$-space $\Hom_A(P(4), P(1)) = k^2$ is spanned by
the two-step composites $\alpha_2\alpha_1$ and $\beta_2\beta_1$, both
in $\rad^2$; hence this Hom-space arises from a $2$-step composite
and does not correspond to the Hom-space of any arrow of
$\Gamma(\mathcal{P})$ (all of which have $\dim = 1$ by
Lemma~\ref{lem:arm-separation}).
\end{example}

\begin{example}
\label{ex:arm-sep-A21}
In the crown quiver $\tilde{A}_{2,1}$ (vertices $1, 2, 3$; spine
$\alpha_1 \colon 1 \to 2$, $\alpha_2 \colon 2 \to 3$; bypass $\gamma
\colon 1 \to 3$), the arrow $\gamma$ of $Q$ gives a Type~I arrow
$P(3) \to P(1)$ in $\Gamma(\mathcal{P})$. But
\[
\dim_k \Hom_A(P(3), P(1)) \;=\; (\underline{\dim}\, P(1))_3 \;=\; 2,
\]
with basis given by the two paths $1 \to 3$ in $Q$: the bypass arrow
$\gamma$ and the spine composite $\alpha_2 \alpha_1$. So arm
separation fails at this arrow. The two independent morphisms
$\gamma$ and $\alpha_2\alpha_1$ are exactly what enables the
perturbed irreducible $h_\lambda^{(0)} = \gamma - \lambda \alpha_2
\alpha_1$ that appears in Section~\ref{sec:crown}. The contrast
between the two examples is therefore precisely the mechanism of
Theorem~\ref{thm:main-intro}: arm separation in the no-bypass case
blocks such perturbations, while its failure in the crown case
permits them.
\end{example}

\subsection{Cokernels of preprojective paths}
\label{sec:no-bypass-cokers}

\begin{lemma}
\label{lem:add-tubes-ext-closed}
Let $T_1, T_2$ be two distinct tubes in the regular component
$\mathcal{R}$ of $k\tilde{A}_{p,q}$. The subcategory $\mathrm{add}
(T_1 \cup T_2)$ is closed under extensions: if $0 \to X \to Z \to Y
\to 0$ is exact with $X, Y \in \mathrm{add}(T_1 \cup T_2)$, then
$Z \in \mathrm{add}(T_1 \cup T_2)$.
\end{lemma}

\begin{proof}
Write $X = X_1 \oplus X_2$ and $Y = Y_1 \oplus Y_2$ with $X_i, Y_i
\in \mathrm{add}(T_i)$ for $i = 1, 2$. The extension class of $0 \to
X \to Z \to Y \to 0$ lies in $\Ext^1_A(Y, X)$ which decomposes as
\[
\Ext^1_A(Y, X) \;\cong\; \bigoplus_{i, j \in \{1, 2\}}
\Ext^1_A(Y_i, X_j).
\]
The cross terms vanish:
$\Ext^1_A(Y_1, X_2) = \Ext^1_A(T_1, T_2) = 0$ and $\Ext^1_A(Y_2, X_1)
= \Ext^1_A(T_2, T_1) = 0$, by tube orthogonality. So the extension
$Z$ decomposes as $Z_1 \oplus Z_2$ where $Z_i$ is the extension of
$Y_i$ by $X_i$, and by Lemma~\ref{lem:tube-ext-closed} (extension
closure of a single tube) each $Z_i \in \mathrm{add}(T_i)$. Hence
$Z \in \mathrm{add}(T_1 \cup T_2)$.
\end{proof}

\begin{proposition}\label{prop:no-bypass-coker}
Let $A = k\tilde{A}_{p,q}$ with $p, q \geq 2$, and let $\Phi_n = f_n
\circ \cdots \circ f_1 \colon C_0 \hookrightarrow C_n$ be any
$n$-step path of irreducible morphisms in $\mathcal{P}$. Then $\Phi_n$
is a monomorphism and $\coker(\Phi_n) \in \mathrm{add}(T_0 \cup
T_\infty)$.
\end{proposition}

\begin{proof}
By Corollary~\ref{cor:string-hooks} and
Lemma~\ref{lem:east-north}\textup{(iii)}, every irreducible morphism
$f_i \colon C_{i-1} \to C_i$ in $\mathcal{P}$ is a nonzero scalar
multiple of either the East arrow $e_{C_{i-1}}$ or the North arrow
$n_{C_{i-1}}$ of the grid. In particular each $f_i$ is a monomorphism
(Lemma~\ref{lem:preproj-mono}), and $\coker(f_i) \in \mathcal{M}_\partial
\subset T_0 \cup T_\infty$ by \eqref{eq:grid-cokers}.

We proceed by induction on $n \geq 1$, the case $n = 1$ being
immediate from the above.

For $n \geq 2$: both $\Phi_{n-1} = f_{n-1} \circ \cdots \circ f_1$ and
$f_n$ are monomorphisms, so $\Phi_n = f_n \circ \Phi_{n-1}$ is a
monomorphism. Apply the snake lemma to the map of short exact
sequences
\[
\begin{tikzcd}
0 \arrow[r] & C_0 \arrow[r, "\Phi_{n-1}"] \arrow[d, equal] &
C_{n-1} \arrow[r] \arrow[d, "f_n"] &
\coker(\Phi_{n-1}) \arrow[r] \arrow[d] & 0 \\
0 \arrow[r] & C_0 \arrow[r, "\Phi_n"'] &
C_n \arrow[r] & \coker(\Phi_n) \arrow[r] & 0
\end{tikzcd}
\]
to obtain the exact sequence
\[
0 \to \coker(\Phi_{n-1}) \to \coker(\Phi_n) \to \coker(f_n) \to 0.
\]
By induction hypothesis, $\coker(\Phi_{n-1}) \in \mathrm{add}(T_0 \cup
T_\infty)$, and $\coker(f_n) \in \mathcal{M}_\partial \subset
\mathrm{add}(T_0 \cup T_\infty)$. By
Lemma~\ref{lem:add-tubes-ext-closed}, $\mathrm{add}(T_0 \cup
T_\infty)$ is closed under extensions, so $\coker(\Phi_n) \in
\mathrm{add}(T_0 \cup T_\infty)$.
\end{proof}

\begin{corollary}\label{cor:no-bypass-orthogonality}
Let $A = k\tilde{A}_{p,q}$ with $p, q \geq 2$, let $\Phi_n \colon C_0
\hookrightarrow C_n$ be an $n$-step path of irreducible morphisms in
$\mathcal{P}$, and let $\lambda \in k^\times$. Then for every $m \geq
1$,
\[
\Hom_A\bigl(\coker(\Phi_n),\, B(\lambda, m)\bigr) = 0
\qquad \text{and} \qquad
\Ext^1_A\bigl(\coker(\Phi_n),\, B(\lambda, m)\bigr) = 0,
\]
and the precomposition map $\Phi_n^* \colon \Hom_A(C_n, A_\infty^\lambda)
\xrightarrow{\cong} \Hom_A(C_0, A_\infty^\lambda)$ is an isomorphism.
\end{corollary}

\begin{proof}
Put $R_n := \coker(\Phi_n) \in \mathrm{add}(T_0 \cup T_\infty)$ by
Proposition~\ref{prop:no-bypass-coker}. Since $\lambda \in k^\times =
\PP^1(k) \setminus \{0, \infty\}$, the interior tube $T_\lambda$ is
distinct from $T_0$ and $T_\infty$, so tube orthogonality gives
$\Hom_A(R_n, B(\lambda, m)) = 0$. For $\Ext^1$: by the
Auslander--Reiten formula \cite[Theorem~IV.2.13]{ARS95} and $\tau
B(\lambda, m) = B(\lambda, m)$ (homogeneous tube),
\[
\Ext^1_A(R_n, B(\lambda, m)) \;\cong\;
D\Hom_A\bigl(B(\lambda, m),\, \tau R_n\bigr) \;=\; 0,
\]
since $\tau R_n \in \mathrm{add}(T_0 \cup T_\infty)$ and
$\Hom_A(T_\lambda, T_0 \cup T_\infty) = 0$.

Applying $\Hom_A(-, B(\lambda, m))$ to $0 \to C_0 \xrightarrow{\Phi_n}
C_n \to R_n \to 0$ and using the two vanishings, we obtain an
isomorphism $\Phi_{n, m}^* \colon \Hom_A(C_n, B(\lambda, m))
\xrightarrow{\cong} \Hom_A(C_0, B(\lambda, m))$ for every $m \geq 1$.

The functor $\Hom_A(X, -)$ commutes with inverse limits for every
module $X$, so
\[
\Hom_A(C_n, A_\infty^\lambda)
\;\cong\; \varprojlim_m \Hom_A(C_n, B(\lambda, m)),
\qquad
\Hom_A(C_0, A_\infty^\lambda)
\;\cong\; \varprojlim_m \Hom_A(C_0, B(\lambda, m)).
\]
The compatible family of isomorphisms $\Phi_{n, m}^*$ therefore
induces an isomorphism $\Phi_n^* = \varprojlim_m \Phi_{n, m}^*$ on the
inverse limits. No Mittag--Leffler or finiteness hypothesis is needed.
\end{proof}

\subsection{Interior adic modules satisfy $(\mathrm{H})$}
\label{sec:no-bypass-adic}

\begin{theorem}\label{thm:no-bypass-interior-adic}
Let $A = k\tilde{A}_{p,q}$ with $p, q \geq 2$. For every $\lambda \in
k^\times$, the interior adic module $A_\infty^\lambda$ satisfies
$(\mathrm{H})$ but fails $(\mathrm{ZH})$.
\end{theorem}

\begin{proof}
\emph{Failure of $(\mathrm{ZH})$.} Immediate from
Proposition~\ref{prop:sigma-PI-four-classes}\textup{(iii)}.

\emph{Satisfaction of $(\mathrm{H})$.} Let $C_0 \xrightarrow{f_1} C_1
\xrightarrow{f_2} \cdots$ be an infinite path of irreducible morphisms
in $\mod(A)$, and put $\varphi_n := (f_n \circ \cdots \circ f_1)^*
\colon \Hom_A(C_n, A_\infty^\lambda) \to \Hom_A(C_0, A_\infty^\lambda)$.
Since $\mathcal{P}$, $\mathcal{R}$, $\mathcal{Q}$ are disjoint
components of $\Gamma_A$, the path lies entirely in one of them.

\emph{Case (a): the path lies in $\mathcal{P}$.} By
Corollary~\ref{cor:no-bypass-orthogonality}, $\varphi_n$ is an
isomorphism for every $n \geq 1$. So $\im(\varphi_n) = \Hom_A(C_0,
A_\infty^\lambda)$ is the whole ambient space for all $n \geq 0$,
stabilizing at $n = 0$.

\emph{Case (b): the path lies in $\mathcal{Q}$.} For $C_0 \in
\ind(\mathcal{Q})$, we have $\Hom_A(C_0, B(\lambda, m)) = 0$ for all
$m \geq 1$ (preinjective to regular orthogonality), so $\Hom_A(C_0,
A_\infty^\lambda) = \varprojlim_m \Hom_A(C_0, B(\lambda, m)) = 0$, and
the chain is trivially constant.

\emph{Case (c): the path lies in $\mathcal{R}$.} Suppose the path lies
in a tube $T_\mu$.

- If $\mu \neq \lambda$: for $C_0 \in T_\mu$, $\Hom_A(C_0, B(\lambda,
  m)) = 0$ for all $m \geq 1$ by tube orthogonality, hence $\Hom_A(C_0,
  A_\infty^\lambda) = 0$.
- If $\mu = \lambda$: then $C_0 = B(\lambda, m_0)$ for some $m_0
  \geq 1$. For every $m \geq 1$, each morphism $g \colon B(\lambda,
  m_0) \to B(\lambda, m + m_0)$ has image of regular length at most
  $m_0$ (from the domain), hence image contained in the unique
  length-$m_0$ submodule of $B(\lambda, m + m_0)$, which is the kernel
  of the coray epimorphism $B(\lambda, m + m_0) \twoheadrightarrow
  B(\lambda, m)$. Consequently the composite
  \[
  B(\lambda, m_0) \xrightarrow{\;g\;} B(\lambda, m+m_0)
  \twoheadrightarrow B(\lambda, m)
  \]
  vanishes. Passing to the inverse limit along the coray epimorphisms:
  any compatible family $(h_m)$ with $h_m \in \Hom_A(B(\lambda, m_0),
  B(\lambda, m))$ satisfies $h_m = 0$ (compose $m_0$ transitions to
  reduce to the vanishing just established). Hence
  \[
  \Hom_A\bigl(B(\lambda, m_0),\, A_\infty^\lambda\bigr)
  \;=\; \varprojlim_m \Hom_A\bigl(B(\lambda, m_0), B(\lambda, m)\bigr)
  \;=\; 0,
  \]
  and the chain is constantly zero.
\end{proof}

\subsection{Boundary adic modules fail both conditions}
\label{sec:no-bypass-boundary}

\begin{theorem}\label{thm:no-bypass-boundary-adic}
Let $A = k\tilde{A}_{p,q}$ with $p, q \geq 2$. Every boundary adic
module (in $T_0$ or in $T_\infty$) fails both $(\mathrm{H})$ and
$(\mathrm{ZH})$.
\end{theorem}

\begin{proof}
Failure of $(\mathrm{ZH})$ is
Proposition~\ref{prop:sigma-PI-four-classes}\textup{(iii)}.

For failure of $(\mathrm{H})$ in the tube $T_0$: fix $r$ with $1 \leq r
\leq p$ and set $B_m := S_r^{(0)}[mp]$. By the standard formula
$\operatorname{top}(S_r[n]) = \tau^{-(n-1)} S_r$ and $\tau S_r =
S_{r-1}$, the top of $B_m$ is $S_{r-1}^{(0)}$, so $B_m = [mp]
S_{r-1}^{(0)}$ and the inverse limit along the coray epimorphisms
$B_{m+1} \twoheadrightarrow B_m$ is the top-fixed adic
\[
\widehat{S} \;:=\; \varprojlim_m [mp] S_{r-1}^{(0)}
\;=\; \varprojlim_m B_m \;=\; \widehat{S}_{r-1}^{(0)}.
\]
As $r$ ranges over $\{1, \dots, p\}$, the labels $r - 1$ range modulo
$p$ over all of $T_0$, so all $p$ boundary adics in $T_0$ are covered
by this construction.

Along the East ray from $C(r-1, 0)$ (\S\ref{sec:structure-rays}), the
$kp$-step East composite $\Phi_{kp}^{(0)} \colon C(r-1, 0)
\hookrightarrow C(r-1 + kp, 0)$ has cokernel $R := S_r^{(0)}[kp] \in
T_0$ (Lemma~\ref{lem:coker-rays}\textup{(i)}). Applying
$\Hom_A(-, B_m)$ to
\[
0 \to C(r-1, 0) \xrightarrow{\Phi_{kp}^{(0)}} C(r-1+kp, 0)
\to R \to 0
\]
and using $\Ext^1_A(C(r-1+kp, 0), B_m) = 0$ (preprojective to regular),
we obtain
\begin{equation}\label{eq:nobypass-boundary-exact}
\begin{aligned}
0 \to \Hom_A(R,\, B_m)
&\to \Hom_A\bigl(C(r-1+kp, 0),\, B_m\bigr) \\
&\to \Hom_A\bigl(C(r-1, 0),\, B_m\bigr)
\to \Ext^1_A(R,\, B_m) \to 0.
\end{aligned}
\end{equation}
By the Euler form (Lemma~\ref{lem:defect}), the two middle terms both
have dimension $m$: $\dim_k \Hom_A(C(r - 1, 0), B_m) = \langle
\underline{\dim}\, C(r-1, 0), m \delta \rangle = m$ since
$\partial(\text{preproj}) = -1$. By the standard tube formula in a
rank-$p$ tube (\cite[Lemma~XII.2.1]{SS07}),
\[
\dim_k \Hom_A\bigl(S_r^{(0)}[kp],\, S_r^{(0)}[mp]\bigr)
= \#\bigl\{\ell \in \{1,\dots, \min(kp, mp)\} : \ell \equiv kp \pmod p\bigr\}
= k \qquad (m \geq k).
\]
So $\dim_k \Ext^1_A(R, B_m) = k$ for $m \geq k$.

The coray epimorphisms $B_{m+1}\twoheadrightarrow B_m$ induce maps between
these exact sequences. Since $A$ is hereditary, the induced maps
$\Ext^1_A(R,B_{m+1})\to\Ext^1_A(R,B_m)$ are surjective, hence bijective for
$m\ge k$ by comparing dimensions. All terms are finite dimensional, and
inverse limits are exact on towers of finite-dimensional vector spaces.
Passing to the limit therefore gives an exact sequence
\[
\Hom_A\bigl(C(r-1+kp, 0),\, \widehat{S}\bigr)
\xrightarrow{\;(\Phi_{kp}^{(0)})^*\;}
\Hom_A\bigl(C(r-1, 0),\, \widehat{S}\bigr)
\to \varprojlim_m \Ext^1_A(R, B_m) \to 0.
\]
Hence
\[
\operatorname{codim}_k
\im\bigl((\Phi_{kp}^{(0)})^*\bigr) \;\;=\;\;
\dim_k \varprojlim_m \Ext^1_A(R, B_m) \;=\; k
\xrightarrow{k \to \infty} \infty.
\]
So $\widehat{S} = \widehat{S}_{r-1}^{(0)}$ fails $(\mathrm{H})$.

The case of $T_\infty$ is identical, with the North ray from $C(0,
s-1)$ and $B_m := S_s^{(\infty)}[mq]$ of top $S_{s-1}^{(\infty)}$.
\end{proof}

\subsection{Pr\"ufer, generic, and finite-dimensional modules}
\label{sec:no-bypass-others}

\begin{lemma}\label{lem:no-bypass-prufer-generic}
Let $A = k\tilde{A}_{p,q}$ with $p, q \geq 2$. Every finite dimensional
indecomposable module, every Pr\"ufer module $S[\infty]$ (boundary or
interior), and the generic module $G$ satisfy both $(\mathrm{H})$ and
$(\mathrm{ZH})$.
\end{lemma}

\begin{proof}
Immediate from Proposition~\ref{prop:sigma-PI-four-classes}\textup{(i),(ii),(iv)}
together with Proposition~\ref{prop:ZH-implies-H}.
\end{proof}

\subsection{Proof of the no-bypass theorem}
\label{sec:no-bypass-proof}

\begin{proof}[Proof of Theorem~\ref{thm:main-intro}\textup{(b)}]
Let $A = k\tilde{A}_{p,q}$ with $p, q \geq 2$. By
Theorem~\ref{thm:ringel}, the points of $\Zg(A)$ are exhausted by the
four families.
\begin{itemize}
\item Finite dimensional indecomposables, Pr\"ufer modules
  $S[\infty]$, and the generic module $G$ satisfy both $(\mathrm{ZH})$
  and $(\mathrm{H})$ (Lemma~\ref{lem:no-bypass-prufer-generic}).
\item Boundary adic modules $\widehat{S}$ ($S \in T_0 \cup T_\infty$)
  fail both $(\mathrm{ZH})$ and $(\mathrm{H})$
  (Theorem~\ref{thm:no-bypass-boundary-adic}).
\item Interior adic modules $A_\infty^\lambda$ ($\lambda \in k^\times$)
  satisfy $(\mathrm{H})$ while failing $(\mathrm{ZH})$
  (Theorem~\ref{thm:no-bypass-interior-adic}).
\end{itemize}
The last bullet exhibits the failure of $(\mathrm{H}) \Leftrightarrow
(\mathrm{ZH})$ on $\Zg(A)$: $A_\infty^\lambda$ satisfies $(\mathrm{H})$
but not $(\mathrm{ZH})$. This establishes
Theorem~\ref{thm:main-intro}\textup{(b)}.
\end{proof}

\begin{example}[East and North rays in $\tilde{A}_{2,2}$]
\label{ex:rays-A22}
In $\tilde{A}_{2,2}$, the East ray from $C(0, 0) = P(4)$
(\S\ref{sec:structure-rays}) has cokernels cycling through $S_1^{(0)}
= S(2)$ and $S_2^{(0)} = M(\beta_2 \beta_1)$ in $T_0$; the $2k$-step
East composite has cokernel $S_1^{(0)}[2k] \in T_0$. The North ray
from $C(0, 0)$ has cokernels cycling through $S_1^{(\infty)} = S(3)$
and $S_2^{(\infty)} = M(\alpha_2 \alpha_1)$ in $T_\infty$; the
$2k$-step North composite has cokernel $S_1^{(\infty)}[2k] \in
T_\infty$. By Proposition~\ref{prop:no-bypass-coker}, every path of
irreducible morphisms in $\mathcal{P}$ has cokernel in
$\mathrm{add}(T_0 \cup T_\infty)$, and by Lemma~\ref{lem:arm-separation},
each step is uniquely determined (up to scalar) by its grid arrow.
There is no third, ``perturbed'' ray of irreducibles, in contrast with
the crown case of Section~\ref{sec:crown}.
\end{example}

\begin{figure}[ht]
\centering
\begin{tikzpicture}[scale=1.0, every node/.style={font=\footnotesize}]
  \node[circle, draw, inner sep=1pt] (P0) at (0, 0) {$C(0,0)$};
  \node[circle, draw, inner sep=1pt] (P1) at (1.5, 0) {$C(1,0)$};
  \node[circle, draw, inner sep=1pt] (P2) at (0, 1.5) {$C(0,1)$};
  \node[circle, draw, inner sep=1pt] (P3) at (3.0, 0) {$C(2,0)$};
  \node[circle, draw, inner sep=1pt] (P4) at (1.5, 1.5) {$C(1,1)$};
  \node[circle, draw, inner sep=1pt] (P5) at (0, 3.0) {$C(0,2)$};
  \node[circle, draw, inner sep=1pt] (P6) at (3.0, 1.5) {$C(2,1)$};
  \node[circle, draw, inner sep=1pt] (P7) at (1.5, 3.0) {$C(1,2)$};
  \draw[-{Stealth[length=1.5mm]}, blue] (P0) -- (P1);
  \draw[-{Stealth[length=1.5mm]}, blue] (P1) -- (P3);
  \draw[-{Stealth[length=1.5mm]}, blue] (P2) -- (P4);
  \draw[-{Stealth[length=1.5mm]}, blue] (P4) -- (P6);
  \draw[-{Stealth[length=1.5mm]}, blue] (P5) -- (P7);
  \draw[-{Stealth[length=1.5mm]}, red] (P0) -- (P2);
  \draw[-{Stealth[length=1.5mm]}, red] (P2) -- (P5);
  \draw[-{Stealth[length=1.5mm]}, red] (P1) -- (P4);
  \draw[-{Stealth[length=1.5mm]}, red] (P4) -- (P7);
  \draw[-{Stealth[length=1.5mm]}, red] (P3) -- (P6);
  \draw[-{Stealth[length=1.5mm]}, dashed, gray] (P0) -- (P4);
  \draw[-{Stealth[length=1.5mm]}, dashed, gray] (P2) -- (P7);
  \node[below=3pt of P0] {\scriptsize $P(4)$};
  \node[below=3pt of P1] {\scriptsize $P(2)$};
  \node[left=3pt of P2] {\scriptsize $P(3)$};
  \node[below=3pt of P3] {\scriptsize $P(1)$};
  \node[above right=3pt of P5] {\scriptsize $P(1) = C(2,0)$};
  \node[blue, align=left] at (6.5, 3.0) {\scriptsize East: cokernel in $T_0$};
  \node[red, align=left] at (6.5, 2.4) {\scriptsize North: cokernel in $T_\infty$};
  \node[gray, align=left] at (6.5, 1.8) {\scriptsize Dashed: $\tau^{-1}$};
  \node[align=left] at (6.5, 1.0) {\scriptsize Every arrow has $\dim_k\Hom=1$};
  \node[align=left] at (6.5, 0.5) {\scriptsize No perturbed path exists};
\end{tikzpicture}
\caption{The \emph{unfolded} grid cover for $\tilde{A}_{2,2}$
(no-bypass). Blue: East arrows; red: North arrows; the East ray from
$C(0, 0) = P(4)$ is the blue path, and the North ray from $C(0, 0)$ is
the red path $P(4) \to P(3) \to P(1)$. In the cylindrical quotient
$C(i+2, j) = C(i, j+2)$, so the nodes $C(2, 0)$ and $C(0, 2)$ (both
$P(1)$) are the same module; they are drawn as distinct vertices only
in this unfolded cover. By Lemma~\ref{lem:arm-separation}, every grid
arrow satisfies $\dim_k \Hom = 1$. Consequently there is no third,
``perturbed'' ray of irreducibles reaching any interior tube
$T_\lambda$.}
\label{fig:no-bypass-grid-A22}
\end{figure}
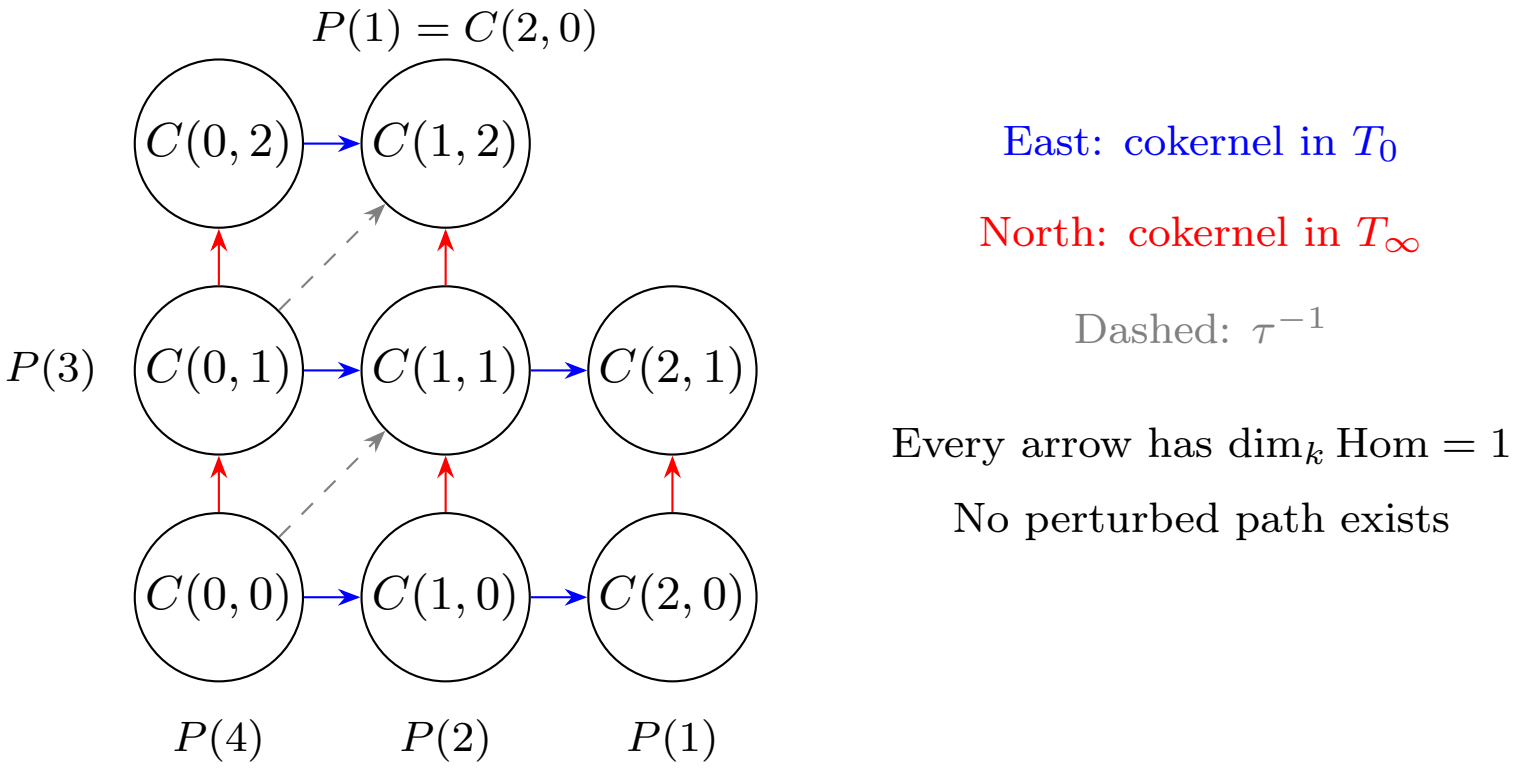

\begin{figure}[ht]
\centering
\begin{minipage}[t]{0.47\textwidth}
\centering
\begin{tikzpicture}[scale=1.05,
  gridnode/.style={circle, draw, inner sep=1.5pt, minimum size=0.85cm, font=\tiny}]
  \node[gridnode] (A) at (0, 0)   {$C(0,0)$};
  \node[gridnode] (B) at (1.8, 0) {$C(1,0)$};
  \node[gridnode] (C) at (3.6, 0) {$C(2,0)$};
  \draw[-{Stealth[length=1.5mm]}, blue, thick] (A) -- (B);
  \draw[-{Stealth[length=1.5mm]}, blue, thick] (B) -- (C);
  \draw[-{Stealth[length=1.5mm]}, red, thick]
    (A) to[bend left=26] node[above=1pt, red] {$h_\lambda$} (C);
\end{tikzpicture}

\vspace{2pt}
\textbf{(a)} $\tilde{A}_{2,1}$ (crown, $p=2$, $q=1$).\\[2pt]
$\dim_k \Hom_A(P(N), P(1)) = 2$;\\
$h_\lambda = \gamma - \lambda \alpha_2\alpha_1$ is irreducible.\\
Probe path exists.
\end{minipage}
\hfill
\begin{minipage}[t]{0.47\textwidth}
\centering
\begin{tikzpicture}[scale=1.05,
  gridnode/.style={circle, draw, inner sep=1.5pt, minimum size=0.85cm, font=\tiny}]
  \node[gridnode] (A) at (0, 0)     {$C(0,0)$};
  \node[gridnode] (B) at (1.9, 0)   {$C(1,0)$};
  \node[gridnode] (C) at (3.8, 0)   {$C(2,0)$};
  \node[gridnode] (D) at (0, 1.9)   {$C(0,1)$};
  \draw[-{Stealth[length=1.5mm]}, blue, thick] (A) -- (B);
  \draw[-{Stealth[length=1.5mm]}, blue, thick] (B) -- (C);
  \draw[-{Stealth[length=1.5mm]}, red, thick] (A) -- (D);
  \draw[-{Stealth[length=1.5mm]}, red, thick] (D) -- (C);
  \node[right=1pt of C, font=\tiny] {$=C(0,2)$};
\end{tikzpicture}

\vspace{2pt}
\textbf{(b)} $\tilde{A}_{2,2}$ (no-bypass, $p=2$, $q=2$).\\[2pt]
$\dim_k \Hom_A(P(N), P(1)) = 2$, with basis $\alpha_2\alpha_1$ (blue)
and $\beta_2\beta_1$ (red via $C(0,1)$); both lie in $\rad^2$.\\
Every arrow has $\dim_k\Hom = 1$.\\
No perturbed irreducible exists.
\end{minipage}
\caption{The two regimes side by side. (a) Crown: the $2$-dimensional
space $\Hom_A(P(N),P(1)) = k^2$ contains a single-step irreducible
$h_\lambda \in \rad \setminus \rad^2$. (b) No-bypass: the arrow
$C(0,1) \to C(0,2) = C(2,0)$ is what makes the composite
$\beta_2\beta_1 \colon P(N) \to P(1)$ visible; it is drawn in red.
Every arrow has $\dim_k \Hom = 1$, and the $2$-dimensional space
$\Hom_A(P(N),P(1)) = k^2$ is spanned by the two-step composites
$\alpha_2\alpha_1$ and $\beta_2\beta_1$, both in $\rad^2$.}
\label{fig:crown-vs-nobypass}
\end{figure}

\section{Assembly of the main theorem}
\label{sec:assembly}

In this section we assemble the proof of Theorem~\ref{thm:main-intro}
from the results of Sections~2, 3, 4, 5, and 6. We also record the
dictionary between the polynomial parametrization of Section~4 and
the grid parametrization of Section~3 at the boundary $p = q = 1$,
which the reader needs in order to compare the two proofs of the
Kronecker case.

\subsection{Proof of Theorem~\ref{thm:main-intro}}

\begin{proof}[Proof of Theorem~\ref{thm:main-intro}]
Let $A = k\tilde{A}_{p,q}$ with $p \geq q \geq 1$. By
Theorem~\ref{thm:ringel}, the points of $\Zg(A)$ are the finite
dimensional indecomposables, the Pr\"ufer modules $S[\infty]$, the
adic modules $\widehat{S}$, and the generic module $G$. By
Proposition~\ref{prop:sigma-PI-four-classes}, the three non-adic
families satisfy both $(\mathrm{ZH})$ and $(\mathrm{H})$, while every
adic module fails $(\mathrm{ZH})$. Consequently $(\mathrm{H})$ and
$(\mathrm{ZH})$ agree everywhere on $\Zg(A)$ if and only if every
adic module fails $(\mathrm{H})$. This is the equivalence
$(\mathrm{i}) \Leftrightarrow (\mathrm{ii})$.

\emph{$(\mathrm{iii}) \Rightarrow (\mathrm{ii})$.} Suppose $q = 1$.

- If $p \geq 2$: by Lemma~\ref{lem:crown-adic-interior-fails}, every
  interior adic module $A_\infty^\lambda$ ($\lambda \in k^\times$)
  fails $(\mathrm{H})$; by Lemma~\ref{lem:crown-adic-boundary-fails},
  every boundary adic module $\widehat{S}$ ($S \in T_0 \cup T_\infty$)
  fails $(\mathrm{H})$. So $(\mathrm{ii})$ holds.
- If $p = 1$ (Kronecker): Theorem~\ref{thm:kronecker-intro} gives
  $(\mathrm{H}) \Leftrightarrow (\mathrm{ZH})$ on $\Zg(A)$; since
  adic modules fail $(\mathrm{ZH})$ by
  Proposition~\ref{prop:sigma-PI-four-classes}\textup{(iii)}, they
  fail $(\mathrm{H})$. Again $(\mathrm{ii})$ holds. (At $p = q = 1$
  every tube is homogeneous of rank $1$, so there is no
  boundary/interior distinction; the conclusion of
  Theorem~\ref{thm:main-intro}\textup{(a)} is that every adic module
  fails both, and this is what Section~\ref{sec:kronecker} gives.)

\emph{$(\mathrm{ii}) \Rightarrow (\mathrm{iii})$.} Contrapositively,
suppose $q \geq 2$, so $p \geq q \geq 2$. By
Theorem~\ref{thm:no-bypass-interior-adic}, every interior adic module
$A_\infty^\lambda$ ($\lambda \in k^\times$) satisfies $(\mathrm{H})$,
so $(\mathrm{ii})$ fails. This proves the contrapositive and hence the
implication $(\mathrm{ii}) \Rightarrow (\mathrm{iii})$.

\emph{Parts $(\mathrm{a})$ and $(\mathrm{b})$.} Part \textup{(a)}
concerns the case $q = 1$. For $p \geq 2$ it is proved in
\S\ref{sec:crown-assembly}; for $p = 1$ it is
Theorem~\ref{thm:kronecker-intro}. Part \textup{(b)} is
Theorem~\ref{thm:no-bypass-interior-adic} together with
Theorem~\ref{thm:no-bypass-boundary-adic}, proved in
Section~\ref{sec:no-bypass}.
\end{proof}

\begin{remark}\label{rem:overview-of-proof}
The proof of Theorem~\ref{thm:main-intro} consists of four pieces.
\begin{enumerate}[label=\textup{(\roman*)}]
\item The elementary implication $(\mathrm{ZH}) \Rightarrow
  (\mathrm{H})$ (Proposition~\ref{prop:ZH-implies-H}).
\item The classification of $\Zg(A)$ into four families
  (Theorem~\ref{thm:ringel}) and the uniformity of $(\mathrm{ZH})$ on
  the three non-adic families
  (Proposition~\ref{prop:sigma-PI-four-classes}).
\item The failure of $(\mathrm{H})$ on every adic module in the crown
  case $q = 1$: Section~\ref{sec:kronecker} for $p = 1$,
  Section~\ref{sec:crown} for $p \geq 2$.
\item The success of $(\mathrm{H})$ on interior adic modules in the
  no-bypass case $p, q \geq 2$ (Section~\ref{sec:no-bypass}).
\end{enumerate}
These four pieces together establish
Theorem~\ref{thm:main-intro}.
\end{remark}

\subsection{The notation dictionary at $p = q = 1$}
\label{sec:assembly-dictionary}

At $p = q = 1$, Sections~3, 5, and 6 use a grid parametrization of
the preprojective modules and the boundary tubes, whereas Section~4
uses the polynomial parameter $\lambda \in \PP^1(k)$. The two
parametrizations differ at the boundary, and we record the
translation.

\paragraph{Modules.} By Lemma~\ref{lem:east-north} at $p = q = 1$,
the boundary of the grid is $\mathcal{B} = \{(0, 0), (1, 0)\}$, and
every $(i, j) \in \mathbb{N}^2$ reduces to the canonical form
$(i_0 + m, j_0 + m)$ with $(i_0, j_0) \in \mathcal{B}$ and $m \geq
0$. The corresponding preprojective modules are
\[
C(i, j) \;=\; P_{i+j} \qquad (i, j \geq 0),
\]
where $P_n$ is the preprojective module of Section~4.

\paragraph{Arrows.} The two irreducible morphisms $P_n \to P_{n+1}$
in the grid are the East arrow $e_{i, j}$ and the North arrow
$n_{i, j}$, with $i + j = n$ in both cases. By \eqref{eq:grid-cokers}
at $p = q = 1$,
\[
\coker(e_{i, j}) \;=\; S_1^{(0)} \;=\; M(\beta),
\qquad
\coker(n_{i, j}) \;=\; S_1^{(\infty)} \;=\; M(\alpha).
\]
In the polynomial model of Section~4,
$\coker(\iota_0) = M(\alpha)$ and $\coker(\iota_\infty) = M(\beta)$.
Every nonzero morphism $P_n \to P_{n+1}$ has the form $a\iota_0 +
b\iota_\infty$, that is, multiplication by the nonzero polynomial $a t
+ b$; the isomorphism class of its cokernel determines $[a : b] \in
\PP^1(k)$ (see the parameter $\mu$ of \S\ref{sec:kronecker-poly}).
Since $\coker(\iota_0) = M(\alpha)$ and $\coker(\iota_\infty) =
M(\beta)$, a morphism with cokernel $M(\alpha)$ is a nonzero scalar
multiple of $\iota_0$, and a morphism with cokernel $M(\beta)$ is a
nonzero scalar multiple of $\iota_\infty$. Comparing with the
cokernels of the grid arrows, up to nonzero scalar:
\[
\iota_0 \;\leftrightarrow\; n_{i, j} \text{ (North)},
\qquad
\iota_\infty \;\leftrightarrow\; e_{i, j} \text{ (East)}.
\]

\paragraph{Tube labels.} Section~3 labels the boundary tubes
$T_0 \ni S_1^{(0)} = M(\beta)$ and $T_\infty \ni S_1^{(\infty)}
= M(\alpha)$. Section~4 labels the tubes $T_\lambda$ by the
polynomial parameter $\lambda \in \PP^1(k)$, with $B(0, 1) =
M(\alpha)$ and $B(\infty, 1) = M(\beta)$. Hence at $p = q = 1$ the
labels are swapped:
\[
T_0^{(4)} \;=\; T_\infty^{(3)},
\qquad
T_\infty^{(4)} \;=\; T_0^{(3)}.
\]
The interior-tube identification $T_\lambda^{(4)} = T_\lambda^{(3)}$
for $\lambda \in k^\times$ holds under the normalization of
\S\ref{sec:kronecker-action}, where $B(\lambda, m)$ is realized as
$M^{\lambda + X}_{k[X]/(X^m)}$; if one swaps the two arms, the
interior labels invert and one gets $T_\lambda^{(4)} =
T_{\lambda^{-1}}^{(3)}$. The set-level identification of the interior
tubes is unaffected.

\begin{table}[ht]
\centering
\renewcommand{\arraystretch}{1.2}
\begin{tabular}{lll}
\hline
Object & Section~4 (polynomial) & Section~3 (grid) at $p = q = 1$ \\
\hline
Preprojective modules & $P_n$ & $C(i, j)$, $i + j = n$ \\
Arrow with $\coker = M(\alpha)$ & $\iota_0 = \times t$ & $n_{i, j}$ (North) \\
Arrow with $\coker = M(\beta)$ & $\iota_\infty =$ inclusion & $e_{i, j}$ (East) \\
Boundary tube containing $M(\alpha)$ & $T_0^{(4)}$ & $T_\infty^{(3)}$ \\
Boundary tube containing $M(\beta)$ & $T_\infty^{(4)}$ & $T_0^{(3)}$ \\
Interior tube ($\lambda \in k^\times$) & $T_\lambda^{(4)}$ & $T_\lambda^{(3)}$ \\
\hline
\end{tabular}
\caption{The notation dictionary at $p = q = 1$. The labels $T_0$
and $T_\infty$ are interchanged between Section~4 and Section~3;
the underlying modules and tubes coincide. The arrow correspondences
$\iota_0 \leftrightarrow n_{i, j}$ and $\iota_\infty
\leftrightarrow e_{i, j}$ hold up to nonzero scalar.}
\label{tab:dictionary-pq1}
\end{table}

\subsection{Four representative cases}

\begin{example}\label{ex:four-cases}
Table~\ref{tab:four-cases} lists four representative cases across the
regimes, together with the behaviour of $(\mathrm{H})$ and
$(\mathrm{ZH})$.

\begin{table}[ht]
\centering
\renewcommand{\arraystretch}{1.2}
\begin{tabular}{@{}llll@{}}
\hline
$(p, q)$ & Regime & $(\mathrm{H}) \Leftrightarrow (\mathrm{ZH})$? & Reference \\
\hline
$(1, 1)$ & Kronecker & Yes & Theorem~\ref{thm:kronecker-intro} \\
$(2, 1)$ & Crown & Yes & Theorem~\ref{thm:main-intro}\textup{(a)} \\
$(2, 2)$ & No-bypass & No & Theorem~\ref{thm:main-intro}\textup{(b)} \\
$(3, 2)$ & No-bypass & No & Theorem~\ref{thm:main-intro}\textup{(b)} \\
\hline
\end{tabular}
\caption{Four representative cases. The crown case $q = 1$ (including
the boundary case $p = q = 1$) gives $(\mathrm{H}) \Leftrightarrow
(\mathrm{ZH})$ on $\Zg(A)$; the no-bypass case $p, q \geq 2$ does
not.}
\label{tab:four-cases}
\end{table}

For $\tilde{A}_{2, 1}$ (crown, $p = 2$), the probe path of
Definition~\ref{def:probe-path} at $\lambda \in k^\times$ yields the
failure of $(\mathrm{H})$ on the interior adic
(Examples~\ref{ex:probe-A21} and~\ref{ex:crown-coker-A21}), and the
East ray yields the failure on the boundary adic
(Example~\ref{ex:boundary-adic-A21}). For $\tilde{A}_{2, 2}$
(no-bypass), arm separation holds (Example~\ref{ex:arm-sep-A22}),
every preprojective path has cokernel in $\mathrm{add}(T_0 \cup
T_\infty)$, and the interior adics satisfy $(\mathrm{H})$. The case
$\tilde{A}_{3, 2}$ is treated by the same arguments with $p = 3$,
$q = 2$; explicit computations appear in Appendix~B.
\end{example}
\section{Cantor--Bendixson stratification and the radical filtration}
\label{sec:applications}

In this section we view the crown dichotomy of
Theorem~\ref{thm:main-intro} from two structural angles: the
Cantor--Bendixson stratification of the Ziegler spectrum, and the
radical filtration of the module category. The dichotomy turns out to
be invisible to the CB stratification: the crown and no-bypass
algebras have the same CB ranks and the same Krull--Gabriel dimension.
What distinguishes the two regimes is the radical-filtration content
of a fixed $2$-dimensional Hom-space, which depends only on whether the
quiver has a bypass arrow.

\subsection{Cantor--Bendixson ranks and the Krull--Gabriel dimension}
\label{sec:cb}

Let $A = k\tilde{A}_{p,q}$ with $p \geq q \geq 1$. Recall from
Remark~\ref{rem:CB} the CB stratification of $\Zg(A)$:
\[
\CB(E) =
\begin{cases}
0, & E \in \ind(\mod A), \\
1, & E = S[\infty] \text{ or } E = \widehat{S}, \\
2, & E = G.
\end{cases}
\]
The Krull--Gabriel dimension $\KG(A)$ coincides with $\CB(\Zg(A))$,
and both equal $2$ \cite[Theorem~4.3]{Gei85},
\cite[Theorem~8.6]{Ziegler84},
\cite[Theorem~5.3.60 and Corollary~7.3.6]{Pre09}. So $\Zg(A)$ has CB
rank $2$: the first CB derivative $\Zg(A)'$ consists of the
Pr\"ufer modules, the adic modules, and the generic module; the second
derivative is the singleton $\Zg(A)'' = \{G\}$; and $\Zg(A)''' =
\emptyset$.

The CB stratification does not distinguish the crown regime from the
no-bypass regime. The algebras $k\tilde{A}_{p,1}$ and
$k\tilde{A}_{p,q}$ (with $p, q \geq 2$) share the same CB ranks, the
same KG dimension, and the same four families of indecomposable
pure-injectives; the CB rank does not separate boundary from interior
tubes. What distinguishes the two regimes is the radical content of a
$\delta$-shifted Hom-space, which we now examine.

\subsection{The radical filtration of a $\delta$-shifted Hom-space}
\label{sec:radical-mechanism}

Fix $(i, j) \in \mathbb{N}^2$ and put $X := C(i, j) \in
\ind(\mathcal{P})$. By Lemma~\ref{lem:east-north}, the grid relation
$(i + p, j) \sim (i, j + q)$ gives $C(i + p, j) = C(i, j + q)$; put
$Y := C(i + p, j)$.

\begin{lemma}
\label{lem:delta-shift}
Let $A = k\tilde{A}_{p,q}$ with $p \geq q \geq 1$. For every $(i, j)
\in \mathbb{N}^2$:
\begin{enumerate}[label=\textup{(\roman*)}]
\item $\underline{\dim}\, C(i + p, j) = \underline{\dim}\, C(i, j) + \delta$;
\item $\dim_k \Hom_A(C(i, j), C(i + p, j)) = 2$.
\end{enumerate}
\end{lemma}

\begin{proof}
\textup{(i)} By Lemma~\ref{lem:east-north}\textup{(iii)}, the $p$
East steps $e_{i, j}, \dots, e_{i+p-1, j}$ have cokernels
$S_{(i+r \bmod p) + 1}^{(0)}$ for $r = 0, \dots, p-1$. As $r$ runs over
$\{0, \dots, p-1\}$, the subscripts cycle through $\{1, \dots, p\}$, so
their dimension vectors sum to
\[
\sum_{r=1}^{p} \underline{\dim}\, S_r^{(0)} \;=\; \delta
\]
(Remark~\ref{rem:mouth-sum}). Hence the $p$-step East composite
$\Phi_p^{(0)} \colon C(i, j) \to C(i + p, j)$ gives
$\underline{\dim}\, C(i + p, j) = \underline{\dim}\, C(i, j) + \delta$.

\textup{(ii)} Put $x := \underline{\dim}\, C(i, j)$. Since $C(i, j)$
is a preprojective brick, $\End_A(C(i, j)) = k$ and
$\Ext^1_A(C(i, j), C(i, j)) = 0$, so $\langle x, x \rangle = 1$. Also
$\Ext^1_A(C(i, j), C(i+p, j)) = 0$: by Auslander--Reiten duality,
$\Ext^1_A(C(i, j), C(i+p, j)) \cong D\Hom_A(C(i+p, j), \tau C(i, j))$,
and $\tau C(i, j)$ is either zero (if $C(i, j)$ is projective) or
strictly earlier than $C(i, j)$ in $\mathcal{P}$, so
$\Hom_A(C(i+p, j), \tau C(i, j)) = 0$. Therefore
\[
\dim_k \Hom_A(C(i, j), C(i+p, j))
\;=\; \langle x, x + \delta \rangle
\;=\; \langle x, x \rangle + \langle x, \delta \rangle
\;=\; 1 + 1 \;=\; 2,
\]
using \textup{(i)}, $\langle x, x \rangle = 1$, and $\langle x,
\delta \rangle = -\partial(x) = 1$ (Lemma~\ref{lem:defect}).
\end{proof}

\begin{proposition}[Basis of the $\delta$-shifted Hom-space]
\label{prop:delta-basis}
Under the hypotheses of Lemma~\ref{lem:delta-shift}, the two maps
\[
\Phi_p^{(0)} \;=\; e_{i+p-1, j} \circ \cdots \circ e_{i, j}
\qquad \text{($p$-step East composite)},
\]
\[
\Phi_q^{(\infty)} \;=\; n_{i, j+q-1} \circ \cdots \circ n_{i, j}
\qquad \text{($q$-step North composite)}
\]
form a $k$-basis of $\Hom_A(C(i, j), C(i + p, j))$.
\end{proposition}

\begin{proof}
There are only finitely many indecomposables between $C(i,j)$ and
$C(i+p,j)$ in $\mathcal P$, so $\rad^N$ vanishes on this pair for $N\gg0$,
and every map $C(i,j)\to C(i+p,j)$ is a linear combination of composites of
the chosen grid arrows. A path in the grid starting at $(i,j)$ and ending at
a representative $(i+kp,\;j+(1-k)q)$ of the class of $(i+p,j)$ only moves
East and North, so $k\in\{0,1\}$: it ends at $(i,j+q)$ or at $(i+p,j)$. In
each case there is only one such path (purely North, respectively purely
East). Hence $\Phi_q^{(\infty)}$ and $\Phi_p^{(0)}$ span
$\Hom_A(C(i,j),C(i+p,j))$. This space has dimension $2$ by
Lemma~\ref{lem:delta-shift}\textup{(ii)}, so they form a basis.
\end{proof}

\begin{corollary}
\label{cor:radical-content}
For every $(i, j) \in \mathbb{N}^2$:
\begin{enumerate}[label=\textup{(\alph*)}]
\item If $q=1$ and $p\ge2$, the irreducible morphisms in $\Hom_A(C(i,j),C(i+p,j))$ are exactly the maps
$a\,\Phi^{(\infty)}_1+b\,\Phi^{(0)}_p$ with $a\ne0$. If $p=q=1$, they are
all the nonzero maps.
\item If $p, q \geq 2$, then $\Hom_A(C(i, j), C(i + p, j)) \subseteq
\rad^2(C(i, j), C(i + p, j))$. In particular it contains no
irreducible morphisms.
\end{enumerate}
\end{corollary}

\begin{proof}
\textup{(a)} If $q = 1$, the North composite $\Phi_1^{(\infty)} =
n_{i, j}$ is a single arrow and hence lies in $\rad \setminus \rad^2$.
If $p \geq 2$, then $\Phi_p^{(0)} \in \rad^p \subseteq \rad^2$, so
$\Phi_1^{(\infty)} - \lambda \Phi_p^{(0)} \in \rad \setminus \rad^2$
for every $\lambda \in k$. Each such nonzero element is irreducible.
If $p = q = 1$ (Kronecker), $\rad^2 = 0$, so the whole space $\Hom
= \rad$ consists of irreducibles and $0$; the assertion holds
trivially.

\textup{(b)} If $p, q \geq 2$, then $\Phi_p^{(0)} \in \rad^p
\subseteq \rad^2$ and $\Phi_q^{(\infty)} \in \rad^q \subseteq
\rad^2$. By Proposition~\ref{prop:delta-basis}, these two elements
span $\Hom_A(C(i, j), C(i + p, j))$; hence the whole space lies in
$\rad^2$.
\end{proof}

\begin{remark}
\label{rem:radical-mechanism}
The dichotomy of Theorem~\ref{thm:main-intro} is exactly the contrast
between Corollary~\ref{cor:radical-content}\textup{(a)} and \textup{(b)}.
In the crown case $q = 1$, the perturbed irreducibles $\Phi_1^{(\infty)}
- \lambda \Phi_p^{(0)}$ of Section~\ref{sec:crown}
(Definition~\ref{def:probe-path} and Lemma~\ref{lem:probe-irreducible})
are precisely the elements of the family in \textup{(a)}: single-step
elements of $\rad \setminus \rad^2$ whose cokernels lie in the
interior tubes $T_\lambda$. In the no-bypass case $p, q \geq 2$, the
entire $\delta$-shifted Hom-space lies in $\rad^2$, so no linear
combination can escape $\rad^2$. This is exactly the arm separation
phenomenon (Lemma~\ref{lem:arm-separation}) applied to the pair of
modules differing by $\delta$.
\end{remark}

\subsection{The CB-stratified agreement locus}
\label{sec:cb-agreement}

\begin{theorem}[CB-stratified dichotomy]\label{thm:cb-dichotomy}
Let $A = k\tilde{A}_{p,q}$ with $p \geq q \geq 1$. On $\Zg(A)$:
\begin{enumerate}[label=\textup{(\roman*)}]
\item On the $\CB = 0$ stratum (finite dimensional indecomposables),
$(\mathrm{H})$ and $(\mathrm{ZH})$ both hold.
\item On the $\CB = 1$ stratum: for Pr\"ufer modules $S[\infty]$
(boundary or interior) both hold; for boundary adic modules
$\widehat{S}$ ($S \in T_0 \cup T_\infty$) both fail; for interior adic
modules $A_\infty^\lambda$ ($\lambda \in k^\times$), both fail if $q =
1$ and $p \geq 2$, whereas $(\mathrm{H})$ holds and $(\mathrm{ZH})$
fails if $p, q \geq 2$. In the Kronecker case $p = q = 1$, all
$\CB = 1$ points satisfy $(\mathrm{H}) \Leftrightarrow (\mathrm{ZH})$.
\item On the $\CB = 2$ stratum (the generic module $G$), both hold.
\end{enumerate}
Consequently $(\mathrm{H})$ and $(\mathrm{ZH})$ diverge on $\Zg(A)$ if
and only if $p, q \geq 2$, and the disagreement locus is
\[
\{A_\infty^\lambda : \lambda \in k^\times\}.
\]
\end{theorem}

\begin{proof}
Assembly of the results of Sections~\ref{sec:kronecker},
\ref{sec:crown}, and \ref{sec:no-bypass}.

\textup{(i)} Lemma~\ref{lem:kronecker-fd} (Kronecker) and
Proposition~\ref{prop:sigma-PI-four-classes}\textup{(i)} (general).

\textup{(ii)} Pr\"ufer: Lemma~\ref{lem:kronecker-prufer} (Kronecker),
Lemma~\ref{lem:crown-prufer} (crown $p \geq 2$),
Lemma~\ref{lem:no-bypass-prufer-generic} (no-bypass). Boundary adic:
Lemma~\ref{lem:crown-adic-boundary-fails} (crown),
Theorem~\ref{thm:no-bypass-boundary-adic} (no-bypass). Interior adic:
Lemma~\ref{lem:kronecker-adic-H} (Kronecker),
Lemma~\ref{lem:crown-adic-interior-fails} (crown $p \geq 2$),
Theorem~\ref{thm:no-bypass-interior-adic} (no-bypass).

\textup{(iii)} Lemma~\ref{lem:kronecker-generic} (Kronecker),
Lemma~\ref{lem:crown-prufer} (crown $p \geq 2$),
Lemma~\ref{lem:no-bypass-prufer-generic} (no-bypass).

The final consequence follows by comparing the strata: the four
families partition $\Zg(A)$ into the $\CB = 0, 1, 2$ strata, and the
above local agreement/disagreement analysis applies.
\end{proof}

\begin{remark}\label{rem:kronecker-no-boundary-interior}
At $p = q = 1$ the boundary/interior distinction of tubes collapses:
every tube of $\mathcal{R}$ is homogeneous of rank $1$. The
``boundary'' label on $T_0$ and $T_\infty$ is then only a convention
inherited from the crown notation; all adic modules over the Kronecker
algebra behave alike, and are treated uniformly in
Section~\ref{sec:kronecker}.
\end{remark}

\begin{example}
\label{ex:cb-kronecker}
For $A = k(1 \rightrightarrows 2)$, the Ziegler spectrum stratifies
as follows:
\begin{itemize}
\item $\CB = 0$: finite dimensional indecomposable modules
(preprojective ray, regular tubes, preinjective ray), all isolated.
\item $\CB = 1$: Pr\"ufer modules $P_\infty^\lambda$ and adic modules
$A_\infty^\lambda$ ($\lambda \in \PP^1(k)$), each isolated in
$\Zg(A)' = \Zg(A) \setminus \ind(\mod A)$.
\item $\CB = 2$: the generic module $G$, the unique limit point of
$\Zg(A)'$.
\end{itemize}
By Theorem~\ref{thm:kronecker-intro}, $(\mathrm{H}) \Leftrightarrow
(\mathrm{ZH})$ on all four families. There is no disagreement locus.
\end{example}

\begin{example}[The $\delta$-shifted Hom-space for $\tilde{A}_{2,1}$
and $\tilde{A}_{2,2}$]\label{ex:delta-shift-A21-A22}
We compare the $\delta$-shifted Hom-space at $(i, j) = (0, 0)$ for the
smallest crown quiver and the smallest no-bypass quiver.

\emph{Crown $\tilde{A}_{2, 1}$ ($p = 2$, $q = 1$).} The quiver has
vertices $1, 2, 3$, spine $\alpha_1 \colon 1 \to 2$, $\alpha_2
\colon 2 \to 3$, bypass $\gamma \colon 1 \to 3$. Projective dimension
vectors: $\underline{\dim}\, P(3) = (0, 0, 1)$, $\underline{\dim}\,
P(2) = (0, 1, 1)$, $\underline{\dim}\, P(1) = (1, 1, 2)$. Then
$C(0, 0) = P(3)$, $C(2, 0) = C(0, 1) = P(1)$, and $\underline{\dim}\,
P(1) - \underline{\dim}\, P(3) = (1, 1, 1) = \delta$. By
Lemma~\ref{lem:delta-shift},
\[
\dim_k \Hom_A(P(3), P(1)) \;=\; 2.
\]
The basis (Proposition~\ref{prop:delta-basis}) is $\{\Phi_2^{(0)},
\Phi_1^{(\infty)}\} = \{\alpha_2 \alpha_1, \gamma\}$ (spine and
bypass). The bypass $\gamma$ is a single arrow, hence in $\rad
\setminus \rad^2$; the spine composite $\alpha_2 \alpha_1$ is in
$\rad^2$. By Corollary~\ref{cor:radical-content}\textup{(a)}, the
line $\{\gamma - \lambda \alpha_2 \alpha_1 : \lambda \in k\} \setminus
\{0\}$ is a family of irreducibles, consistent with the probe path of
Section~\ref{sec:crown} (cf.\ Example~\ref{ex:arm-sep-A21}).

\emph{No-bypass $\tilde{A}_{2, 2}$ ($p = 2$, $q = 2$).} The quiver has
vertices $1, 2, 3, 4$, upper arm $1 \xrightarrow{\alpha_1} 2
\xrightarrow{\alpha_2} 4$ and lower arm $1 \xrightarrow{\beta_1} 3
\xrightarrow{\beta_2} 4$. Projective dimension vectors: $\underline
{\dim}\, P(4) = (0, 0, 0, 1)$, $\underline{\dim}\, P(2) = (0, 1, 0,
1)$, $\underline{\dim}\, P(3) = (0, 0, 1, 1)$, $\underline{\dim}\,
P(1) = (1, 1, 1, 2)$. Then $C(0, 0) = P(4)$, $C(2, 0) = C(0, 2) =
P(1)$, and $\underline{\dim}\, P(1) - \underline{\dim}\, P(4) =
(1, 1, 1, 1) = \delta$. By Lemma~\ref{lem:delta-shift},
\[
\dim_k \Hom_A(P(4), P(1)) \;=\; 2.
\]
The basis is $\{\Phi_2^{(0)}, \Phi_2^{(\infty)}\} = \{\alpha_2
\alpha_1, \beta_2 \beta_1\}$ (the two arms). Both are $2$-step
composites and lie in $\rad^2$. By
Corollary~\ref{cor:radical-content}\textup{(b)}, $\Hom_A(P(4), P(1))
\subseteq \rad^2$; there are no irreducible morphisms between $P(4)$
and $P(1)$.

In both cases the Hom-space is $2$-dimensional; the difference lies
entirely in the radical-filtration content, as
Remark~\ref{rem:radical-mechanism} predicts.
\end{example}

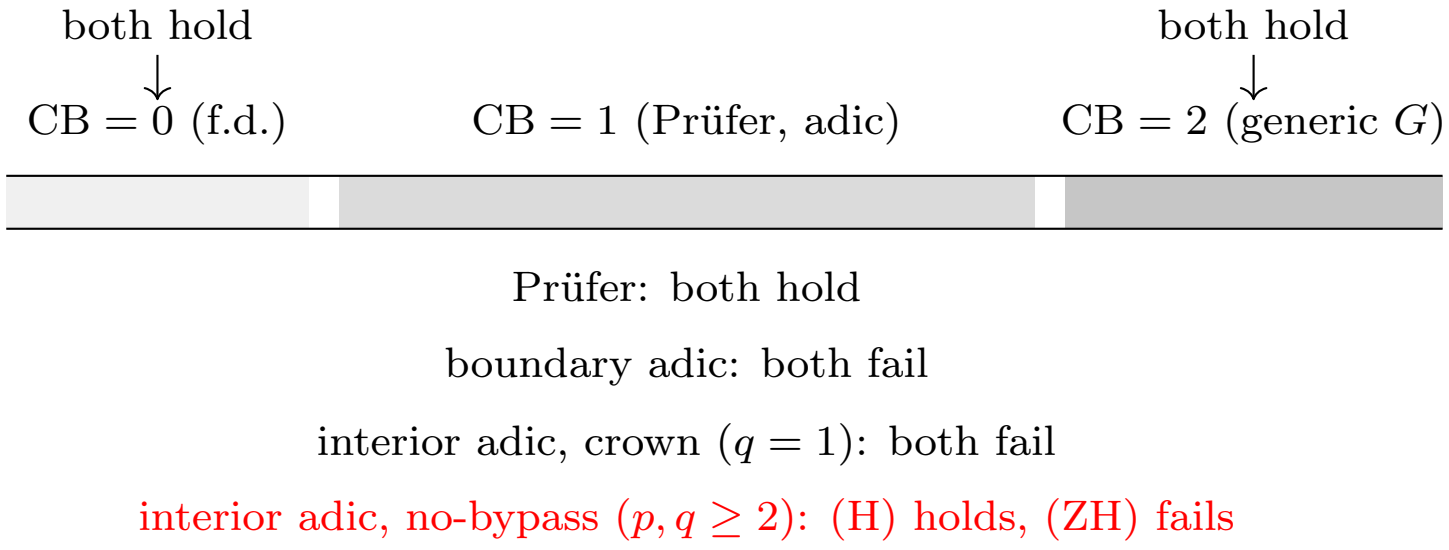
\begin{figure}[ht]
\centering
\begin{tikzpicture}[scale=1.0, every node/.style={font=\scriptsize}]
  \fill[gray!12] (0, 0) rectangle (2.0, 0.35);
  \fill[gray!28] (2.2, 0) rectangle (6.8, 0.35);
  \fill[gray!45] (7.0, 0) rectangle (9.5, 0.35);
  \draw (0, 0.35) -- (9.5, 0.35);
  \draw (0, 0) -- (9.5, 0);

  \node at (1.0, 0.7) {$\CB = 0$ (f.d.)};
  \node at (4.5, 0.7) {$\CB = 1$ (Pr\"ufer, adic)};
  \node at (8.25, 0.7) {$\CB = 2$ (generic $G$)};

  \node at (1.0, 1.35) {both hold};
  \draw[->] (1.0, 1.15) -- (1.0, 0.85);
  \node at (8.25, 1.35) {both hold};
  \draw[->] (8.25, 1.15) -- (8.25, 0.85);

  \node[anchor=north] at (4.5, -0.15) {Pr\"ufer: both hold};
  \node[anchor=north] at (4.5, -0.65) {boundary adic: both fail};
  \node[anchor=north] at (4.5, -1.15) {interior adic, crown ($q=1$): both fail};
  \node[anchor=north, red] at (4.5, -1.65)
    {interior adic, no-bypass ($p,q \geq 2$): (H) holds, (ZH) fails};
\end{tikzpicture}
\caption{Schematic of the CB-stratified Ziegler spectrum. On $\CB = 0$
(finite-dimensional indecomposables) and $\CB = 2$ (the generic module
$G$), $(\mathrm{H})$ and $(\mathrm{ZH})$ agree. On $\CB = 1$, they
agree on Pr\"ufer modules and on boundary adic modules, disagree on
interior adic modules only in the no-bypass regime $p, q \geq 2$, where
$(\mathrm{H})$ holds and $(\mathrm{ZH})$ fails.
See Theorem~\ref{thm:cb-dichotomy}.}
\label{fig:cb-stratified}
\end{figure}
\section{Open problems}
\label{sec:open}

The crown dichotomy of Theorem~\ref{thm:main-intro} settles the
question of $(\mathrm{H}) \Leftrightarrow (\mathrm{ZH})$ for the
family $k\tilde{A}_{p,q}$. We record several problems motivated by the dichotomy, and answer two of them in part.

\subsection{Euclidean types $\tilde{D}_n$ and $\tilde{E}_6, \tilde{E}_7, \tilde{E}_8$}
\label{sec:open-DE}

The crown dichotomy relies on the structure of $\tilde{A}_{p,q}$: a
quiver with a unique source and a unique sink joined by exactly two
directed paths (the two arms), so that the almost split sequences at
preprojectives have $2$-summand middle terms. The Euclidean quivers of
types $\tilde{D}_n$ ($n \geq 4$) and $\tilde{E}_6$, $\tilde{E}_7$,
$\tilde{E}_8$ have a branch vertex in the underlying tree: of degree
$4$ for $\tilde{D}_4$, and of degree $3$ for $\tilde{D}_n$ with
$n \geq 5$ and for $\tilde{E}_6, \tilde{E}_7, \tilde{E}_8$.
Consequently:
\begin{itemize}
\item the almost split sequences at preprojectives over a branch
  vertex of degree $d$ have $d$-summand middle terms
  ($4$-summand for $\tilde{D}_4$; $3$-summand in the other cases);
\item the cyclic structure that organises $\Gamma(\mathcal{P})$ for
  $\tilde{A}_{p,q}$ is absent, so the grid structure of
  Lemma~\ref{lem:east-north} does not carry over directly;
\item the preprojective component is no longer parametrised by an elementary cycle.
\end{itemize}

Arm separation nevertheless holds for these types.

\begin{proposition}\label{prop:tree-arm-separation}
Let $Q$ be a Euclidean quiver whose underlying graph is a tree. Then
$\dim_k\Hom_{kQ}(X,Y)=1$ for every arrow $X\to Y$ of $\Gamma(\mathcal P)$.
\end{proposition}

\begin{proof}
Since $Q$ is a tree, we can choose $h\colon Q_0\to\mathbb Z$ with
$h(x)=h(i)+1$ for every arrow $x\to i$ of $Q$. Set
$\ell(\tau^{-m}P(i))=2m+h(i)$. Every arrow of $\Gamma(\mathcal P)$ raises
$\ell$ by $1$. Every morphism between preprojective modules is a linear
combination of composites of irreducible morphisms. Hence, if $X\to Y$ is
an arrow, only paths of length $1$ from $X$ to $Y$ contribute, and there
is only one such arrow.
\end{proof}

\begin{question}\label{q:DE}
Let $A=kQ$ with $Q$ an acyclic Euclidean quiver of type $\tilde D_n$
$(n\ge4)$ or $\tilde E_6,\tilde E_7,\tilde E_8$. Do the adic modules in
homogeneous tubes satisfy $(\mathrm H)$?
\end{question}

Arm separation alone does not answer this question, since one also needs
to control the cokernels of arbitrary paths of irreducible morphisms.

\subsection{Non-domestic string algebras}
\label{sec:open-nondomestic}

A finite dimensional string algebra is \emph{domestic} if it has
finitely many bands, \emph{non-domestic} otherwise. For non-domestic
string algebras:
\begin{itemize}
\item the Krull--Gabriel dimension is $\infty$ \cite{Schroer00KG};
\item the Ziegler spectrum $\Zg(A)$ has a non-empty perfect core;
\item if the field $k$ is countable, superdecomposable pure-injective
  modules exist \cite{Puninski04}.
\end{itemize}
The classification of pure-injectives is not known in general for
non-domestic string algebras. This makes them a natural test class for
the hammock descent condition.

\begin{question}\label{q:nondomestic}
Let $A$ be a non-domestic string algebra. Can a superdecomposable
pure-injective $A$-module satisfy $(\mathrm H)$?
\end{question}
Such a module is never $\Sigma$-pure-injective, so it always fails
$(\mathrm{ZH})$. The behaviour of $(\mathrm H)$ on these modules is not
determined by the results of the present paper.

The \emph{existence} of superdecomposables in $\Zg(A)$ makes the
question non-vacuous; the \emph{behaviour} of $(\mathrm{H})$ on them is
not determined by the results of the present paper, which treat only
domestic (indeed, tame hereditary) algebras.

\subsection{A $\delta$-step strengthening of $(\mathrm{H})$}
\label{sec:open-delta}

The dichotomy of Theorem~\ref{thm:main-intro} may be restated in terms
of the radical filtration. By Proposition~\ref{prop:delta-basis} and
Corollary~\ref{cor:radical-content}, the $\delta$-shifted
$\Hom$-space $\Hom_A(C(i, j), C(i + p, j))$ is $2$-dimensional, spanned
by the $p$-step East composite and the $q$-step North composite. In the
crown case, one of the two (the bypass direction) lies in $\rad
\setminus \rad^2$, so perturbed irreducibles exist; in the no-bypass
case, the whole space lies in $\rad^{m}$ where $m = \min(p, q)$, and
the space is not contained in $\rad^{m+1}$, so no perturbed
irreducible exists. This is what causes the failure of $(\mathrm{H})$
to detect the interior adics.

Put $m=\min(p,q)$. Let $(\mathrm H')$ be the condition obtained from
$(\mathrm H)$ by also allowing, as single steps of a path, the elements of
$\rad^m\setminus\rad^{m+1}$ from $C(i,j)$ to $C(i+p,j)$.

\begin{theorem}\label{thm:delta-step}
On $\Zg(k\tilde A_{p,q})$, the conditions $(\mathrm H')$ and
$(\mathrm{ZH})$ are equivalent.
\end{theorem}
\begin{proof}
The implication $(\mathrm{ZH})\Rightarrow(\mathrm H')$ holds because the
images are pp-definable, and $(\mathrm H')$ implies $(\mathrm H)$. By
Theorem~\ref{thm:main-intro}, it remains to show that for $p,q\ge2$ every
$E=A^\lambda_\infty$ fails $(\mathrm H')$.

Put $C_n=C(np,0)$. By Corollary~\ref{cor:no-bypass-orthogonality}, both
$(\Phi_p^{(0)})^*,(\Phi_q^{(\infty)})^*\colon
\Hom_A(C_{n+1},E)\to\Hom_A(C_n,E)$ are isomorphisms. Each
$\Hom_A(C_n,E)$ is free of rank one over $\End_A(E)\cong k[[X]]$, so in
fixed bases these maps are multiplication by units $u_n,v_n$. Let
\[
h_n=\Phi_p^{(0)}-\frac{u_n(0)}{v_n(0)}\,\Phi_q^{(\infty)}
\colon C_n\to C_{n+1}.
\]
By Proposition~\ref{prop:delta-basis},
$h_n\in\rad^m\setminus\rad^{m+1}$, and $h_n^*$ is multiplication by
$w_n=u_n-\frac{u_n(0)}{v_n(0)}v_n\in Xk[[X]]$.

We show that $w_n\neq0$. A nonzero map between indecomposable
preprojectives is a monomorphism, by additivity of the defect. So $h_n$ is
a monomorphism; let $R=\coker h_n$, which has dimension vector $\delta$.
A preprojective summand $U$ of $R$ would give an epimorphism
$C_{n+1}\to U$, which is also a monomorphism, so $U\cong C_{n+1}$; this is
impossible for dimension reasons. Since $R$ has defect $0$, it has no
preinjective summand either. So $R$ is regular, and therefore
$\Hom_A(R,E)=0$ (by tube orthogonality outside $T_\lambda$, and because
there are no nonzero maps from $T_\lambda$ to $A^\lambda_\infty$). Hence
$h_n^*$ is injective.

Consequently the image of $(h_n\circ\cdots\circ h_0)^*$ is nonzero and
contained in $X^{n+1}\Hom_A(C_0,E)$. So the chain of images does not
stabilise.
\end{proof}
\begin{question}\label{q:delta}
Is there a condition of this kind which characterises
$\Sigma$-pure-injectivity over all tame hereditary algebras?
\end{question}

\subsection{Beyond tameness and heredity}
\label{sec:open-beyond}

The present paper treats tame hereditary string algebras. The next
natural settings are:
\begin{itemize}
\item \emph{Non-hereditary tame string algebras}, e.g.\ domestic
  non-hereditary string algebras, tubular algebras, or concealed
  canonical algebras. For domestic string algebras, the Ziegler
  spectrum is known \cite{PrestPuninski2016}, so they form a natural
  test class.
\item \emph{Wild algebras}. For wild finite dimensional algebras, the
  classification of pure-injective modules is in general unknown, and
  the structure of $\Zg(A)$ is much less constrained. It is not
  clear whether $(\mathrm{H}) \Leftrightarrow (\mathrm{ZH})$ is
  meaningful (or decidable) on $\Zg(A)$ for such algebras.
\end{itemize}

\begin{question}\label{q:beyond}
For which tame non-hereditary finite dimensional algebras, or which
wild algebras, does $(\mathrm{H}) \Leftrightarrow (\mathrm{ZH})$ hold
on $\Zg(A)$? What structural features of the quiver and the
relations govern the equivalence?
\end{question}

The question is deliberately open. The crown dichotomy shows that in
the tame hereditary case, the answer is governed by a single
quiver-theoretic invariant (the presence of the bypass arrow). For
non-hereditary or wild algebras, it is not clear whether the answer is
governed by comparably simple data.

\appendix

\section{Explicit computations in the crown case}
\label{app:crown}

This appendix records the explicit dimension vectors, Type~I
cokernels, East and North rays, and probe paths for the crown quivers
$k\tilde{A}_{p,1}$ with $p \in \{2, 3, 4\}$, illustrating
\S\ref{sec:structure} and \S\ref{sec:crown}. Throughout, we follow the
conventions of \S\ref{sec:prelim-Apq} and \S\ref{sec:structure}: $T_0$
is the rank-$p$ boundary tube with mouth quasi-simples $S_r^{(0)} =
S(u_{p-r})$ ($1 \leq r \leq p-1$) and $S_p^{(0)} = M(\gamma)$, and
$T_\infty$ is the rank-$1$ boundary tube with unique mouth quasi-simple
$S_1^{(\infty)} = M(\alpha_p \cdots \alpha_1)$. The preprojective
modules are ordered as $C_r = P(u_{p+1-r})$ ($1 \leq r \leq p+1$) and
$C_{m(p+1)+r} = \tau^{-m} C_r$ ($m \geq 0$).

\subsection{The case $\tilde{A}_{2,1}$ ($p = 2$, $q = 1$)}
\label{app:crown-A21}

The quiver has vertices $1, 2, 3 = N$ with spine $\alpha_1 \colon 1
\to 2$, $\alpha_2 \colon 2 \to 3$, bypass $\gamma \colon 1 \to 3$, and
null root $\delta = (1, 1, 1)$.

\paragraph{Projectives and first $\tau^{-1}$-translates.} By
\eqref{eq:dim-P}:
\[
C_1 = P(3) = (0, 0, 1), \quad C_2 = P(2) = (0, 1, 1), \quad
C_3 = P(1) = (1, 1, 2).
\]
From the almost split sequence
\[
0 \to C_n \to C_{n+1} \oplus C_{n+2} \to C_{n+3} \to 0
\]
(Lemma~\ref{lem:crown-ass}), the first $\tau^{-1}$-translates
$C_{r+3} = \tau^{-1}C_r$ are
\begin{align*}
\underline{\dim}\, \tau^{-1}P(3) &= C_2 + C_3 - C_1 = (1, 2, 2)
  = C_2 + \delta, \\
\underline{\dim}\, \tau^{-1}P(2) &= C_3 + C_4 - C_2 = (2, 2, 3)
  = C_3 + \delta = C_1 + 2\delta, \\
\underline{\dim}\, \tau^{-1}P(1) &= C_4 + C_5 - C_3 = (2, 3, 3)
  = C_4 + \delta, \\
\underline{\dim}\, \tau^{-2}P(3) &= C_5 + C_6 - C_4 = (3, 3, 4)
  = C_1 + 3\delta.
\end{align*}

\paragraph{Type~I cokernels.} By Lemma~\ref{lem:type-I-cokers}:
\begin{itemize}
\item $P(3) \hookrightarrow P(2)$ (from $\alpha_2$): coker $S(2) = S_1^{(0)} \in T_0$;
\item $P(2) \hookrightarrow P(1)$ (from $\alpha_1$): coker $M(\gamma) = S_2^{(0)} \in T_0$;
\item $P(3) \hookrightarrow P(1)$ (from $\gamma$): coker $M(\alpha_2 \alpha_1) = S_1^{(\infty)} \in T_\infty$.
\end{itemize}

\paragraph{East ray from $C_1 = P(3)$.} By
Lemma~\ref{lem:coker-rays}\textup{(i)} with $r = 1$, the $k$-step East
composite $C_1 \to C_{k+1}$ has cokernel $S_1^{(0)}[k] \in T_0$. The
first few steps read
\[
C_1 \xrightarrow{S_1^{(0)}} C_2 \xrightarrow{S_2^{(0)}} C_3
\xrightarrow{S_1^{(0)}} C_4 \xrightarrow{S_2^{(0)}} C_5
\xrightarrow{S_1^{(0)}} C_6 \to \cdots,
\]
with cokernels alternating $S_1^{(0)} = S(2)$ and $S_2^{(0)} = M(\gamma)$.
At $k = 2m$ the composite has cokernel $S_1^{(0)}[2m]$ of dimension
vector $m\delta = (m, m, m)$.

\paragraph{North ray from $C_1 = P(3)$.} By
Lemma~\ref{lem:coker-rays}\textup{(ii)} with $s = 1$, the $k$-step North composite $C_1=C(0,0)\to C(0,k)=C_{2k+1}$ has cokernel
$S_1^{(\infty)}[k]\in T_\infty$, of dimension vector $k\delta$.

\paragraph{Probe path at $\lambda \in k^\times$.} Along
$C_1 \xrightarrow{h_\lambda^{(0)}} C_3 \xrightarrow{h_\lambda^{(1)}}
C_5 \xrightarrow{h_\lambda^{(2)}} C_7 \to \cdots$ (Definition~\ref{def:probe-path}),
each $h_\lambda^{(j)}$ is irreducible (Lemma~\ref{lem:probe-irreducible}),
and the $k$-step composite $\Phi_k^\lambda \colon C_1 \to C_{2k+1}$
has cokernel $B(\lambda, k) \in T_\lambda$ (Proposition~\ref{prop:crown-coker}).
Explicitly, $\Phi_2^\lambda(w_1) = w_3 - 2\lambda w_2 + \lambda^2 w_1$,
and $R_\lambda^{(2)} = B(\lambda, 2)$ has dimension vector $2\delta =
(2, 2, 2)$, with $T_{\alpha_1} = T_{\alpha_2} = I_2$ and
$T_\gamma = J_2(\lambda)$.

\subsection{The case $\tilde{A}_{3,1}$ ($p = 3$, $q = 1$)}
\label{app:crown-A31}

The quiver has vertices $1, 2, 3, 4 = N$ with spine $\alpha_1 \colon
1 \to 2$, $\alpha_2 \colon 2 \to 3$, $\alpha_3 \colon 3 \to 4$,
bypass $\gamma \colon 1 \to 4$, and null root $\delta = (1, 1, 1, 1)$.

\paragraph{Projectives and first $\tau^{-1}$-translates.}
\[
C_1 = P(4) = (0, 0, 0, 1), \quad C_2 = P(3) = (0, 0, 1, 1), \quad
C_3 = P(2) = (0, 1, 1, 1), \quad C_4 = P(1) = (1, 1, 1, 2).
\]
From the almost split sequence
$0 \to C_n \to C_{n+1} \oplus C_{n+3} \to C_{n+4} \to 0$:
\begin{align*}
\underline{\dim}\, \tau^{-1}P(4) &= C_2 + C_4 - C_1 = (1, 1, 2, 2)
  = C_2 + \delta, \\
\underline{\dim}\, \tau^{-1}P(3) &= C_3 + C_5 - C_2 = (1, 2, 2, 2)
  = C_3 + \delta, \\
\underline{\dim}\, \tau^{-1}P(2) &= C_4 + C_6 - C_3 = (2, 2, 2, 3)
  = C_4 + \delta = C_1 + 2\delta, \\
\underline{\dim}\, \tau^{-1}P(1) &= C_5 + C_7 - C_4 = (2, 2, 3, 3)
  = C_5 + \delta.
\end{align*}

\paragraph{Type~I cokernels.}
\begin{itemize}
\item $P(4) \hookrightarrow P(3)$ (from $\alpha_3$): coker $S(3) = S_1^{(0)} \in T_0$;
\item $P(3) \hookrightarrow P(2)$ (from $\alpha_2$): coker $S(2) = S_2^{(0)} \in T_0$;
\item $P(2) \hookrightarrow P(1)$ (from $\alpha_1$): coker $M(\gamma) = S_3^{(0)} \in T_0$;
\item $P(4) \hookrightarrow P(1)$ (from $\gamma$): coker $M(\alpha_3 \alpha_2 \alpha_1) = S_1^{(\infty)} \in T_\infty$.
\end{itemize}

\paragraph{East ray from $C_1 = P(4)$.} The East composite has
cokernels cycling $S(3)$, $S(2)$, $M(\gamma)$, $S(3)$, $\dots$ (period
$p = 3$); the $3m$-step composite has cokernel $S_1^{(0)}[3m]$ of
dimension vector $m\delta$.

\paragraph{North ray from $C_1 = P(4)$.} The North composite has
cokernel $S_1^{(\infty)}[k]$ of dimension vector $k\delta$ at every
step (period $q = 1$).

\paragraph{Probe path at $\lambda \in k^\times$.} Along
$C_1 \to C_4 \to C_7 \to C_{10} \to \cdots$, the $k$-step composite
$\Phi_k^\lambda \colon C_1 \to C_{3k+1}$ has cokernel $B(\lambda, k)$
of dimension vector $k\delta = (k, k, k, k)$.

\subsection{The case $\tilde{A}_{4,1}$ ($p = 4$, $q = 1$)}
\label{app:crown-A41}

The quiver has vertices $1, 2, 3, 4, 5 = N$ with spine
$1 \xrightarrow{\alpha_1} 2 \xrightarrow{\alpha_2} 3
\xrightarrow{\alpha_3} 4 \xrightarrow{\alpha_4} 5$, bypass
$\gamma \colon 1 \to 5$, and null root $\delta = (1, 1, 1, 1, 1)$.
The projectives are
\[
C_1 = P(5) = (0, 0, 0, 0, 1), \quad C_2 = P(4) = (0, 0, 0, 1, 1),
\]
\[
C_3 = P(3) = (0, 0, 1, 1, 1), \quad C_4 = P(2) = (0, 1, 1, 1, 1),
\quad C_5 = P(1) = (1, 1, 1, 1, 2).
\]
First $\tau^{-1}$-translates:
\begin{align*}
\underline{\dim}\, \tau^{-1}P(5) &= C_2 + C_5 - C_1 = (1, 1, 1, 2, 2), \\
\underline{\dim}\, \tau^{-1}P(4) &= C_3 + C_6 - C_2 = (1, 1, 2, 2, 2), \\
\underline{\dim}\, \tau^{-1}P(3) &= C_4 + C_7 - C_3 = (1, 2, 2, 2, 2), \\
\underline{\dim}\, \tau^{-1}P(2) &= C_5 + C_8 - C_4 = (2, 2, 2, 2, 3), \\
\underline{\dim}\, \tau^{-1}P(1) &= C_6 + C_9 - C_5 = (2, 2, 2, 3, 3).
\end{align*}
The East ray from $C_1 = P(5)$ has cokernels cycling $S(4)$, $S(3)$,
$S(2)$, $M(\gamma)$ (period $4$); the $4m$-step composite has cokernel
$S_1^{(0)}[4m]$ of dimension vector $m\delta$. The North ray from
$C_1$ has cokernel $S_1^{(\infty)}[k]$ of dimension vector $k\delta$
at every step. The probe path at $\lambda \in k^\times$ is
$C_1 \to C_5 \to C_9 \to \cdots$, with $\Phi_k^\lambda \colon C_1
\to C_{4k+1}$ having cokernel $B(\lambda, k)$ of dimension vector
$k\delta = (k, k, k, k, k)$.
\section{Explicit computations in the no-bypass case}
\label{app:no-bypass}

This appendix records the explicit dimension vectors, Type~I and Type~II
cokernels, and East and North rays for the no-bypass quivers
$k\tilde{A}_{p,q}$ with $p, q \geq 2$ in the cases $(p, q) \in \{(2,2),
(3,2), (3,3), (4,2)\}$, verifying Lemmas~\ref{lem:arm-separation} and
\ref{lem:east-north} and Proposition~\ref{prop:no-bypass-coker}.
Throughout, $T_0$ is the rank-$p$ boundary tube with mouth
quasi-simples $S_1^{(0)}, \dots, S_p^{(0)}$, and $T_\infty$ is the
rank-$q$ boundary tube with mouth quasi-simples $S_1^{(\infty)}, \dots,
S_q^{(\infty)}$.

\subsection{The case $\tilde{A}_{2,2}$ ($p = 2$, $q = 2$)}
\label{app:no-bypass-A22}

The quiver has vertices $1, 2, 3, 4 = N$ with upper arm
$1 \xrightarrow{\alpha_1} 2 \xrightarrow{\alpha_2} 4$ and lower arm
$1 \xrightarrow{\beta_1} 3 \xrightarrow{\beta_2} 4$. The null root
is $\delta = (1, 1, 1, 1)$.

\paragraph{Projectives and first $\tau^{-1}$-translates.}
\[
P(4) = (0, 0, 0, 1), \quad P(2) = (0, 1, 0, 1), \quad
P(3) = (0, 0, 1, 1), \quad P(1) = (1, 1, 1, 2).
\]
From the almost split sequences:
\begin{align*}
\tau^{-1}P(4) &= P(2) + P(3) - P(4) = (0, 1, 1, 1), \\
\tau^{-1}P(2) &= P(1) + \tau^{-1}P(4) - P(2) = (1, 1, 2, 2), \\
\tau^{-1}P(3) &= P(1) + \tau^{-1}P(4) - P(3) = (1, 2, 1, 2), \\
\tau^{-2}P(4) &= \tau^{-1}P(2) + \tau^{-1}P(3) - \tau^{-1}P(4) = (2, 2, 2, 3).
\end{align*}

\paragraph{Type~I arrows.} The four Type~I arrows and their
Hom-dimensions verify arm separation (Lemma~\ref{lem:arm-separation}):
\begin{itemize}
\item $P(4) \hookrightarrow P(2)$ (from $\alpha_2$): $\dim_k \Hom =
  (\underline{\dim}\, P(2))_4 = 1$; coker $S(2) = S_1^{(0)} \in T_0$;
\item $P(4) \hookrightarrow P(3)$ (from $\beta_2$): $\dim_k \Hom =
  (\underline{\dim}\, P(3))_4 = 1$; coker $S(3) = S_1^{(\infty)} \in
  T_\infty$;
\item $P(2) \hookrightarrow P(1)$ (from $\alpha_1$): $\dim_k \Hom =
  (\underline{\dim}\, P(1))_2 = 1$; coker $M(\beta_2 \beta_1) =
  S_2^{(0)} \in T_0$;
\item $P(3) \hookrightarrow P(1)$ (from $\beta_1$): $\dim_k \Hom =
  (\underline{\dim}\, P(1))_3 = 1$; coker $M(\alpha_2 \alpha_1) =
  S_2^{(\infty)} \in T_\infty$.
\end{itemize}

\paragraph{Type~II arrows.} The four Type~II arrows are
$P(2) \hookrightarrow \tau^{-1}P(4)$ (coker $S(3) \in T_\infty$),
$P(3) \hookrightarrow \tau^{-1}P(4)$ (coker $S(2) \in T_0$),
$P(1) \hookrightarrow \tau^{-1}P(2)$ (coker $S(3) \in T_\infty$), and
$P(1) \hookrightarrow \tau^{-1}P(3)$ (coker $S(2) \in T_0$). Each
satisfies $\dim_k \Hom = 1$, and the cokernels lie in $\mathcal{M}_\partial
\subset T_0 \cup T_\infty$.

\paragraph{East and North rays from $P(4) = C(0, 0)$.} The East ray
has cokernels cycling $S_1^{(0)} = S(2)$ and $S_2^{(0)} = M(\beta_2
\beta_1)$ (period $p = 2$). The $2k$-step composite has cokernel
$S_1^{(0)}[2k]$ of dimension vector $k\delta$. The North ray has
cokernels cycling $S_1^{(\infty)} = S(3)$ and $S_2^{(\infty)} =
M(\alpha_2 \alpha_1)$ (period $q = 2$). The $2k$-step composite has
cokernel $S_1^{(\infty)}[2k]$ of dimension vector $k\delta$.

\subsection{The case $\tilde{A}_{3,2}$ ($p = 3$, $q = 2$)}
\label{app:no-bypass-A32}

The quiver has vertices $1, 2, 3, 4, 5 = N$ with upper arm
$1 \xrightarrow{\alpha_1} 2 \xrightarrow{\alpha_2} 3
\xrightarrow{\alpha_3} 5$ and lower arm $1 \xrightarrow{\beta_1} 4
\xrightarrow{\beta_2} 5$. Null root $\delta = (1, 1, 1, 1, 1)$.

\paragraph{Projectives.}
\[
P(5) = (0, 0, 0, 0, 1), \quad P(3) = (0, 0, 1, 0, 1), \quad
P(2) = (0, 1, 1, 0, 1),
\]
\[
P(4) = (0, 0, 0, 1, 1), \quad P(1) = (1, 1, 1, 1, 2).
\]

\paragraph{First $\tau^{-1}$-translates.} From the almost split
sequences at each projective:
\begin{align*}
\tau^{-1}P(5) &= P(3) + P(4) - P(5) = (0, 0, 1, 1, 1), \\
\tau^{-1}P(3) &= P(2) + \tau^{-1}P(5) - P(3) = (0, 1, 1, 1, 1), \\
\tau^{-1}P(2) &= P(1) + \tau^{-1}P(3) - P(2) = (1, 1, 1, 2, 2), \\
\tau^{-1}P(4) &= P(1) + \tau^{-1}P(5) - P(4) = (1, 1, 2, 1, 2), \\
\tau^{-2}P(5) &= \tau^{-1}P(3) + \tau^{-1}P(4) - \tau^{-1}P(5)
  = (1, 2, 2, 1, 2), \\
\tau^{-2}P(3) &= \tau^{-1}P(2) + \tau^{-2}P(5) - \tau^{-1}P(3)
  = (2, 2, 2, 2, 3).
\end{align*}

\paragraph{Type~I cokernels.} $P(5) \hookrightarrow P(3)$ (coker
$S(3) = S_1^{(0)}$), $P(3) \hookrightarrow P(2)$ (coker $S(2) =
S_2^{(0)}$), $P(2) \hookrightarrow P(1)$ (coker $M(\beta_2 \beta_1) =
S_3^{(0)}$), $P(5) \hookrightarrow P(4)$ (coker $S(4) = S_1^{(\infty)}$),
$P(4) \hookrightarrow P(1)$ (coker $M(\alpha_3 \alpha_2 \alpha_1) =
S_2^{(\infty)}$). All have $\dim_k \Hom = 1$.

\paragraph{Type~II cokernels.} $P(3) \hookrightarrow \tau^{-1}P(5)$
(coker $S(4) \in T_\infty$), $P(2) \hookrightarrow \tau^{-1}P(3)$
(coker $S(4) \in T_\infty$), $P(1) \hookrightarrow \tau^{-1}P(2)$
(coker $S(4) \in T_\infty$), $P(4) \hookrightarrow \tau^{-1}P(5)$
(coker $S(3) \in T_0$), $P(1) \hookrightarrow \tau^{-1}P(4)$
(coker $S(3) \in T_0$). All have $\dim_k \Hom = 1$.

\paragraph{East and North rays from $P(5)$.} East ray cokernels cycle
$S_1^{(0)}, S_2^{(0)}, S_3^{(0)}$ (period $p = 3$); the $3k$-step
composite has cokernel $S_1^{(0)}[3k]$ of dimension vector $k\delta$.
North ray cokernels cycle $S_1^{(\infty)}, S_2^{(\infty)}$ (period
$q = 2$); the $2k$-step composite has cokernel $S_1^{(\infty)}[2k]$
of dimension vector $k\delta$.

\subsection{The case $\tilde{A}_{3,3}$ ($p = 3$, $q = 3$)}
\label{app:no-bypass-A33}

The quiver has vertices $1, 2, 3, 4, 5, 6 = N$ with upper arm
$1 \xrightarrow{\alpha_1} 2 \xrightarrow{\alpha_2} 3
\xrightarrow{\alpha_3} 6$ and lower arm $1 \xrightarrow{\beta_1} 4
\xrightarrow{\beta_2} 5 \xrightarrow{\beta_3} 6$. Null root $\delta =
(1, 1, 1, 1, 1, 1)$.

\paragraph{Projectives.}
\[
P(6) = (0, 0, 0, 0, 0, 1), \quad P(3) = (0, 0, 1, 0, 0, 1), \quad
P(5) = (0, 0, 0, 0, 1, 1),
\]
\[
P(2) = (0, 1, 1, 0, 0, 1), \quad P(4) = (0, 0, 0, 1, 1, 1), \quad
P(1) = (1, 1, 1, 1, 1, 2).
\]

\paragraph{First $\tau^{-1}$-translates.}
\begin{align*}
\tau^{-1}P(6) &= P(3) + P(5) - P(6) = (0, 0, 1, 0, 1, 1), \\
\tau^{-1}P(3) &= P(2) + \tau^{-1}P(6) - P(3) = (0, 1, 1, 0, 1, 1), \\
\tau^{-1}P(5) &= P(4) + \tau^{-1}P(6) - P(5) = (0, 0, 1, 1, 1, 1), \\
\tau^{-1}P(2) &= P(1) + \tau^{-1}P(3) - P(2) = (1, 1, 1, 1, 2, 2), \\
\tau^{-1}P(4) &= P(1) + \tau^{-1}P(5) - P(4) = (1, 1, 2, 1, 1, 2).
\end{align*}

\paragraph{Type~I cokernels.} $P(6) \hookrightarrow P(3)$ (coker
$S(3) = S_1^{(0)}$), $P(3) \hookrightarrow P(2)$ (coker $S(2) =
S_2^{(0)}$), $P(2) \hookrightarrow P(1)$ (coker $M(\beta_3 \beta_2
\beta_1) = S_3^{(0)}$), $P(6) \hookrightarrow P(5)$ (coker $S(5) =
S_1^{(\infty)}$), $P(5) \hookrightarrow P(4)$ (coker $S(4) =
S_2^{(\infty)}$), $P(4) \hookrightarrow P(1)$ (coker $M(\alpha_3
\alpha_2 \alpha_1) = S_3^{(\infty)}$). All have $\dim_k \Hom = 1$.

\paragraph{Type~II cokernels.} $P(3) \hookrightarrow \tau^{-1}P(6)$
(coker $S(5) \in T_\infty$), $P(5) \hookrightarrow \tau^{-1}P(6)$
(coker $S(3) \in T_0$), $P(2) \hookrightarrow \tau^{-1}P(3)$
(coker $S(5) \in T_\infty$), $P(4) \hookrightarrow \tau^{-1}P(5)$
(coker $S(3) \in T_0$), $P(1) \hookrightarrow \tau^{-1}P(2)$
(coker $S(5) \in T_\infty$), $P(1) \hookrightarrow \tau^{-1}P(4)$
(coker $S(3) \in T_0$). All have $\dim_k \Hom = 1$. All cokernels
lie in $\mathcal{M}_\partial = \{S(3), S(2), M(\beta_3 \beta_2
\beta_1), S(5), S(4), M(\alpha_3 \alpha_2 \alpha_1)\}$.

\paragraph{East and North rays from $P(6)$.} East ray cokernels cycle
$S_1^{(0)} = S(3)$, $S_2^{(0)} = S(2)$, $S_3^{(0)} = M(\beta_3 \beta_2
\beta_1)$ (period $p = 3$); the $3k$-step composite has cokernel
$S_1^{(0)}[3k]$ of dimension vector $k\delta$. North ray cokernels
cycle $S_1^{(\infty)} = S(5)$, $S_2^{(\infty)} = S(4)$, $S_3^{(\infty)}
= M(\alpha_3 \alpha_2 \alpha_1)$ (period $q = 3$); the $3k$-step
composite has cokernel $S_1^{(\infty)}[3k]$ of dimension vector
$k\delta$.

\subsection{The case $\tilde{A}_{4,2}$ ($p = 4$, $q = 2$)}
\label{app:no-bypass-A42}

The quiver has vertices $1, 2, 3, 4, 5, 6 = N$ with upper arm
$1 \xrightarrow{\alpha_1} 2 \xrightarrow{\alpha_2} 3
\xrightarrow{\alpha_3} 4 \xrightarrow{\alpha_4} 6$ and lower arm
$1 \xrightarrow{\beta_1} 5 \xrightarrow{\beta_2} 6$. Null root
$\delta = (1, 1, 1, 1, 1, 1)$.

\paragraph{Projectives.}
\[
P(6) = (0, 0, 0, 0, 0, 1), \quad P(4) = (0, 0, 0, 1, 0, 1), \quad
P(5) = (0, 0, 0, 0, 1, 1),
\]
\[
P(3) = (0, 0, 1, 1, 0, 1), \quad P(2) = (0, 1, 1, 1, 0, 1), \quad
P(1) = (1, 1, 1, 1, 1, 2).
\]

\paragraph{First $\tau^{-1}$-translates.}
\begin{align*}
\tau^{-1}P(6) &= P(4) + P(5) - P(6) = (0, 0, 0, 1, 1, 1), \\
\tau^{-1}P(4) &= P(3) + \tau^{-1}P(6) - P(4) = (0, 0, 1, 1, 1, 1), \\
\tau^{-1}P(3) &= P(2) + \tau^{-1}P(4) - P(3) = (0, 1, 1, 1, 1, 1), \\
\tau^{-1}P(2) &= P(1) + \tau^{-1}P(3) - P(2) = (1, 1, 1, 1, 2, 2), \\
\tau^{-1}P(5) &= P(1) + \tau^{-1}P(6) - P(5) = (1, 1, 1, 2, 1, 2).
\end{align*}

\paragraph{Type~I cokernels.} $P(6) \hookrightarrow P(4)$ (coker
$S(4) = S_1^{(0)}$), $P(4) \hookrightarrow P(3)$ (coker $S(3) =
S_2^{(0)}$), $P(3) \hookrightarrow P(2)$ (coker $S(2) = S_3^{(0)}$),
$P(2) \hookrightarrow P(1)$ (coker $M(\beta_2 \beta_1) = S_4^{(0)}$),
$P(6) \hookrightarrow P(5)$ (coker $S(5) = S_1^{(\infty)}$),
$P(5) \hookrightarrow P(1)$ (coker $M(\alpha_4 \alpha_3 \alpha_2
\alpha_1) = S_2^{(\infty)}$). All have $\dim_k \Hom = 1$.

\paragraph{Type~II cokernels.} $P(4) \hookrightarrow \tau^{-1}P(6)$
(coker $S(5) \in T_\infty$), $P(5) \hookrightarrow \tau^{-1}P(6)$
(coker $S(4) \in T_0$), $P(3) \hookrightarrow \tau^{-1}P(4)$
(coker $S(5) \in T_\infty$), $P(2) \hookrightarrow \tau^{-1}P(3)$
(coker $S(5) \in T_\infty$), $P(1) \hookrightarrow \tau^{-1}P(2)$
(coker $S(5) \in T_\infty$), $P(1) \hookrightarrow \tau^{-1}P(5)$
(coker $S(4) \in T_0$). All have $\dim_k \Hom = 1$. All cokernels
lie in $\mathcal{M}_\partial = \{S(4), S(3), S(2), M(\beta_2 \beta_1),
S(5), M(\alpha_4 \alpha_3 \alpha_2 \alpha_1)\}$.

\paragraph{East and North rays from $P(6)$.} East ray cokernels cycle
$S_1^{(0)}, S_2^{(0)}, S_3^{(0)}, S_4^{(0)}$ (period $p = 4$); the
$4k$-step composite has cokernel $S_1^{(0)}[4k]$ of dimension vector
$k\delta$. North ray cokernels cycle $S_1^{(\infty)}, S_2^{(\infty)}$
(period $q = 2$); the $2k$-step composite has cokernel
$S_1^{(\infty)}[2k]$ of dimension vector $k\delta$.

\begin{remark}[Uniform picture]\label{rem:app-uniform}
The cases $\tilde{A}_{2,2}$, $\tilde{A}_{3,2}$, $\tilde{A}_{3,3}$,
and $\tilde{A}_{4,2}$ confirm the general phenomenon of
\S\ref{sec:no-bypass}: every arrow of the projective section
satisfies $\dim_k \Hom = 1$, all cokernels of Type~I and Type~II
arrows lie in the boundary mouth $\mathcal{M}_\partial \subset T_0
\cup T_\infty$, the East and North rays have cokernel periods $p$
and $q$ respectively, and every irreducible morphism is a scalar multiple of a grid arrow
(Lemma~\ref{lem:arm-separation}). This is the exact contrast with the crown cases
of Appendix~\ref{app:crown}.
\end{remark}

\section*{Acknowledgements}
The author is grateful to the Representation Theory and Algebra Group and
the Department of Mathematics at Shaanxi Normal University for their
support and hospitality during his postdoctoral fellowship there.

\end{document}